\documentclass{amsart}

\usepackage{amsfonts, amsmath, amssymb, pifont}
\usepackage{calc}
\usepackage{enumitem}
\usepackage{hyperref}
\usepackage{upref}
\usepackage{mathtools}
\usepackage{todonotes}
\usepackage{subcaption}
\usepackage{rotating}

\usepackage[dvipsnames]{xcolor}
\usepackage{graphicx}
\usepackage[all]{xy}
\usepackage{pinlabel}

\usepackage{tikz}
\usetikzlibrary{matrix,arrows,calc}

\newlength{\stringwidth}
\newlength{\cornerradius}
\tikzstyle{corner}=[rounded corners=\cornerradius]
\tikzstyle{dot}=[circle, inner sep=0pt, minimum size=6.6pt]
\tikzstyle{braiddot}=[circle, inner sep=0pt, minimum size=10pt]
\tikzstyle{string}=[line width=\stringwidth]
\tikzstyle{std}=[string,dash pattern=on 0.9pt off 0.9pt]
\definecolor{realcyan}{rgb}{0,1,1}

\newcommand{\ig}[2]{\vcenter{\xy (0,0)*{\includegraphics[scale=#1]{fig/#2}} \endxy}}

\theoremstyle{plain}
\newtheorem{thm}{Theorem}[section]
\newtheorem*{thm*}{Theorem}
\newtheorem{clm}[thm]{Claim}
\newtheorem{lem}[thm]{Lemma}
\newtheorem*{lem*}{Lemma}
\newtheorem{conj}[thm]{Conjecture}
\newtheorem*{conj*}{Conjecture}
\newtheorem{cor}[thm]{Corollary}
\newtheorem*{cor*}{Corollary}
\newtheorem{prop}[thm]{Proposition}

\newtheorem{thmletter}{Theorem}[section]

\newtheorem{conjletter}[thmletter]{Conjecture}

\theoremstyle{definition}
\newtheorem{defn}[thm]{Definition}
\newtheorem{exam}[thm]{Example}

\theoremstyle{remark}
\newtheorem{rem}[thm]{Remark}

\numberwithin{equation}{section}

\newcommand{\iso}{\cong}
\newcommand{\defnemph}[1]{\emph{#1}}
\newcommand{\NN}{\mathbb{N}}
\newcommand{\ZZ}{\mathbb{Z}}
\newcommand{\QQ}{\mathbb{Q}}
\newcommand{\RR}{\mathbb{R}}
\newcommand{\CC}{\mathbb{C}}
\newcommand{\KK}{\mathbb{K}}
\newcommand{\len}{\ell}
\newcommand{\Wfin}{W_{\rm f}}
\newcommand{\Wfincosets}{\prescript{{\rm f}}{}{W}}
\newcommand{\Wl}{W_{l}}
\newcommand{\Wlcosets}{\prescript{l}{}{W}}
\newcommand{\expr}[1]{\underline{#1}}
\newcommand{\emptexpr}{\varnothing}
\newcommand{\ident}{{\rm id}}
\newcommand{\triangleup}{{\vartriangle}}
\newcommand{\braiddot}[1]{\overset{\bullet}{#1}}

\DeclareMathOperator{\Hom}{Hom}
\DeclareMathOperator{\End}{End}
\DeclareMathOperator{\dep}{dp}

\DeclareMathOperator{\charctr}{ch}

\DeclareMathOperator{\Sym}{Sym}

\DeclareMathOperator{\Kar}{Kar}

\renewcommand{\tilde}{\widetilde}

\newcommand{\rot}[1]{%
    \text{\rotatebox[origin=c]{-180}{${#1}$}}%
  }

\newcommand{\inclscal}[1]{{\color{#1} \spadesuit}}
\newcommand{\projscal}[1]{{\color{#1} \rot{\spadesuit}}}
\newcommand{\epsscal}[1]{{\color{#1} \clubsuit}}
\newcommand{\spescal}[1]{{\color{#1} \rot{\clubsuit}}}

\begin{document}

\title{Matrix recursion for exotic realizations}
\author{Ben Elias \and Amit Hazi}
\email{belias@uoregon.edu}
\email{A.Hazi@leeds.ac.uk}

\begin{abstract} The exotic realization is a $q$-deformation of the standard reflection representation of the affine Weyl group of type $\tilde{A}_{n-1}$. Its corresponding Hecke
category is closely connected to the representation theory of $U_q(\mathfrak{sl}_n)$ via the quantum Satake equivalence (of the first author and Thomas). We generalize the second
author's matrix recursion functor to the exotic Hecke category at an $l$th root of unity. Broadly speaking, this gives a structural relationship between objects of the ordinary affine Hecke category, and ``dilated'' objects in the exotic Hecke category. By decategorifying we obtain a new lower bound on the
corresponding canonical basis (the $l$-exotic Kazhdan-Lusztig basis) in terms of the ordinary Kazhdan-Lusztig basis. This provides strong evidence for quantum geometric Satake at a root of unity, and for the Lusztig--Williamson ``philosophy of generations'' of tilting characters for $\mathrm{SL}_n$.  \end{abstract}

\maketitle

\section{Introduction}

Ever since the formulation of the Kazhdan--Lusztig conjectures in 1979, a fundamental guiding principle in Lie theory has been to understand representation theory in terms of the Hecke category. 
This has become even more important with the advent of diagrammatic Hecke categories, which have concrete presentations suitable for calculations and are typically more well-behaved in positive characteristic. 
The development of this theory over the past decade has led to several equivalences between `Hecke-like' categories (e.g.~(anti-)spherical quotients, singular Hecke categories, etc.) and representation-theoretic categories \cite{eliaslosev,amrw-koszulduality,bch-pathiso,bdhs-heckevskhovanovarc}. 
These equivalences naturally give rise to character formulae in terms of the \defnemph{$p$-Kazhdan--Lusztig basis}, the canonical basis arising from the Hecke category in characteristic $p$.

For example, let $G$ be a connected reductive algebraic group over an algebraically closed field of characteristic $p>0$. 
The \defnemph{geometric Satake equivalence} is a monoidal equivalence between the category of rational representations of $G$ and a category of equivariant perverse sheaves on the affine Grassmannian of the (complex) Langlands dual group.
This gives rise to a character formula for all indecomposable tilting modules in terms of the $p$-Kazhdan--Lusztig basis of the affine Weyl group $W$ \cite[Lemma~4.7]{jensen-williamson}. 

\subsection{Exotic Hecke categories}

In \cite{quantumsatake} the first author recouched the geometric Satake equivalence in diagrammatic language. 
This wholly algebraic equivalence relates the category of tilting modules for $G$ to the singular Hecke category for $W$. 
The first author further conjectured (and proved for $n=2,3$) that in type $\tilde{A}_{n-1}$ there is a $q$-deformation of the equivalence (the \defnemph{quantum Satake equivalence}) involving tilting modules for the quantum group $U_q(\mathfrak{sl}_n)$. 
On the Hecke-categorical side of quantum Satake we have the singular \defnemph{exotic Hecke category}, which is constructed from a $q$-deformation
\begin{equation}
\begin{pmatrix}
 2 & -1 &    &  &  & -q^{-1} \\
-1 &  2 & -1 &  &  &  \\
   & -1 & \ddots & \ddots &   &  \\
   &    & \ddots & \ddots & -1 &  \\
   &    &        & -1 & 2 & -q \\
-q &  &  &  & -q^{-1} & 2
\end{pmatrix} \label{eq:introdeformedcartan} 
\end{equation}
of the usual Cartan matrix of type $\tilde{A}_{n-1}$.

Recently in joint work the first author and Thomas proved the quantum Satake equivalence for all $n$ when $q$ is not a root of unity \cite{eliasthomas}. 
When $q$ is a root of unity, much less is known about the exotic Hecke category, and the quantum Satake equivalence is still conjectural in this case. 
For example, the corresponding canonical basis (the \defnemph{exotic Kazhdan--Lusztig basis}) does \emph{not} coincide with the Kazhdan--Lusztig basis, and has only been calculated in a few cases. 
There is a close relationship between representations of $\mathrm{SL}_n$ in characteristic $p$ and representations of $U_q(\mathfrak{sl}_n)$ at a $p$th root of unity, and we expect an analogous relationship between the ordinary Hecke category in characteristic $p$ and the exotic Hecke category at a $p$th root of unity.

\subsection{Matrix recursion}

In \cite{matrixrecursion} the second author showed that the Hecke category for an affine Weyl group in characteristic $p$ exhibits a form of self-similarity called \defnemph{matrix recursion}.
Roughly speaking, matrix recursion gives a structural relationship between ``large'' and ``small'' objects in the Hecke category. 
A consequence of this relationship is a lower bound on the $p$-Kazhdan--Lusztig basis which can be applied recursively. 

In this paper we extend the matrix recursion functor to the exotic Hecke category at an $l$th root of unity. 
This results in a new lower bound on the exotic Kazhdan--Lusztig basis in terms of the ordinary Kazhdan--Lusztig basis. 

In more detail, fix a positive integer $l$ and let $W$ be the affine Weyl group of type $\tilde{A}_{n-1}$, i.e.~the affine Weyl group associated to the symmetric group $\mathfrak{S}_n$. 
As an affine Weyl group, it has a presentation as a Euclidean reflection group $W \cong \Wfin \ltimes L$, where $\Wfin \cong \mathfrak{S}_n$ is the finite Weyl group and $L$ is the subgroup of translations in the $A_{n-1}$ root lattice. 
The \defnemph{Frobenius map} (or \defnemph{dilation map}) is the homomorphism
\begin{equation}
\begin{aligned}
F : W & \longrightarrow W & & \\
w & \longmapsto w & & \text{for $w \in \Wfin$,} \\
t & \longmapsto t^l & & \text{for $t \in L$}
\end{aligned} \label{eq:introfrobmap}
\end{equation}
which fixes the finite Weyl group and scales translations by a factor of $l$. 
It induces an isomorphism onto its image $\Wl$, the \defnemph{$l$-affine subgroup} of $W$.

Alternatively, recall that there is a standard combinatorial interpretation of elements $w \in W$ as permutations of $\ZZ$ which are $n$-periodic, i.e.~$w(i+n)=w(i)+n$ for all $i \in \ZZ$ (see e.g.~\cite[\S 8.3]{Bjorner-Brenti}). 
Clearly such permutations are entirely determined by their image on the integers $1 \leq i \leq n$. 
Then in this presentation,  the Frobenius map $F: W \rightarrow W$ is defined as follows.
For any $w \in W$, let $w_i,k_i \in \ZZ$ such that $w(i)=w_i+k_i n$ with $1 \leq w_i \leq n$ for all integers $1 \leq i \leq n$.
Then $F(w)$ is defined to be the $n$-periodic permutation which maps $F(w)(i)=w_i +lk_i n$ for all integers $1 \leq i \leq n$. 
It is immediate that $w \in \Wl$ if and only if $l|k_i$ for all integers $1 \leq i \leq n$. 

Consider the group ring $\ZZ W$ as a $(\ZZ\Wl,\ZZ W)$-bimodule. 
As a left $\ZZ\Wl$-module $\ZZ W$ is free, with a basis $\Wlcosets \subset W$ of minimal length representatives for the right cosets $\Wl \backslash W$. 
The \defnemph{matrix recursion representation} $\xi : \ZZ W \rightarrow M_{\Wlcosets}(\ZZ W)$ from \cite{matrixrecursion} is defined as the following composition:
\begin{equation} \label{eq:matrixrecursionrep}
\ZZ W \longrightarrow \End_{\ZZ\Wl}(\ZZ W) \xrightarrow{\sim} M_{|\Wlcosets|}(\ZZ\Wl) \xrightarrow{\sim} M_{|\Wlcosets|}(\ZZ W) \text{.} 
\end{equation}
Here the first homomorphism comes from the right $W$-action on the bimodule $\ZZ W$, 
the second homomorphism is obtained by writing $\ZZ\Wl$-endomorphisms of $\ZZ W$ as matrices with respect to the basis $\Wlcosets$, and
the third homomorphism is just $F^{-1}$ applied to the entries of the matrices. 

As in \cite{matrixrecursion} our central main result is a categorification of the matrix recursion representation \eqref{eq:matrixrecursionrep}. 
For simplicity let us assume below that $l$ is odd. 
Suppose $\Bbbk$ is a field of characteristic $0$, and let $\Bbbk'=\Bbbk(q)$ where $q$ is a primitive $l$th root of unity. 
Let $\mathcal{H}$ denote the exotic Hecke category constructed from the realization $V=\Bbbk' \otimes V_q$ (see Example \ref{exam:realizations}\ref{exam:realizations:3}), whose Cartan matrix is \eqref{eq:introdeformedcartan}.
Similarly let $\mathcal{H}^F$ denote the ordinary Hecke category constructed from the ``boring'' realization $V^F=V_{\rm bore}$ (see Example \ref{exam:realizations}\ref{exam:realizations:1}), whose Cartan matrix is the just the usual affine Cartan matrix of type $\tilde{A}_{n-1}$.
The categorification of $\xi$ is the functor $\Psi$ in the following theorem (see also Theorem~\ref{thm:matrixrecursionfunctor}).  

\begin{thmletter} \label{thm:intro-matrix-recursion}
There is a faithful monoidal left action of $\mathcal{H}^{F,{\rm deg}}$ on $\Kar(\hat{R} \otimes \mathcal{H}^{\rm deg})$. Under this action the latter is ``free of rank $|\Wlcosets|$ after base change'' so its endomorphism category is isomorphic to $\mathcal{M}_{|\Wlcosets|}(\hat{R} \otimes \mathcal{H}^{F,{\rm deg}})$. The right monoidal action of $\mathcal{H}^{{\rm deg}}$ on $\Kar(\hat{R} \otimes \mathcal{H}^{\rm deg})$ induces a faithful monoidal functor 
There is a faithful monoidal functor 
\begin{equation*}
\Psi: \mathcal{H}^{\rm deg} \longrightarrow \mathcal{M}_{|\Wlcosets|}(\hat{R} \otimes \mathcal{H}^{F,{\rm deg}}) \text{,} 
\end{equation*}
which induces the matrix recursion representation on Grothendieck rings.
\end{thmletter}

Here ``${\rm deg}$'' denotes the ``degrading'' of $\mathcal{H}$ and $\mathcal{H}^F$, i.e.~the ungraded category obtained by forgetting the graded structure.
The split Grothendieck rings of $\mathcal{H}$ and $\mathcal{H}^F$ are canonically isomorphic to $\ZZ W$ (the classical limit of the Hecke algebra). Degradings arise because the action of $\mathcal{H}^F$ on $\Kar(\hat{R} \otimes \mathcal{H})$ does not preserve the gradings. However, it preserves a filtration, see \cite[Definition~5.6]{matrixrecursion}.
The target of $\Psi$ is a certain ``matrix category'', constructed in \cite[Definition~6.8]{matrixrecursion}, and involves changing base to a certain complete discrete valuation ring $\hat{R}$ (see Definition~\ref{defn:Rhat}).
Finally $\hat{R} \otimes \mathcal{H}^{F,{\rm deg}}$ is a scalar extension of $\mathcal{H}^{F,{\rm deg}}$ with respect to a certain complete discrete valuation ring $\hat{R}$ (see Definition~\ref{defn:Rhat}).

In a completely analogous manner to \cite{matrixrecursion} we obtain the following new lower bound on the exotic canonical basis (see also Corollary~\ref{cor:matrixrecursionlowerbound}) by reading off the first row of the image of $\Psi$ and decategorifying.
Write $\{\prescript{q}{}{b}_x\}_{x \in W}$ for the exotic Kazhdan--Lusztig basis and $\{b_x\}_{x \in W}$ for the ordinary Kazhdan--Lusztig basis.

\begin{thmletter}[{cf.~\cite[Corollary~6.18]{matrixrecursion}}] \label{thm:intromatrixrecursionlowerbound}
Let $x \in W$. 
Then
\begin{equation*}
\prescript{q}{v=1}{b}_x \in \sum_{\substack{y \in W\\ w \in \Wlcosets\\ F(y)w \leq x}} \ZZ_{\geq 0}F(\prescript{}{v=1}{b}_y) \prescript{}{v=1}{h}_w \text{.}
\end{equation*}
\end{thmletter}

Here the subscript ``$v=1$'' denotes the ungraded form of the corresponding basis in $\ZZ W$.
Unlike in the modular case this lower bound cannot be applied recursively.
This is roughly analogous to how the Frobenius endomorphism for a quantum group at a root of unity behaves (see Remark \ref{rem:matrixrecursionnotrecursive}).

\subsection{Generational philosophy}

In \cite{lw-billiards} Lusztig--Williamson introduced their conjectural ``philosophy of generations'' for the \defnemph{anti-spherical} $p$-Kazhdan--Lusztig basis $\{\prescript{p}{}{d}_x\}$ of an affine Weyl group. 
This posits that there should be a sequence of bases $(\{\prescript{p}{}{d}^k_x\})_{k \geq 0}$ of the anti-spherical module which approximate $\{\prescript{p}{}{d}_x\}$ and satisfy certain nice properties (see \ref{item:gen:1}--\ref{item:genlast} below). 
These give the best hope so far for calculating $\prescript{p}{}{d}_x$ when $x$ is ``large''.
However, even in affine type $A$ we only have a complete definition of these bases for all $x$ and all generations $k>1$ when $n=2$.
Our main results give more evidence that the exotic Kazhdan--Lusztig basis should give these bases for generation $k=2$.

\begin{conjletter}
Let $l=p$ be an odd prime, and let $\{\prescript{q}{}{d}_x\}$ denote the exotic anti-spherical Kazhdan--Lusztig basis. 
Then $\prescript{p}{}{d}^2_x=\prescript{q}{}{d}_x$ for all $x$.
\end{conjletter}

For more detail see Conjectures \ref{conj:2ndgenawayfromwalls} and \ref{conj:exoticbilliards}.

\subsection{Structure of this paper}

This paper relies heavily on \cite{matrixrecursion} and is not meant to be self-contained. 
In particular, although the headline main results are Theorems \ref{thm:intro-matrix-recursion} and \ref{thm:intromatrixrecursionlowerbound} above, most of this paper is devoted to constructing a categorification of the Frobenius map \eqref{eq:introfrobmap} in Theorem \ref{thm:frobfunctor} (cf.~\cite[Theorem~4.20]{matrixrecursion}).
This essentially has to be done from scratch, as we cannot use the presentation of $W$ as a Euclidean reflection group to reason about exotic realizations.
Once the Frobenius functor is constructed, the arguments in \cite[\S\S 5--6]{matrixrecursion} follow with little extra work. 

\subsection{Acknowledgments}

During the initial work on this paper, the first author was supported by NSF grant DMS-1553032, which also supported a visit of the second author. The second author is grateful for financial support from EPSRC (EP/W007509/1).

\subsection{Research methodology}

There was no use of AI in this paper, either in the research or the writing.

\section{Preliminaries}

We fix some notation regarding Coxeter groups, Hecke algebras, realizations, and Hecke categories. 

\subsection{Coxeter systems and Hecke algebras}

Let $(W,S)$ be a Coxeter system. 
For distinct $s,t \in S$ we write $m_{st}=m_{ts}$ to denote the order of $st$. 
We call elements of $S$ \defnemph{simple reflections}. 
More generally, a \defnemph{reflection} in $W$ is a conjugate of a simple reflection. 

An \defnemph{expression} in $S$ is a finite sequence $\underline{x} = \underline{r_1 r_2 \dotsm r_m}$ of simple reflections of $W$ written using an underline. 
We use the non-underlined counterpart of an expression to denote the product of these generators in $W$, i.e.~$x = r_1r_2 \dotsm r_m \in W$. 
We write $\len(\underline{x}) = m$ for the length of the expression $\underline{x}$. 
As $W$ is a Coxeter group, it is equipped with a length function $\len : W \rightarrow \ZZ_{\geq 0}$ and a closely related partial order $\leq$ on $W$ called the Bruhat
order. 
We call $\underline{x}$ a reduced expression (or \defnemph{rex}) for $x$ when $\len(\underline{x}) = \len(x)$. 
We note that the degenerate case of an expression of length $0$ is also an expression (the \defnemph{empty expression} $\emptexpr$), which is the unique rex for the identity element in $W$.

\subsection{Hecke algebras}

We write $\mathbf{H}=\mathbf{H}(W,S)$ for the Hecke algebra of $W$, i.e.~the $\mathbb{Z}[v^{\pm 1}]$-algebra with generators $\{h_x\}_{x \in W}$ subject to relations
\begin{align}
h_s^2 & =1+(v^{-1}-v)h_s && \text{for all $s \in S$,} \label{eq:heckealgquadrel} \\
h_x h_y & = h_{xy} && \text{for all $x,y \in W$ such that $\len(xy)=\len(x)+\len(y)$.}
\end{align}
It follows from these relations that $\{h_x\}_{x \in W}$ form a $\mathbb{Z}[v^{\pm 1}]$-basis for $\mathbb{H}$, known as the \defnemph{standard basis}. 


The \defnemph{bar involution} or \defnemph{dualization map} $(\overline{\phantom{h}}):\mathbf{H} \longrightarrow \mathbf{H}$ is the ring homomorphism defined by the following action
\begin{equation}
\begin{split}
\overline{v} & = v^{-1} \text{,} \\
\overline{h_x} & = (h_{x^{-1}})^{-1} \text{.}
\end{split}
\end{equation}
For each $s \in S$ we define $b_s=h_s+v$, which is self-dual. 
The set $\{b_s\}_{s \in S}$ forms another set of generators for $\mathbf{H}$ as a $\mathbb{Z}[v^{\pm 1}]$-algebra. 


For any expression $\expr{x}=\expr{r_1 r_2\dotsm r_m}$ let $b_{\expr{x}}=b_{r_1} b_{r_2} \dotsm b_{r_m}$. 
We also write $c_{\expr{x}}=1 \otimes b_{\expr{x}}$ for the image of $b_{\expr{x}}$ in the antispherical module.
The elements $\{b_{\expr{x}}\}$ are called \defnemph{Bott--Samelson elements}. 
It is immediate that the Bott--Samelson elements are all self-dual. 
If we fix a choice of reduced expression for each element of $W$, then the corresponding Bott--Samelson elements form a self-dual basis for $\mathbf{H}$. 
A more canonical basis is the Kazhdan--Lusztig basis $\{b_x\}_{x \in W}$, uniquely characterized as the unique self-dual elements for which
\begin{equation}
b_x \in h_x + \sum_{y<x} v\mathbb{Z}[v] h_y \text{.} 
\end{equation}

\subsection{Realizations}


To construct a diagrammatic Hecke category, we must fix a \defnemph{realization} of our Coxeter system $(W,S)$, which generalizes the concept of a reflection representation. 
Realizations were first introduced in the diagrammatic setting in \cite{dihedralcathedral,EW-SoergelCalc}, but our definition here more closely follows \cite{rlz-rmks}.


\begin{defn}
Let $\Bbbk$ be a commutative domain, and let $(W,S)$ be a Coxeter system.
A \defnemph{$\Bbbk$-valued Cartan matrix} for $(W,S)$ is an $S \times S$ matrix $A=(a_{st})_{s,t \in S}$ with entries in $\Bbbk$ satisfying the following conditions:
\begin{enumerate}[label=(\roman*)]
\item $a_{ss}=2$ for all $s \in S$;

\item For all distinct $s,t \in S$ such that $m_{st}<\infty$,
\begin{equation} \label{eq:minpolycond}
\begin{aligned}
\Psi_{m_{st}}(a_{st} a_{ts})& =0 & &\text{if $m_{st}>2$,} \\
a_{st}=a_{ts}& =0 & & \text{if $m_{st}=2$,}
\end{aligned}
\end{equation}
where $\Psi_{m_{st}}$ denotes the minimal polynomial of $4\cos^2(\pi/m_{st})$ over $\QQ$ (see \cite[(15)]{2colJW}).
\end{enumerate}
\end{defn}

\begin{defn}
Let $(a_{st})_{s,t \in S}$ be a $\Bbbk$-valued Cartan matrix for a Coxeter system $(W,S)$.
We say that $(a_{st})_{s,t \in S}$ is \defnemph{balanced} if for all distinct $s,t \in S$ such that $m_{st}$ is odd, we have 
\begin{gather}
a_{st}=a_{ts}\text{,} \\
\Psi_{m_{st}}'(-a_{st})=\Psi_{m_{st}}'(-a_{ts})=0 \text{,}
\end{gather}
where $\Psi_{m_{st}}'$ denotes the minimal polynomial of $2\cos(\pi/m_{st})$ over $\QQ$ (see \cite[Corollary~2.5]{rlz-rmks}).
\end{defn}

Given a Cartan matrix $(a_{st})_{s,t \in S}$, for all distinct $s,t \in S$ with $m_{st}$ odd it will be convenient for us to define the scalars
\begin{equation} \label{eq:rotscalar}
\lambda_{s,t}=-\frac{a_{st}}{\sqrt{a_{st}a_{ts}}} \text{,}
\end{equation}
where the square root is chosen so that $\Psi'_{m_{st}}(\sqrt{a_{st}a_{ts}})=0$. 
By \cite[Theorem~2.3]{rlz-rmks} this is exactly the scalar called $[m_{st}-1]_s$ in \cite{dihedralcathedral,EW-SoergelCalc,ew-loccalc}. 
These scalars control \emph{rotation} of the two-colored braid generators in the next subsection.
It is easy to check that $\lambda_{s,t}\lambda_{t,s}=1$ and that $\lambda_{s,t}=\lambda_{t,s}=1$ if the underlying realization is balanced.



\begin{exam} \label{exam:cartanentries}
Let $(a_{st})_{s,t \in S}$ be a $\Bbbk$-valued Cartan matrix, and suppose $s,t \in S$ are distinct such that $m=m_{st}<\infty$. 
When $4\cos^2(\pi/m)$ is an integer, checking \eqref{eq:minpolycond} is easy.
\begin{itemize}
\item If $m=2$, then \eqref{eq:minpolycond} directly states that $a_{st}=a_{ts}=0$.

\item If $m=3$, then $4\cos^2(\pi/3)=1$, so $\Psi_3(x)=x-1$ and $a_{st}a_{ts}=1$. 
Moreover we have $\lambda_{s,t}=-a_{st}$ and $\lambda_{t,s}=-a_{ts}=\lambda^{-1}_{s,t}$.

\item If $m=4$, then $4\cos^2(\pi/4)=2$, so $\Psi_4(x)=x-2$ and $a_{st}a_{ts}=2$.

\item If $m=6$, then $4\cos^2(\pi/6)=3$, so $\Psi_6(x)=x-3$ and $a_{st}a_{ts}=3$.
\end{itemize}
If in addition $(a_{st})_{s,t \in S}$ is balanced, then when $m=3$ we have $2\cos(\pi/3)=1$, so $\Psi_3'(x)=x-1$ and $a_{st}=a_{ts}=-1$. 
\end{exam}

\begin{defn}
A \defnemph{realization} of $(W,S)$ over $\Bbbk$ consists of a free finite-rank $\Bbbk$-module $V$ along with subsets $\{\alpha_s : s \in S\} \subset V$ and $\{\alpha_s^\vee : s \in S\} \subset V^* = \Hom(V,\Bbbk)$ (called simple roots and coroots respectively) such that the matrix $(\langle \alpha_s^\vee, \alpha_t\rangle)_{s,t \in S}$ is a $\Bbbk$-valued Cartan matrix of $(W,S)$.
\end{defn}

Note that there is no assumption that the simple roots span $V$ or are linearly independent (and similarly for the coroots in $V^*$). 
When the simple roots do span $V$, then the coroots are determined uniquely by the Cartan matrix. 

Realizations give rise to a reflection representation in the following way.

\begin{prop}[{\cite[Proposition~1.4]{rlz-rmks}}] \label{prop:repfromrlz}
Let $V$ be a realization. 
Then the assignments
\begin{align*}
s(x)& =x-\langle \alpha_s^\vee, x\rangle \alpha_s \text{,} & s(y)& =y-\langle y,\alpha_s \rangle \alpha_s^\vee
\end{align*}
for any $s \in S$, $x \in V$, and $y \in V^\ast$ define dual representations of $W$ on $V$ and $V^\ast$ respectively.
\end{prop}

We note that in general we do not assume that this reflection representation is faithful.

When $V$ is a realization over $\Bbbk$, and $\Bbbk'$ is a commutative $\Bbbk$-algebra with no zero divisors, then the \defnemph{base change} $V_{\Bbbk'}=\Bbbk' \otimes_{\Bbbk} V $ is a realization over $\Bbbk'$ (with the natural choice of roots and coroots). 
The Cartan matrix of the base change is just the base change of the Cartan matrix. 
When $\Bbbk'$ is also a quotient of $\Bbbk$ we call this process \defnemph{specialization}.

\subsection{Unbalanced Hecke categories}

\label{sec:unbalheckecat}

%

We will assume that the reader is already familiar with the diagrammatic construction of Hecke categories in the balanced case, which can be found in \cite{EW-SoergelCalc} or \cite{emtw}.
We summarize here what must be changed for the general \emph{unbalanced} case, which can be found in \cite[\S 7.2]{ew-loccalc}.

Let $V$ be a realization of $(W,S)$ over $\Bbbk$, and let $R=\Sym(V)$ be the symmetric algebra of $V$, which we think of as a graded algebra with $\deg V=2$. 
The diagrammatic Bott--Samelson category $\mathcal{H}_{\rm BS}:=\mathcal{H}_{\rm BS}(V)$ is a $\Bbbk$-linear strict monoidal category enriched over $R$-modules with the following (diagrammatic) presentation.
\begin{itemize}
\item The objects of $\mathcal{H}_{\rm BS}$ are the Bott--Samelson objects $B_{\expr{x}}$, indexed by expressions $\expr{x}$ in $S$, with tensor product $B_{\expr{x}} \otimes B_{\expr{y}}=B_{\expr{x y}}$. 

\item The morphisms in $\mathcal{H}_{\rm BS}$ are generated (under $\Bbbk$-linear combinations, compositions, and tensor products) by the following elementary morphisms. 
We depict these morphisms as string diagrams, with the bottom and top boundaries corresponding to the domain and codomain respectively.
Vertical and horizontal concatenation of diagrams correspond to composition and the tensor product of morphisms respectively.
In the diagrams below $s$ is colored red and $t$ is colored blue.
\begin{itemize}
\item For each homogeneous $f \in R$, there is a morphism 
\begin{gather*}
f:B_{\emptexpr} \longrightarrow B_{\emptexpr} \\
\begin{tikzpicture}[baseline=(origin)]
\coordinate (origin) at (0,0) {};
\node[circle, dashed, minimum size=0.5cm] (spacer) at (origin) {$f$};
\end{tikzpicture}
\end{gather*}
of degree $\deg(f)$.

\item For each $s \in S$ there are morphisms 
\begin{align*}
\begin{gathered}
{\rm dot}_s : B_{\expr{s}} \longrightarrow B_{\emptexpr} \text{,} \\
\begin{tikzpicture}[scale=0.5,baseline=(uni.center)]
    \node[dot, fill=red] (uni) at (0,0) {};
    \node[circle, minimum size=1cm] (spacer) at (uni) {};
    \path (uni.center) ++(0,-1) coordinate (unibot);
    \draw[red, line width=\stringwidth] (uni.center) to (unibot);
\end{tikzpicture}
\end{gathered} & & 
\begin{gathered}
\overline{{\rm dot}_s} : B_{\emptexpr} \longrightarrow B_{\expr{s}} \\
\begin{tikzpicture}[xscale=0.5,yscale=-0.5,baseline=(uni.center)]
    \node[dot, fill=red] (uni) at (0,0) {};
    \path (uni.center) ++(0,-1) coordinate (unibot);
    \node[circle, minimum size=1cm] (spacer) at (uni) {};
    \draw[red, line width=\stringwidth] (uni.center) to (unibot);
\end{tikzpicture}
\end{gathered} &
\end{align*}
of degree $1$ and 
\begin{align*}
\begin{gathered}
{\rm fork}_s : B_{\expr{ss}} \longrightarrow B_{\expr{s}} \text{,} \\
\begin{gathered}
\begin{tikzpicture}[scale=0.8]
  \clip (-0.75cm,-0.5cm)
  rectangle (0.75cm,0.5cm);
 \draw[line width=\stringwidth, red](0,0)to [out=-30, in =90] (10pt,-15pt);
 \draw[line width=\stringwidth, red](0,0)to [out=-150, in =90] (-10pt,-15pt);
 \draw[line width=\stringwidth, red](0,0)--++(90:1);
 \end{tikzpicture}
\end{gathered}
\end{gathered} & &
\begin{gathered}
\overline{{\rm fork}_s} : B_{\expr{s}} \longrightarrow B_{\expr{ss}} \\
\begin{gathered}
\begin{tikzpicture}[xscale=0.8,yscale=-0.8]
  \clip (-0.75cm,-0.5cm)
  rectangle (0.75cm,0.5cm);
 \draw[line width=\stringwidth, red](0,0)to [out=-30, in =90] (10pt,-15pt);
 \draw[line width=\stringwidth, red](0,0)to [out=-150, in =90] (-10pt,-15pt);
 \draw[line width=\stringwidth, red](0,0)--++(90:1);
 \end{tikzpicture}
\end{gathered}
\end{gathered} &
\end{align*}
of degree $-1$.

\item For each pair $(s,t) \in S \times S$ with $s \neq t$ and $m_{st}$ even, there is a morphism
\begin{gather*}
\begin{gathered}
{\rm braid}_{s,t} : B_{\underbrace{\scriptstyle\expr{sts \dotsm t}}_{m_{st}}} \longrightarrow B_{\underbrace{\scriptstyle\expr{tst \dotsm s}}_{m_{st}}} \\
\begin{gathered}
\begin{tikzpicture}[yscale=1.0,xscale=1.8]
%
   \draw[line width=\stringwidth, blue](0,0)to [out=162, in =-90] (+0.5+-1 ,0.6);
    \draw[line width=\stringwidth , blue](0,0)to [out=90, in =-90] (+0.5+-0.5 ,0.6);
%
%
%
    \draw[line width=\stringwidth, blue](0,0)to [out=-18, in=90] (0.0+0.5 ,-0.6);
%
%
%
%
%
%
%
    \draw[line width=\stringwidth , blue](0,0)to [out=-126, in=90] (+0.5+-0.75 ,-0.6);
%
%
%
    \draw[line width=\stringwidth , red](0,0)to [out=126, in =-90] (+0.5+-0.75 ,0.6);
     \draw[line width=\stringwidth, red](0,0)to [out=18, in =-90] (0.0+0.5 ,0.6);
    \draw[line width=\stringwidth, red](0,0)to [out=-162, in=90] (+0.5+-1 ,-0.6);
    \draw[line width=\stringwidth , red](0,0)to [out=-90, in=90] (+0.5+-0.5 ,-0.6);
   \draw(0.25,0.45) node {$\dots$}; 
      \draw(0.25,-0.45) node {$\dots$}; 
 \end{tikzpicture}
\end{gathered}
\end{gathered}
\end{gather*}
of degree $0$ called an \defnemph{even braid morphism}.

\item 
For each pair $(s,t) \in S \times S$ with $s \neq t$ and $m_{st}$ odd, there are morphisms
\begin{align*}
\begin{gathered}
{\rm braid}_{\braiddot{s},t} : B_{\underbrace{\scriptstyle\expr{sts \dotsm s}}_{m_{st}}} \longrightarrow B_{\underbrace{\scriptstyle\expr{tst \dotsm t}}_{m_{st}}} \text{,} \\
\begin{gathered}
\begin{tikzpicture}[yscale=1.5,xscale=1.8]
%
   \draw[line width=\stringwidth, blue](0,0)to [out=162, in =-90] (+0.5+-1 ,0.6);
    \draw[line width=\stringwidth , blue](0,0)to [out=90, in =-90] (+0.5+-0.5 ,0.6);
%
%
%
     \draw[line width=\stringwidth, blue](0,0)to [out=18, in =-90] (0.0+0.5 ,0.6);
%
%
%
%
%
%
%
    \draw[line width=\stringwidth , blue](0,0)to [out=-126, in=90] (+0.5+-0.75 ,-0.6);
%
%
%
     \draw[line width=\stringwidth, red](0,0)to [out=-18, in=90] (0.0+0.5 ,-0.6);
    \draw[line width=\stringwidth, red](0,0)to [out=-162, in=90] (+0.5+-1 ,-0.6);
    \draw[line width=\stringwidth , red](0,0)to [out=-90, in=90] (+0.5+-0.5 ,-0.6);
    \draw[line width=\stringwidth , red](0,0)to [out=126, in =-90] (+0.5+-0.75 ,0.6);
    \node[braiddot,fill=red] (braiddot) at (0,0) {};
   \draw(0.25,0.45) node {$\dots$}; 
      \draw(0.25,-0.45) node {$\dots$}; 
 \end{tikzpicture}
\end{gathered}
\end{gathered} & &
\begin{gathered}
{\rm braid}_{s,\braiddot{t}} : B_{\underbrace{\scriptstyle\expr{sts \dotsm s}}_{m_{st}}} \longrightarrow B_{\underbrace{\scriptstyle\expr{tst \dotsm t}}_{m_{st}}} \\
\begin{gathered}
\begin{tikzpicture}[yscale=1.5,xscale=1.8]
     \draw[line width=\stringwidth, red](0,0)to [out=-18, in=90] (0.0+0.5 ,-0.6);
    \draw[line width=\stringwidth, red](0,0)to [out=-162, in=90] (+0.5+-1 ,-0.6);
    \draw[line width=\stringwidth , red](0,0)to [out=-90, in=90] (+0.5+-0.5 ,-0.6);
    \draw[line width=\stringwidth , red](0,0)to [out=126, in =-90] (+0.5+-0.75 ,0.6);
   \draw[line width=\stringwidth, blue](0,0)to [out=162, in =-90] (+0.5+-1 ,0.6);
    \draw[line width=\stringwidth , blue](0,0)to [out=90, in =-90] (+0.5+-0.5 ,0.6);
%
%
%
%
     \draw[line width=\stringwidth, blue](0,0)to [out=18, in =-90] (0.0+0.5 ,0.6);
%
%
%
%
%
%
%
    \draw[line width=\stringwidth , blue](0,0)to [out=-126, in=90] (+0.5+-0.75 ,-0.6);
    \node[braiddot,fill=blue] (braiddot) at (0,0) {};
   \draw(0.25,0.45) node {$\dots$}; 
      \draw(0.25,-0.45) node {$\dots$}; 
 \end{tikzpicture}
\end{gathered}
\end{gathered}
\end{align*}
of degree $0$ called \defnemph{odd braid morphisms}.
\end{itemize}


\item The generators above are subject to a number of relations, which are modifications of the usual relations in the balanced case (see e.g.~\cite[(10.7), (10.12)--(10.15)]{emtw}).
All relations in the balanced case which do not involve any odd braid morphisms carry over to the unbalanced case without change. 

For each pair $(s,t) \in S \times S$ with $s \neq t$ and $m_{st}$ odd, we have the following relations:
\begin{equation}
\begin{gathered}
\begin{tikzpicture}[yscale=1.5,xscale=1.8]
     \draw[line width=\stringwidth, red](0,0)to [out=-18, in=90] (0.0+0.5 ,-0.6);
    \draw[line width=\stringwidth, red](0,0)to [out=-162, in=90] (+0.5+-1 ,-0.6);
    \draw[line width=\stringwidth , red](0,0)to [out=-90, in=90] (+0.5+-0.5 ,-0.6);
    \draw[line width=\stringwidth , red](0,0)to [out=126, in =-90] (+0.5+-0.75 ,0.6);
   \draw[line width=\stringwidth, blue](0,0)to [out=162, in =-90] (+0.5+-1 ,0.6);
    \draw[line width=\stringwidth , blue](0,0)to [out=90, in =-90] (+0.5+-0.5 ,0.6);
%
%
%
%
     \draw[line width=\stringwidth, blue](0,0)to [out=18, in =-90] (0.0+0.5 ,0.6);
%
%
%
%
%
%
%
    \draw[line width=\stringwidth , blue](0,0)to [out=-126, in=90] (+0.5+-0.75 ,-0.6);
    \node[braiddot,fill=blue] (braiddot) at (0,0) {};
   \draw(0.25,0.45) node {$\dots$}; 
      \draw(0.25,-0.45) node {$\dots$}; 
 \end{tikzpicture}
\end{gathered}
=
\lambda_{s,t}
\begin{gathered}
\begin{tikzpicture}[yscale=1.5,xscale=1.8]
%
   \draw[line width=\stringwidth, blue](0,0)to [out=162, in =-90] (+0.5+-1 ,0.6);
    \draw[line width=\stringwidth , blue](0,0)to [out=90, in =-90] (+0.5+-0.5 ,0.6);
%
%
%
     \draw[line width=\stringwidth, blue](0,0)to [out=18, in =-90] (0.0+0.5 ,0.6);
%
%
%
%
%
%
%
    \draw[line width=\stringwidth , blue](0,0)to [out=-126, in=90] (+0.5+-0.75 ,-0.6);
%
%
%
     \draw[line width=\stringwidth, red](0,0)to [out=-18, in=90] (0.0+0.5 ,-0.6);
    \draw[line width=\stringwidth, red](0,0)to [out=-162, in=90] (+0.5+-1 ,-0.6);
    \draw[line width=\stringwidth , red](0,0)to [out=-90, in=90] (+0.5+-0.5 ,-0.6);
    \draw[line width=\stringwidth , red](0,0)to [out=126, in =-90] (+0.5+-0.75 ,0.6);
    \node[braiddot,fill=red] (braiddot) at (0,0) {};
   \draw(0.25,0.45) node {$\dots$}; 
      \draw(0.25,-0.45) node {$\dots$}; 
 \end{tikzpicture}
\end{gathered} \label{eq:oddbraidscaling}
\end{equation}
where $\lambda_{s,t}$ is the scalar defined in \eqref{eq:rotscalar},

\begin{equation}
\begin{gathered}
\begin{tikzpicture}[yscale=1.5,xscale=1.8]
   \draw[line width=\stringwidth, blue](0,0)to [out=162, in =0] (-0.4,0.2) to [out=180,in=90] (-0.75,-0.6);  
    \draw[line width=\stringwidth , blue](0,0)to [out=90, in =-90] (+0.5+-0.5 ,0.6);
%
%
%
     \draw[line width=\stringwidth, blue](0,0)to [out=18, in =-90] (0.0+0.5 ,0.6);
%
%
%
%
%
%
%
    \draw[line width=\stringwidth , blue](0,0)to [out=-126, in=90] (+0.5+-0.75 ,-0.6);
    \draw[line width=\stringwidth, blue] (0,0) to [out=-54, in=90] (0.25,-0.6);
%
%
%
     \draw[line width=\stringwidth, red](0,0)to [out=-18, in=180] (0.4,-0.2) to [out=0,in=-90] (0.75,0.6); 
    \draw[line width=\stringwidth, red](0,0)to [out=-162, in=90] (+0.5+-1 ,-0.6);
    \draw[line width=\stringwidth , red](0,0)to [out=126, in =-90] (+0.5+-0.75 ,0.6);
    \node[braiddot,fill=red] (braiddot) at (0,0) {};
   \draw(0.25,0.45) node {$\dots$}; 
      \draw(0,-0.45) node {$\dots$}; 
 \end{tikzpicture}
\end{gathered}
=
\begin{gathered}
\begin{tikzpicture}[yscale=-1.5,xscale=1.8]
\coordinate (origin) at (0,0);
   \draw[line width=\stringwidth, blue](0,0)to [out=162, in =-90] (+0.5+-1 ,0.6);
    \draw[line width=\stringwidth , blue](0,0)to [out=90, in =-90] (+0.5+-0.5 ,0.6);
%
%
%
     \draw[line width=\stringwidth, blue](0,0)to [out=18, in =-90] (0.0+0.5 ,0.6);
%
%
%
%
%
%
%
    \draw[line width=\stringwidth , blue](0,0)to [out=-126, in=90] (+0.5+-0.75 ,-0.6);
%
%
%
     \draw[line width=\stringwidth, red](0,0)to [out=-18, in=90] (0.0+0.5 ,-0.6);
    \draw[line width=\stringwidth, red](0,0)to [out=-162, in=90] (+0.5+-1 ,-0.6);
    \draw[line width=\stringwidth , red](0,0)to [out=-90, in=90] (+0.5+-0.5 ,-0.6);
    \draw[line width=\stringwidth , red](0,0)to [out=126, in =-90] (+0.5+-0.75 ,0.6);
    \node[braiddot,fill=red] (braiddot) at (0,0) {};
   \draw(0.25,0.45) node {$\dots$}; 
      \draw(0.25,-0.45) node {$\dots$}; 
 \end{tikzpicture}
\end{gathered}
=
\begin{gathered}
\begin{tikzpicture}[yscale=1.5,xscale=-1.8]
   \draw[line width=\stringwidth, blue](0,0)to [out=162, in =0] (-0.4,0.2) to [out=180,in=90] (-0.75,-0.6);  
    \draw[line width=\stringwidth , blue](0,0)to [out=90, in =-90] (+0.5+-0.5 ,0.6);
%
%
%
     \draw[line width=\stringwidth, blue](0,0)to [out=18, in =-90] (0.0+0.5 ,0.6);
%
%
%
%
%
%
%
    \draw[line width=\stringwidth , blue](0,0)to [out=-126, in=90] (+0.5+-0.75 ,-0.6);
    \draw[line width=\stringwidth, blue] (0,0) to [out=-54, in=90] (0.25,-0.6);
%
%
%
     \draw[line width=\stringwidth, red](0,0)to [out=-18, in=180] (0.4,-0.2) to [out=0,in=-90] (0.75,0.6); 
    \draw[line width=\stringwidth, red](0,0)to [out=-162, in=90] (+0.5+-1 ,-0.6);
    \draw[line width=\stringwidth , red](0,0)to [out=126, in =-90] (+0.5+-0.75 ,0.6);
    \node[braiddot,fill=red] (braiddot) at (0,0) {};
   \draw(0.25,0.45) node {$\dots$}; 
      \draw(0,-0.45) node {$\dots$}; 
 \end{tikzpicture}
\end{gathered} \text{,}
\end{equation}

\begin{equation}
\begin{gathered}
\begin{tikzpicture}[yscale=1.25,xscale=1.8]
\coordinate (topbraid) at (0,0.6);
\path (topbraid) ++(-0.375,0.6) coordinate (top1);
\path (topbraid) ++(-0.125,0.6) coordinate (top2);
\path (topbraid) ++(0.125,0.6) coordinate (top3);
\path (topbraid) ++(0.375,0.6) coordinate (top4);
\path (topbraid) ++(0.625,0.6) coordinate (top5);
\path (topbraid) ++(-0.375,-0.6) coordinate (midtop1);
\path (topbraid) ++(-0.125,-0.6) coordinate (midtop2);
\path (topbraid) ++(0.125,-0.6) coordinate (midtop3);
\path (topbraid) ++(0.375,-0.6) coordinate (midtop4);
\path (topbraid) ++(0.625,-0.6) coordinate (midtop5);
\path (topbraid) ++(0.28,0) coordinate (topright);
\path (topbraid) ++(-0.35,0) coordinate (topleft);
\coordinate (botbraid) at (0,-0.6);
\path (botbraid) ++(-0.375,0.6) coordinate (midbot1);
\path (botbraid) ++(-0.125,0.6) coordinate (midbot2);
\path (botbraid) ++(0.125,0.6) coordinate (midbot3);
\path (botbraid) ++(0.375,0.6) coordinate (midbot4);
\path (botbraid) ++(0.625,0.6) coordinate (midbot5);
\path (botbraid) ++(-0.375,-0.6) coordinate (bot1);
\path (botbraid) ++(-0.125,-0.6) coordinate (bot2);
\path (botbraid) ++(0.125,-0.6) coordinate (bot3);
\path (botbraid) ++(0.375,-0.6) coordinate (bot4);
\path (botbraid) ++(0.625,-0.6) coordinate (bot5);
\path (botbraid) ++(0.28,0) coordinate (botright);
\path (botbraid) ++(-0.35,0) coordinate (botleft);
\coordinate (mid0) at (-0.625,0);
\path (mid0) ++(-0.3,0) coordinate (left);
   \draw[line width=\stringwidth, blue] (topbraid) to [out=144, in =-90] (top1);
    \draw[line width=\stringwidth , blue] (topbraid) to  [out=0,in=-90] (top5); 
     \draw[line width=\stringwidth, blue] (topbraid) to [out=-144, in =90] (midtop1);
   \draw[line width=\stringwidth, blue] (botbraid) to [out=144, in =-90] (midbot1);
    \draw[line width=\stringwidth , blue] (botbraid) to  [out=0,in=90] (bot5); 
     \draw[line width=\stringwidth, blue] (botbraid) to [out=-144, in =90] (bot1);
     \draw[line width=\stringwidth, red] (topbraid) to [out=36, in=-90] (top4);
    \draw[line width=\stringwidth, red] (topbraid) to [out=-36, in=90] (midtop4);
    \draw[line width=\stringwidth , red] (topbraid) to [out=108, in=-90] (top2);
    \draw[line width=\stringwidth , red] (topbraid) to [out=-108, in =90] (midtop2);
    \draw[line width=\stringwidth, red] (topbraid) to (topleft) to [out=180,in=60] (mid0);
     \draw[line width=\stringwidth, red] (botbraid) to [out=36, in=-90] (midbot4);
    \draw[line width=\stringwidth, red] (botbraid) to [out=-36, in=90] (bot4);
    \draw[line width=\stringwidth , red] (botbraid) to [out=108, in=-90] (midbot2);
    \draw[line width=\stringwidth , red] (botbraid) to [out=-108, in =90] (bot2);
    \draw[line width=\stringwidth, red] (botbraid) to (botleft) to [out=180,in=-60] (mid0);
    \draw[line width=\stringwidth, red] (mid0) to (left);
    \node[braiddot,fill=red] (topbraiddot) at (topbraid) {};
    \node[braiddot,fill=red] (botbraiddot) at (botbraid) {};
   \path (topbraid) ++(0.125,0.45) node {$\dots$}; 
      \path (topbraid) ++(0.125,-0.45) node {$\dots$}; 
   \path (botbraid) ++(0.125,0.45) node {$\dots$}; 
      \path (botbraid) ++(0.125,-0.45) node {$\dots$}; 
 \end{tikzpicture}
\end{gathered}
=
\begin{gathered}
\begin{tikzpicture}[yscale=1.5,xscale=1.8]
\coordinate (origin) at (0,0);
\path (origin) ++(-0.375,0.6) coordinate (top1);
\path (origin) ++(-0.125,0.6) coordinate (top2);
\path (origin) ++(0.125,0.6) coordinate (top3);
\path (origin) ++(0.375,0.6) coordinate (top4);
\path (origin) ++(0.625,0.6) coordinate (top5);
\path (origin) ++(-0.375,-0.6) coordinate (bot1);
\path (origin) ++(-0.125,-0.6) coordinate (bot2);
\path (origin) ++(0.125,-0.6) coordinate (bot3);
\path (origin) ++(0.375,-0.6) coordinate (bot4);
\path (origin) ++(0.625,-0.6) coordinate (bot5);
\path (origin) ++(0.28,0) coordinate (right);
\path (origin) ++(-0.625,0) coordinate (left);
   \draw[line width=\stringwidth, blue] (origin) to [out=144, in =-90] (top1);
    \draw[line width=\stringwidth , blue] (origin) to  (right) edge[out=60,in=-90] (top5) edge[out=-60,in=90] (bot5);
     \draw[line width=\stringwidth, blue] (origin) to [out=-144, in =90] (bot1);
     \draw[line width=\stringwidth, red] (origin) to [out=36, in=-90] (top4);
    \draw[line width=\stringwidth, red] (origin) to [out=-36, in=90] (bot4);
    \draw[line width=\stringwidth , red] (origin) to [out=108, in=-90] (top2);
    \draw[line width=\stringwidth , red] (origin) to [out=-108, in =90] (bot2);
    \draw[line width=\stringwidth, red] (origin) to (left);
    \node[braiddot,fill=red] (braiddot) at (0,0) {};
   \draw(0.125,0.45) node {$\dots$}; 
      \draw(0.125,-0.45) node {$\dots$}; 
 \end{tikzpicture}
\end{gathered} \text{,}
\end{equation}

\begin{equation}
\begin{gathered}
\begin{tikzpicture}[yscale=1.5,xscale=1.8]
%
   \draw[line width=\stringwidth, blue](0,0)to [out=162, in =-90] (+0.5+-1 ,0.6);
    \draw[line width=\stringwidth , blue](0,0)to [out=90, in =-90] (+0.5+-0.5 ,0.6);
%
%
%
     \draw[line width=\stringwidth, blue](0,0)to [out=18, in =-90] (0.0+0.5 ,0.4) node[dot,fill=blue] {};
%
%
%
%
%
%
%
    \draw[line width=\stringwidth , blue](0,0)to [out=-126, in=90] (+0.5+-0.75 ,-0.6);
%
%
%
     \draw[line width=\stringwidth, red](0,0)to [out=-18, in=90] (0.0+0.5 ,-0.6);
    \draw[line width=\stringwidth, red](0,0)to [out=-162, in=90] (+0.5+-1 ,-0.6);
    \draw[line width=\stringwidth , red](0,0)to [out=-90, in=90] (+0.5+-0.5 ,-0.6);
    \draw[line width=\stringwidth , red](0,0)to [out=54, in =-90] (+0.25 ,0.6);
    \node[braiddot,fill=red] (braiddot) at (0,0) {};
   \draw(-0.25,0.45) node {$\dots$}; 
      \draw(0.25,-0.45) node {$\dots$}; 
 \end{tikzpicture}
\end{gathered}
=
\begin{gathered}
\begin{tikzpicture}[yscale=1.5,xscale=1.8]
%
\draw[line width=\stringwidth, red] (-0.5,-0.6) to (-0.5,0.4) node[dot,fill=red] {};
\draw[line width=\stringwidth, blue] (-0.25,-0.6) to (-0.25,0.6);
\draw[line width=\stringwidth, red] (0,-0.6) to (0,0.6);
\draw(0.25,-0.45) node {$\dots$}; 
\draw(0.25,0.45) node {$\dots$}; 
\draw[line width=\stringwidth, red] (0.5,-0.6) to (0.5,0.6);
\node[draw,rectangle, minimum width=2.25cm, minimum height=0.75cm,fill=white] (0,0) {$\mathcal{JW}_{s,t}$};
 \end{tikzpicture}
\end{gathered}
=
\begin{gathered}
\begin{tikzpicture}[yscale=1.5,xscale=1.8]
%
\draw[line width=\stringwidth, red] (-0.5,-0.6) to (-0.5,-0.2) node[dot,fill=red] {};
\draw[line width=\stringwidth, blue] (-0.25,-0.6) to (-0.25,0.6);
\draw[line width=\stringwidth, red] (0,-0.6) to (0,0.6);
\draw(0.25,0) node {$\dots$}; 
\draw[line width=\stringwidth, red] (0.5,-0.6) to (0.5,0.6);
 \end{tikzpicture}
\end{gathered}
+
\dotsb \label{eq:unbalJW}
\end{equation}
where $\mathcal{JW}_{s,t}:=\mathcal{JW}_{m_{st}-1,s,t}$ is the degree $0$ Jones--Wenzl morphism defined in \cite[\S 3.3]{ew-loccalc}.

Finally as in the balanced setting there is a Zamolodchikov relation for every finite parabolic rank $3$ subsystem. 
Outside of type $H_3$ this relation is obtained by coloring the odd braids in the corresponding balanced Zamolochikov relation (see e.g.~\cite[(5.8)--(5.12)]{EW-SoergelCalc}) according to the bottom left or right string of the braid.\footnote{The balanced Zamolodchikov relation for type $H_3$ has now been explicitly described \cite{nechitailo,sandvik}. 
Since the Dynkin diagram for $H_3$ is simply connected, any realization of $H_3$ is equivalent to a balanced one by Proposition \ref{prop:diagsim},
so the general unbalanced $H_3$ relation can be determined from the balanced one.}
For example, the unbalanced type $A_3$ Zamolodchikov relation is
\begin{equation*}
 \begin{gathered}
 \begin{tikzpicture} [scale=0.66]
 \clip (-2,1) rectangle (4,-5.5); 
\path(0,0) coordinate (origin);
\path(origin)--++(-30:2) coordinate (origin1);
\path(origin1)--++(-90:2) coordinate (origin2);
\path(origin2)--++(-150:2) coordinate (origin3);

\path(origin2)--++(-90:2) coordinate (originfake2);
\path(origin3)--++(-90:2) coordinate (originfake3);

\path(originfake2)--++(-30:1) 
 ;
  \path(originfake2)--++(-150:1) 
coordinate (hi3); 
      \path(originfake2)--++(150:1) coordinate (BLUE) 
;
   \path(originfake2)--++(-90:1) 
coordinate (hi2);
    \path(originfake2)--++(-150:1)  
 ;
    \path(originfake2)--++(30:1) coordinate (BLUE2) ;
 \path(originfake3)--++(-30:1) 
 ;
  \path(originfake3)--++(-150:1) 
coordinate (hi3); 
      \path(originfake3)--++(90:1) 
;
   \path(originfake3)--++(-90:1) 
coordinate (hi2);
    \path(originfake3)--++(150:1)
 ;
    \path(originfake3)--++(30:1) coordinate (BLUE3) ;
\path (origin1)--++(-30:1) 
coordinate (hi4); 
\path(hi4)--++(30:1) coordinate (hi5);

   \draw[line width=\stringwidth, green, green](origin)--++(-90:1) 
coordinate (hi2);
    \draw[line width=\stringwidth, green, green,rounded corners=2mm](origin)--++(150:1)--++(90:1)
;
    \draw[line width=\stringwidth, green, green,rounded corners=2mm](origin)--++(30:1) --++(90:172);

   \draw[line width=\stringwidth, green, green](origin2)--++(-90:1) to [out=-90,in=90] (BLUE3); 
;
    \draw[line width=\stringwidth, green, green](origin2)--++(150:1) 
    to [out=150,in=-90] (hi2)
;
    \draw[line width=\stringwidth, green, green](origin2)--++(30:1)
    coordinate (hi6)
    to [out=30,in=-90] (hi5) --++(90:3);

\draw[line width=\stringwidth, red, red](origin)--++(-30:1) 
 ;
  \path[line width=\stringwidth, red, red](origin)--++(-150:1) 
coordinate (hi3); 
      \draw[line width=\stringwidth, red, red](origin)--++(90:1) 
;
   \draw[line width=\stringwidth, red, red](origin1)--++(-90:1) 
;
    \draw[line width=\stringwidth, red, red](origin1)--++(150:1) 
;
    \draw[line width=\stringwidth, red, red,rounded corners=2mm](origin1)--++(30:1) --++(90:2);

\draw[line width=\stringwidth, red, red,rounded corners=2mm](origin2)--++(-30:1) --++(-90:2)
; 
  \draw[line width=\stringwidth, red, red](origin2)--++(-150:1) 
;
      \draw[line width=\stringwidth, red, red](origin2)--++(90:1) 
;
   \draw[line width=\stringwidth, red,  red](origin3)--++(-90:2) 
;
\path (origin3) ++(150:1) coordinate (blah);
\coordinate (blah2) at ($(blah)!0.5!(hi3)$);
\draw[line width=\stringwidth, red,rounded corners=2mm] (origin3) --++(150:1) -- (blah2) -- (hi3) -- (origin);
    \draw[line width=\stringwidth, red, red](origin3)--++(30:1) ;

\path(hi6)--++(-30:1) coordinate (hi7);

\draw[line width=\stringwidth, blue, blue](origin1) to (hi4); 
  \draw[line width=\stringwidth, blue, blue](origin1)--++(-150:1) 
coordinate(hi);
      \draw[line width=\stringwidth, blue, blue,rounded corners](origin1)--++(90:3) 
;
\draw[line width=\stringwidth, blue, blue]  (hi4) to [out=-30, in=90] (hi7)--++(-90:2.5); 

   \draw[line width=\stringwidth, blue, blue,rounded corners =2mm](origin3)--++(-150:1) --++(-90:2)
;

\draw[line width=\stringwidth, blue, blue,rounded corners =2mm](origin3)--++(-30:1) --(originfake2)  --++(-90:2)
;

      \draw[line width=\stringwidth, blue ](origin3)--++(90:1)to [out =90,in=-150] (hi)
;
\node[braiddot,fill=blue] (braiddot1) at (origin1) {};
\node[braiddot,fill=blue] (braiddot2) at (origin3) {};
\node[braiddot,fill=red] (braiddot3) at (origin) {};
\node[braiddot,fill=red] (braiddot4) at (origin2) {};

 \end{tikzpicture}
 \end{gathered}
=
\begin{gathered}\begin{tikzpicture} [scale=-0.66]
 \clip(-2,1) rectangle (4,-5.5); 
\path(0,0) coordinate (origin);
\path(origin)--++(-30:2) coordinate (origin1);
\path(origin1)--++(-90:2) coordinate (origin2);
\path(origin2)--++(-150:2) coordinate (origin3);

\path(origin2)--++(-90:2) coordinate (originfake2);
\path(origin3)--++(-90:2) coordinate (originfake3);

\path(originfake2)--++(-30:1) 
 ;
  \path(originfake2)--++(-150:1) 
coordinate (hi3); 
      \path(originfake2)--++(150:1) coordinate (BLUE) 
;
   \path(originfake2)--++(-90:1) 
coordinate (hi2);
    \path(originfake2)--++(-150:1)  
 ;
    \path(originfake2)--++(30:1) coordinate (BLUE2) ;
 \path(originfake3)--++(-30:1) 
 ;
  \path(originfake3)--++(-150:1) 
coordinate (hi3); 
      \path(originfake3)--++(90:1) 
;
   \path(originfake3)--++(-90:1) 
coordinate (hi2);
    \path(originfake3)--++(150:1)
 ;
    \path(originfake3)--++(30:1) coordinate (BLUE3) ;

\draw[line width=\stringwidth, red, red](origin)--++(-30:1) 
 ;
  \path[line width=\stringwidth, red, red](origin)--++(-150:1) 
coordinate (hi3); 
      \draw[line width=\stringwidth, red, red](origin)--++(90:1) 
;
   \draw[line width=\stringwidth, blue, blue](origin)--++(-90:1) 
coordinate (hi2);
    \draw[line width=\stringwidth, blue, blue,rounded corners=2mm](origin)--++(150:1)--++(90:1)
;
    \draw[line width=\stringwidth, blue, blue,rounded corners=2mm](origin)--++(30:1) --++(90:172);

\draw[line width=\stringwidth, green, green](origin1)--++(-30:1) 
coordinate (hi4); 
\path(hi4)--++(30:1) coordinate (hi5);
  \draw[line width=\stringwidth, green, green](origin1)--++(-150:1) 
coordinate(hi);
      \draw[line width=\stringwidth, green, green,rounded corners](origin1)--++(90:3) 
;
   \draw[line width=\stringwidth, red, red](origin1)--++(-90:1) 
;
    \draw[line width=\stringwidth, red, red](origin1)--++(150:1) 
;
    \draw[line width=\stringwidth, red, red,rounded corners=2mm](origin1)--++(30:1) --++(90:2);

\draw[line width=\stringwidth, red, red,rounded corners=2mm](origin2)--++(-30:1) --++(-90:2)
; 
  \draw[line width=\stringwidth, red, red](origin2)--++(-150:1) 
  
;
      \draw[line width=\stringwidth, red, red](origin2)--++(90:1) 
;
   \draw[line width=\stringwidth, blue, blue](origin2)--++(-90:1) to [out=-90,in=90] (BLUE3); 
;
    \draw[line width=\stringwidth, blue, blue](origin2)--++(150:1) 
    to [out=150,in=-90] (hi2)
;
    \draw[line width=\stringwidth, blue, blue](origin2)--++(30:1)
    coordinate (hi6)
    to [out=30,in=-90] (hi5) --++(90:3);

\path(hi6)--++(-30:1) coordinate (hi7);


\draw[line width=\stringwidth, green, green]  (hi4) to [out=-30, in=90] (hi7)--++(-90:2.5); 

   \draw[line width=\stringwidth, green, green,rounded corners =2mm](origin3)--++(-150:1) --++(-90:2)
;

\draw[line width=\stringwidth, green, green,rounded corners =2mm](origin3)--++(-30:1) --(originfake2)  --++(-90:2)
;

      \draw[line width=\stringwidth, green ](origin3)--++(90:1)to [out =90,in=-150] (hi)
;
   \draw[line width=\stringwidth, red,  red](origin3)--++(-90:2) 
;
\path (origin3) ++(150:1) coordinate (blah);
\coordinate (blah2) at ($(blah)!0.5!(hi3)$);
    \draw[line width=\stringwidth, red, red, rounded corners=2mm] (origin3) -- (blah) -- (blah2) -- (hi3) -- (origin); 
    \draw[line width=\stringwidth, red, red](origin3)--++(30:1) ;

\node[braiddot,fill=blue] (braiddot1) at (origin2) {};
\node[braiddot,fill=blue] (braiddot2) at (origin) {};
\node[braiddot,fill=red] (braiddot3) at (origin3) {};
\node[braiddot,fill=red] (braiddot4) at (origin1) {};
   
 \end{tikzpicture}
 \end{gathered}
 \text{.}
\end{equation*}
\end{itemize}

When the underlying realization $V$ is balanced, the scalar in \eqref{eq:oddbraidscaling} is $1$, so ${\rm braid}_{\braiddot{s},t}={\rm braid}_{s,\braiddot{t}}$ for all distinct $s,t \in S$ such that $m_{st}$ is odd. 
This shows that the general unbalanced relations reduce to the usual balanced relations when $V$ is balanced (as expected).
To avoid repetition we will sometimes write ${\rm braid}_{s,t}$ to refer to both variants of the odd braid even in unbalanced realizations. 

\subsection{Canonical bases}

We recall some foundational properties of the Hecke category below.

\begin{thm} \label{thm:heckecatusefulresults} Suppose that $\Bbbk$ is a complete local ring. 
\begin{enumerate}[label={\rm (\arabic*)}]
\item \label{item:heckecatkrullschmidt} The category $\mathcal{H}$ is Krull--Schmidt.

\item \label{item:scstart} For each reduced expression $\expr{w}$ there is a unique indecomposable summand $B_w$ of the Bott--Samelson object $B_{\expr{w}}$ which does not occur in any $B_{\expr{x}}$ whenever $\len(\expr{x})<\len(\expr{w})$. 
The isomorphism class of $B_w$ depends only on $w \in W$ and not on the choice of reduced expression $\expr{w}$.

\item Every indecomposable object in $\mathcal{H}$ is isomorphic to (a grade shift of) $B_w$ for some $w \in W$.

\item \label{item:scend} There is an isomorphism
\begin{equation*}
\begin{aligned}
\charctr : [\mathcal{H}] & \longrightarrow \mathbf{H} \\
B_{\expr{w}} & \longmapsto b_{\expr{w}}
\end{aligned}
\end{equation*}
from the split Grothendieck group of $\mathcal{H}$ to the Hecke algebra $\mathbf{H}$, which maps Bott--Samelson objects to Bott--Samelson elements.
\end{enumerate}

\item The images of $B_w$ under the isomorphism above form a self-dual basis of $\mathbf{H}$, which is non-negative unitriangular with respect to the standard basis, i.e.
\begin{equation*}
\charctr B_w \in h_w + \sum_{x<w} \ZZ_{\geq 0}[v^{\pm 1}] h_x \text{.}
\end{equation*}
\end{thm}

All of these facts are ultimately the consequence of the light leaves and double leaves bases for the $\Hom$-spaces of $\mathcal{H}$ (see e.g.~\cite[\S 10.4]{emtw}). 
Similar results have been proven for various incarnations of Hecke categories, but the first general diagrammatic proofs can be found in \cite{EW-SoergelCalc}.
Theorem \ref{thm:heckecatusefulresults}\ref{item:scstart}--\ref{item:scend} is usually called \defnemph{Soergel's categorification theorem}. 

The final observation in Theorem \ref{thm:heckecatusefulresults} that characters of indecomposable objects in $\mathcal{H}$ are self-dual can be found in \cite[Proposition~4.2]{jensen-williamson}. 
The corresponding basis is sometimes called a \defnemph{canonical basis} of $\mathbf{H}$. 
This basis only depends on the Cartan matrix and the characteristic of the residue field of $\Bbbk$ \cite[Proposition~4.3]{rlz-rmks}. 
In particular, under certain circumstances the canonical basis arising from a Hecke category is the Kazhdan--Lusztig basis.

\begin{thm}[Soergel's conjecture] \label{thm:soergelconj}
Let $W$ be a finite or affine Weyl group, and suppose the residue field of $\Bbbk$ has characteristic $0$. 
If the Cartan matrix of a realization $V$ is the standard Cartan matrix of $W$ as a Weyl group, then the canonical basis arising from the corresponding Hecke category coincides with the Kazhdan--Lusztig basis.
\end{thm}

For classical Soergel bimodules for finite Weyl groups, this is one of the main results of Soergel's original paper \cite{soergel-katO}. 
This was extended to affine Weyl groups by H\"{a}rterich  \cite{harterich-thesis}.
Elias--Williamson significantly generalized this result to all Coxeter groups and realizations which exhibit a certain positivity property, which they used to prove the Kazhdan--Lusztig positivity conjecture  \cite{ew-soergelconj}. 

When the residue field has characteristic $p>0$, Soergel's conjecture does \emph{not} hold. 
The corresponding canonical basis (denoted by $\{\prescript{p}{}{b}_x\}_{x \in W}$) is called the \defnemph{$p$-canonical} or \defnemph{$p$-Kazhdan--Lusztig basis}. 

To compare canonical bases arising from different underlying base rings, we will frequently use the following lemma, which is described informally in \cite[Proposition~4.2]{jensen-williamson}.

\begin{lem} \label{lem:charctrsmodularsystems}
Let $\mathbb{O}$ be a complete discrete valuation ring with field of fractions $\mathbb{K}$ and residue field $\mathbb{F}$. 
Suppose $V_{\mathbb{O}}$ is a realization of $(W,S)$ over $\mathbb{O}$. 
Let $V_{\mathbb{K}}=\mathbb{K} \otimes V_{\mathbb{O}}$ and $V_{\mathbb{F}}=\mathbb{F} \otimes V_{\mathbb{O}}$ be the specializations of $V_{\mathbb{O}}$ to $\mathbb{K}$ and $\mathbb{F}$, and let $\mathcal{H}_{\mathbb{O}}$, $\mathcal{H}_{\mathbb{K}}$, and $\mathcal{H}_{\mathbb{F}}$ be the corresponding Hecke categories.
Then for all $x \in W$ we have 
\begin{gather}
\charctr(\prescript{\mathbb{F}}{}{B}_x)=\charctr(\prescript{\mathbb{O}}{}{B}_x) \text{,} \label{eq:idempotentrefinement}\\
\charctr(\prescript{\mathbb{O}}{}{B}_x) \in \charctr(\prescript{\mathbb{K}}{}{B}_x) + \sum_{y<x} \ZZ_{\geq 0}[v^{\pm 1}] \charctr(\prescript{\mathbb{K}}{}{B}_y) \text{.} \label{eq:positivity}
\end{gather}
\end{lem}


\begin{proof}
The first equation \eqref{eq:idempotentrefinement} can be proven using a standard idempotent lifting argument. 
The second equation \eqref{eq:positivity} follows because idempotents in $\mathcal{H}_{\mathbb{O}}$ split when specialized to $\mathbb{K}$. 
\end{proof}

This applies immediately to the $p$-Kazhdan--Lusztig basis as follows.

\begin{cor}[{\cite[Proposition~4.2(3)]{jensen-williamson}}]
Let $W$ be a finite or affine Weyl group.
Then for any prime $p$ and any $x \in W$
\begin{equation*}
\prescript{p}{}{b}_x \in b_x + \sum_{y<x} \ZZ_{\geq 0}[v^{\pm 1}] b_y \text{.}
\end{equation*}
\end{cor}

\begin{proof}
Apply Lemma \ref{lem:charctrsmodularsystems} with $\mathbb{O}=\ZZ_p$, $\mathbb{F}=\mathbb{F}_p$, and $\mathbb{K}=\mathbb{Q}_p$. 
Since $\mathbb{K}$ is a field of characteristic $0$, Soergel's conjecture holds and the result follows.
\end{proof}

Finally, we identify some cases where canonical bases arising from realizations with \emph{different} Cartan matrices actually coincide.

\begin{prop} \label{prop:diagsim}
Let $A=(a_{st})_{s,t \in S}$ and $A'=(a_{st}')_{s,t \in S}$ be two Cartan matrices for $(W,S)$ over $\Bbbk$. 
Suppose $A$ and $A'$ are diagonally similar, i.e.~there exists an invertible diagonal matrix $D$ for which $DA=A'D$.
Then the canonical bases arising from any two Hecke categories $\mathcal{H}$ and $\mathcal{H}'$ whose underlying realizations have Cartan matrices $A$ and $A'$ respectively coincide.
\end{prop}

\begin{proof}
By \cite[Proposition~4.3]{rlz-rmks} it is enough to show this works for \emph{some} choice of realizations with Cartan matrices $A$ and $A'$. 
For convenience let us chose $V$ and $V'$ to be adjoint realizations (see e.g.~\cite[Definition~1.6]{rlz-rmks}). 
In other words, we let $V$ and $V'$ be free $\Bbbk$-modules with bases $\{\alpha_s : s \in S\}$ and $\{\alpha_s' : s \in S\}$, and define the coroots by the formulas
\begin{equation*}
\langle \alpha_s^\vee, \alpha_t \rangle=a_{st} \text{,} \qquad \qquad \qquad \langle (\alpha_s')^\vee, \alpha_t' \rangle=a_{st}'
\end{equation*}
for all $s,t \in S$. 
We will show that the corresponding Hecke categories $\mathcal{H}$ and $\mathcal{H}'$ are in fact equivalent as monoidal categories.

Define a homomorphism $\sigma : V \rightarrow V'$ of $\Bbbk$-modules by setting $\sigma(\alpha_s)=d_s \alpha_s'$ for all $s \in S$, where $(d_s)_{s \in S}$ are the entries of the diagonal matrix $D$.
This implies that $\sigma^{\ast}((\alpha_s')^\vee)=d_s \alpha_s^\vee$ for all $s \in S$, since
\begin{equation*}
\langle \sigma^{\ast}((\alpha_s')^\vee), \alpha_t \rangle = \langle (\alpha_s')^\vee, \sigma(\alpha_t)\rangle = a_{st}'d_t = d_s a_{st}= d_s \langle \alpha_s^\vee, \alpha_t \rangle
\end{equation*}
for all $s,t \in S$.
This is enough to establish that $\sigma$ is an isomorphism of $W$-representations, since for all $s \in S$ and all $v \in V$, we have
\begin{align*}
\sigma(s(v))& =\sigma(v-\langle \alpha_s^\vee, v \rangle \alpha_s) \\
& =\sigma(v) - \langle \alpha_s^\vee, v \rangle \sigma(\alpha_s) \\
& =\sigma(v) - d_s \langle \alpha_s^\vee, v\rangle \alpha_s' \\
& =\sigma(v) - \langle \sigma^{\ast}((\alpha_s')^\vee), v\rangle \alpha_s' \\
& =\sigma(v) - \langle (\alpha_s')^\vee, \sigma(v) \rangle \alpha_s' \\
& =s(\sigma(v)) \text{.}
\end{align*}

Now we can use $\sigma$ to define a monoidal functor $\Sigma$ between the corresponding Hecke categories $\mathcal{H}$ and $\mathcal{H}'$. 
The isomorphism $\sigma : V \rightarrow V'$ extends in the usual way to the an isomorphism $\sigma : R \rightarrow R'$ of polynomial rings.
On Bott--Samelson generating objects, we set $\Sigma(B_s)=B_s'$ for all $s \in S$. 
On generating morphisms, we set
\begin{gather*}
\Sigma(f) = \sigma(f) \\
\Sigma({\rm dot}_s) = d_s {\rm dot}_s' \\
\Sigma(\overline{{\rm dot}_s}) = \overline{{\rm dot}_s'} \\
\Sigma({\rm fork}_s) = {\rm fork}_s' \\
\Sigma(\overline{{\rm fork}_s}) = d_s^{-1} \overline{{\rm fork}_s'} \\
\Sigma({\rm braid}_{s,t}) = {\rm braid}_{s,t} \text{if $m_{st}<\infty$ is even,} \\
\Sigma({\rm braid}_{\braiddot{s},t}) = d_s d_t^{-1} {\rm braid}_{\braiddot{s},t} \text{if $m_{st}<\infty$ is odd,} \\
\Sigma({\rm braid}_{s,\braiddot{t}}) = d_t d_s^{-1} {\rm braid}_{s,\braiddot{t}} \text{if $m_{st}<\infty$ is odd.}
\end{gather*}
It is tedious, but straightforward to check (e.g.~using the results from \cite{ew-loccalc}) that on these generators we have $\Lambda'(\Sigma(\phi)) = \sigma(\Lambda(\phi))$, where $\Lambda$ and $\Lambda'$ denote the corresponding localization matrices. 
This shows that $\Sigma$ is in fact an equivalence, which completes the proof.
\end{proof}

\subsection{Affine symmetric groups}

For the rest of this paper we will fix $W$ to be the affine Weyl group of type $\tilde{A}_{n-1}$, i.e.~the affine Weyl group associated to the symmetric group $\mathfrak{S}_n$.
As a Coxeter group, it is generated by a set of simple reflections $S=\{s_i: i \in \Omega\}$ which we index by $\Omega = \ZZ/n\ZZ$. 
In particular, we will interpret all indices of the simple reflections modulo $n$, so that e.g.~$s_0=s_n$. 
When enumerating the simple reflections of $W$ (e.g.~to index the rows and columns of a Cartan matrix) we will use the ordering $s_1,s_2,\dotsc,s_{n-1},s_n$. 
We call the simple reflections $s_1,\dotsc,s_{n-1}$ \defnemph{finite}, as they generate the finite Weyl group $\Wfin$ of type $A_{n-1}$ (i.e.~the symmetric group $S_n$), whereas $s_0$ is the \defnemph{affine} simple reflection. 
We write $\tau : W \rightarrow W$ for the group automorphism defined by $\tau(s_i)=s_{-i}$ for each $i \in \Omega$. 
(This corresponds to reflection of the Coxeter graph about the axis which goes through the $0$th vertex of $\tilde{A}_{n-1}$.)


%
\section{Exotic realizations}
%

\subsection{Deformations of Cartan matrices}


\begin{defn}[{\cite[Definition~2.4]{ejy-exoticnilcoxalg}}] \label{defn:Vqrealization}
Let $\mathcal{A}_q=\Bbbk[q^{\pm 1}]$. 
The \defnemph{$q$-deformed affine Cartan matrix} $(a^q_{ij})_{i,j \in \Omega}$ is an $\mathcal{A}_q$-valued Cartan matrix for $(W,S)$ defined as follows.
When $n \geq 3$ let
\begin{equation} \label{eq:typeAnexoticqform}
(a^q_{ij})=\begin{pmatrix}
 2 & -1 &    &  &  & -q^{-1} \\
-1 &  2 & -1 &  &  &  \\
   & -1 & \ddots & \ddots &   &  \\
   &    & \ddots & \ddots & -1 &  \\
   &    &        & -1 & 2 & -q \\
-q &  &  &  & -q^{-1} & 2
\end{pmatrix} \text{,}
\end{equation}
with all unmarked entries equal to $0$. 
Otherwise when $n=2$ let
\begin{equation} \label{eq:typeA1exoticqform}
(a^q_{ij})=\begin{pmatrix}
2 & -(q+q^{-1}) \\
-(q+q^{-1}) & 2
\end{pmatrix} \text{.}
\end{equation}

We define a realization $V_q$ of $(W,S)$ with Cartan matrix $(a^q_{ij})$ as follows.
Let $V_q=\bigoplus_{i=1}^n \mathcal{A}_q v_i$ be a free $\mathcal{A}_q$-module of rank $n$ with dual basis $\{v_i^\ast\}$. 
The simple roots and coroots of $V_q$ are given by 
\begin{equation}
\alpha_i=\begin{cases}
v_i-v_{i+1} & \text{if $i \neq n$,} \\
qv_n-q^{-1}v_1 & \text{if $i=n$,}
\end{cases}
\qquad \qquad \qquad
\alpha_i^\vee=\begin{cases}
v_i^\ast - v_{i+1}^\ast & \text{if $i \neq n$,} \\
q^{-1} v_n^\ast - qv_1^\ast & \text{if $i=n$}
\end{cases}
\end{equation}
for $i \in \Omega$.
\end{defn}

By Proposition \ref{prop:repfromrlz} the realization $V_q$ gives rise to the following $W$-action.
For $i \neq 0$ we have
\begin{equation}
s_i(v_i)=v_{i+1} \text{,} \qquad 
s_i(v_{i+1})=v_i \text{,} \qquad 
s_i(v_j)=v_j \text{ if $j \neq i,i+1$,}
\end{equation}
whereas for the affine reflection we have
\begin{equation}
s_0(v_n)=q^{-2}v_1 \text{,} \qquad
s_0(v_1)=q^2 v_n \text{,} \qquad
s_0(v_j)=v_j \text{ if $j \neq 1,n$.}
\end{equation}

The matrix $(a_{ij}^q)$ was originally introduced in \cite{quantumsatake}, as the Cartan matrix for the so-called ``exotic'' realization of $\tilde{A}_{n-1}$, which is just the subrealization of $V_q$ spanned by the simple roots.
When $n \geq 3$ note that $a_{ij}^q a_{ji}^q = 1$ for $j=i \pm 1$, which is the only condition needed for $(a^q_{ij})$ to be a Cartan matrix for $(W,S)$ (see Example \ref{exam:cartanentries}).

	

A more symmetric version of $V_q$ was introduced in \cite{ejy-exoticnilcoxalg}, which we recall below.

\begin{defn}[{\cite[Definition~2.8]{ejy-exoticnilcoxalg}}]
Let $\mathcal{A}_z=\Bbbk[z^{\pm 1}]$. 
The \defnemph{$z$-deformed affine Cartan matrix} $(a^z_{ij})_{i,j \in \Omega}$ is an $\mathcal{A}_z$-valued Cartan matrix for $(W,S)$ defined as follows.
For $n \geq 3$ let
\begin{equation}
(a^z_{ij})=\begin{pmatrix}
 2 & -z^{-1} &    &  &  & -z \\
-z &  2 & -z^{-1} &  &  &  \\
   & -z & \ddots & \ddots &   &  \\
   &    & \ddots & \ddots & -z^{-1} &  \\
   &    &        & -z & 2 & -z^{-1} \\
-z^{-1} &  &  &  & -z & 2
\end{pmatrix} \text{,}
\end{equation}
with all unmarked entries equal to $0$. 
Otherwise when $n=2$ let
\begin{equation} \label{eq:typeA1exoticzform}
(a^z_{ij})=\begin{pmatrix}
2 & -(z+z^{-1}) \\
-(z+z^{-1}) & 2
\end{pmatrix} \text{.}
\end{equation}

We define a realization $V_z$ of $(W,S)$ with Cartan matrix $(a^z_{ij})$ as follows.
Let $V_z=\bigoplus_{i \in \Omega} \mathcal{A}_z x_i$ be a free $\mathcal{A}_z$-module of rank $n$ with dual basis $\{x_i^\ast\}$. 
The simple roots and coroots of $V_z$ are given by 
\begin{equation}
\alpha_i=x_i-zx_{i+1}\text{,} \qquad \qquad \qquad \alpha_i^\vee = x_i^\ast - z^{-1}x_{i+1}^\ast
\end{equation}
for $i \in \Omega$.
\end{defn}

Again, it is straightforward to check that the $W$-action on $V_z$ (from Proposition \ref{prop:repfromrlz}) is given by
\begin{equation}
s_i(x_i)=zx_{i+1} \text{,} \qquad 
s_i(x_{i+1})=z^{-1}x_i \text{,} \qquad 
s_i(x_j)=x_j \text{ if $j \neq i,i+1$,}
\end{equation}
for $i,j \in \Omega$.


\begin{prop}[{\cite[Lemma~2.12]{ejy-exoticnilcoxalg}}] \label{prop:VqVzequiv}
Let $\Bbbk'$ be a $\Bbbk$-algebra which is a commutative domain, containing invertible elements $q,z$ such that $q^2=z^{-n}$. 
Then the linear map
\begin{equation}
\begin{aligned}
\Bbbk' \otimes_{\mathcal{A}_q} V_q & \longrightarrow \Bbbk' \otimes_{\mathcal{A}_z} V_z \\
v_k & \longmapsto z^k x_k
\end{aligned}
\end{equation}
is an isomorphism of $\Bbbk'$-linear $W$-representations, which rescales the simple roots and coroots as follows:
\begin{align}
\alpha_k & \longmapsto z^k \alpha_k \text{ for $1 \leq k \leq n-1$,} &  \alpha_0 & \longmapsto q^{-1} \alpha_0 \text{,} \\  
\alpha_k^\vee & \longmapsto z^{-k} \alpha_k^\vee \text{ for $1 \leq k \leq n-1$,}  &   \alpha_0^\vee & \longmapsto q\alpha_0^\vee \text{.}
\end{align}
\end{prop}

One reason to prefer $V_q$ is that it is most easily adapted to the inclusion of the standard realization of the finite Weyl group. One reason to prefer $V_z$ is that it more readily admits rotational symmetry. In this paper we will be breaking this symmetry and viewing the affine simple reflection as special, so it is reasonable and practical for us to work with $V_q$. In some proofs where we wish to exploit symmetry, we work with $V_z$ and use Proposition \ref{prop:VqVzequiv} to transfer the result to $V_q$.

\begin{rem}
The realizations $V_q$ and $V_z$ are both unbalanced when $n \geq 3$. 
This means that we will need to use the unbalanced relations from \S \ref{sec:unbalheckecat} in order to define the corresponding diagrammatic Hecke categories.
In addition, the familiar notion of a positive root breaks down in the unbalanced setting, as we will see in Remark \ref{rmk:rootsonlyuptoscalar} below.
\end{rem}


Here are some common examples of specializations of $V_q$, over various commutative $\mathcal{A}_q$-algebras $\Bbbk'$.

\begin{exam} \hfill \label{exam:realizations}
\begin{enumerate}[label=(\arabic*)]
\item \label{exam:realizations:1} $\Bbbk'=\Bbbk$, $q=1$. The specialization $\Bbbk \otimes V_q$ is isomorphic to the ``boring'' realization $V_{{\rm bore}}$ for $W$ (see~\cite[Definition~2.1]{ejy-exoticnilcoxalg}).
Here $V_{{\rm bore}}=\bigoplus_{i=1}^n \Bbbk y_i$ is a free $\Bbbk$-module of rank $n$, with $W$-action defined by
\begin{equation}
s_i(y_i)=y_{i+1} \text{,} \qquad s_i(y_{i+1})=y_i \text{,} \qquad s_i(y_j)=y_j \text{ if $j \neq i,i+1$}
\end{equation}
and simple roots and coroots given by
\begin{equation}
\alpha_i=y_i-y_{i+1}\text{,} \qquad \qquad \qquad \alpha_i^\vee=y_i^\ast - y_{i+1}^\ast \text{.}
\end{equation}


\item \label{exam:realizations:2} $\Bbbk'=\Bbbk$, $q=-1$. 
The specialization $\Bbbk \otimes V_q$ is isomorphic to what we call the ``minusboring'' realization $V_{-{\rm bore}}$ for $W$. 
As a $W$-representation it is identical to $V_{{\rm bore}}$, and it has the same finite simple roots and coroots, but the affine root and coroot
\begin{equation}
\alpha_0=y_1-y_0\text{,} \qquad \qquad \qquad \alpha_0^\vee=y_1^\ast - y_0^\ast
\end{equation}
are the negatives of those in $V_{{\rm bore}}$.

\item \label{exam:realizations:3} 
$\Bbbk=\QQ$, $\Bbbk'=\mathbb{Q}(\zeta)$ where $\zeta^2$ is a primitive $l$th root of unity for $l \in \NN$, $q=\zeta$.
(In particular, if $l$ is odd then $\zeta$ can be a primitive $l$th or $(2l)$th root of unity.)
Maximally singular Soergel bimodules over $\mathbb{Q}(\zeta) \otimes V_q$ appear in the first author's statement of ``Soergel Satake'' for quantum groups at roots of unity.
\end{enumerate}
\end{exam}


\begin{defn}
We call a realization $V$ of $W$ \defnemph{($q$-)deformed affine} if 
\begin{itemize}
\item $V$ is defined over a commutative $\mathcal{A}_q$-algebra $\Bbbk'$ with no zero divisors; 

\item the Cartan matrix of $V$ is the $\Bbbk'$-specialization of the $q$-deformed affine Cartan matrix. 
\end{itemize}
We say that $V$ is \defnemph{ordinary} if $q=1$ in $\Bbbk'$ (i.e.~if its Cartan matrix is the ordinary affine Cartan matrix of type $\tilde{A}_{n-1}$), or \defnemph{minusordinary} if $q = -1$ in $\Bbbk'$.
Otherwise we say that $V$ is \defnemph{exotic}. 
\end{defn}

By the discussion after \cite[Definition~2.4]{ejy-exoticnilcoxalg} the determinant of the $q$-deformed affine Cartan matrix (either \eqref{eq:typeAnexoticqform} or \eqref{eq:typeA1exoticqform}) is $2 - q^2 - q^{-2}$. 
Thus the simple roots are linearly independent in any exotic realization.
In our parlance Example \ref{exam:realizations}\ref{exam:realizations:1} is ordinary, Example \ref{exam:realizations}\ref{exam:realizations:2} is minusordinary, and Example \ref{exam:realizations}\ref{exam:realizations:3} is exotic. Not every deformed affine realization has the form $\Bbbk' \otimes V_q$ for some $\Bbbk[q^{\pm 1}]$-algebra $\Bbbk'$, because we do not assume that the simple roots form a basis. 

We will frequently use the quantum numbers for $n \in \ZZ$, defined by
\begin{equation}
[n]=q^{n-1}+q^{n-3}+\dotsb+q^{-(n-1)}.
\end{equation}

\begin{rem} \label{rmk:rootsonlyuptoscalar} Let $n \ge 3$. Then $s_0 s_1 s_0 = s_1 s_0 s_1$ as for the Coxeter group of type $A_2$. However, 
	\begin{equation} s_1(\alpha_0) = \alpha_0 + q^{-1} \alpha_1, \end{equation}
	and
	\begin{equation} s_0(\alpha_1) = \alpha_1 + q \alpha_0, \end{equation}
	so that
	\begin{equation} s_0(\alpha_1) = q s_1(\alpha_0). \end{equation}
	In particular, it is not clear whether $s_0(\alpha_1)$ or $s_1(\alpha_0)$ should be used as the third positive root for $A_2$. This is one major difference with the ordinary setting: positive roots are only well-defined up to a scalar. \end{rem}


\subsection{Exotic Kazhdan--Lusztig bases}

In this section we will compare the canonical bases arising from various $q$-deformed realizations to the ($p$-)Kazhdan--Lusztig bases.

\begin{defn}
Let $V$ be an exotic Cartan realization over some $\mathcal{A}_q$-algebra $\Bbbk'$.
We call the canonical basis arising from the corresponding Hecke category the \defnemph{exotic Kazhdan--Lusztig basis} at $q \in (\Bbbk')^\times$, denoted $\{\prescript{q}{}{b}_x\}$. 
\end{defn}

\begin{rem}
When $q=-1$ the deformed affine Cartan matrix is diagonally similar to the standard affine Cartan matrix. 
Thus by Proposition \ref{prop:diagsim} the canonical basis arising from any minusordinary Cartan realization coincides with the usual Kazhdan--Lusztig basis.
\end{rem}

\begin{prop} \label{prop:genericexoticbasis}
Suppose $\Bbbk$ is a field of characteristic $0$. 
Let $\Bbbk'=\Bbbk(q^{\pm 1})$, the fraction field of $\mathcal{A}_q=\Bbbk[q^{\pm 1}]$ interpreted as an $\mathcal{A}_q$-algebra.
Then for all $x \in W$ we have $\prescript{q}{}{b}_x=b_x$.
\end{prop}

\begin{proof}
The ideal of $\mathcal{A}_q=\Bbbk[q^{\pm 1}]$ generated by $(q-1)$ is maximal, since its quotient is the field $\Bbbk$.
Let $\mathbb{O}$ be the completion of the localization $\Bbbk[q^{\pm 1}]_{(q-1)}$ with respect to this maximal ideal. 
Let $\mathbb{K}$ to be the fraction field of $\mathbb{O}$ and write $\mathbb{F}=\Bbbk$ for the residue field. 
Soergel's conjecture (Theorem \ref{thm:soergelconj}) holds for $\mathcal{H}_{\mathbb{F}}$, as the specialization $\mathbb{F} \otimes V_q=V_{\rm bore}$ is the ``boring'' realization, an ordinary realization of $W$ (Example \ref{exam:realizations}\ref{exam:realizations:1}).

Applying Lemma \ref{lem:charctrsmodularsystems} we observe that for each $x \in W$ we have
\begin{equation*}
b_x=\charctr(\prescript{\mathbb{F}}{}{B}_x) = \charctr(\prescript{\mathbb{K}}{}{B}_x)+\sum_{y<x} \prescript{\mathbb{O}}{}{m}_{y,x} \charctr(\prescript{\mathbb{K}}{}{B}_y)
\end{equation*}
for some self-dual Laurent polynomials $\prescript{\mathbb{O}}{}{m}_{y,x} \in \ZZ_{\geq 0}[v^{\pm 1}]$.
(This is the opposite of what usually happens, where a canonical basis is non-negative unitriangular with respect to the Kazhdan--Lusztig basis. 
We will use this to create a contradiction.)

By Theorem \ref{thm:heckecatusefulresults} any canonical basis arising from a Hecke category is non-negative unitriangular with respect to the standard basis.
So there must be Laurent polynomials $a_{z,y} \in \mathbb{Z}_{\geq 0}[v^{\pm 1}]$ for which 
\begin{equation*}
\charctr(\prescript{\mathbb{K}}{}{B}_y) = h_y + \sum_{z<y} a_{z,y} h_z \text{.}
\end{equation*}
Combining these we obtain
\begin{equation*}
b_x = h_x + \sum_{z<x} a_{z,x} h_z +\sum_{y<x} \prescript{\mathbb{O}}{}{m}_{y,x} h_y +\sum_{z<y<x} \prescript{\mathbb{O}}{}{m}_{y,x} a_{z,y} h_z \text{,}
\end{equation*}
where all the terms on the right-hand side have non-negative coefficients.
Now suppose $\prescript{\mathbb{O}}{}{m}_{y,x} \neq 0$ for some $y<x$.
Then the term $\prescript{\mathbb{O}}{}{m}_{y,x} h_y$ contributes $cv^{-d} h_y$ to the sum above, for some $c>0$ and $d \geq 0$. 
But all the terms in the sum are non-negative, so we cannot have $b_x \in h_x + \sum_{y<x} v\ZZ[v] h_y$, a contradiction. 

To complete the proof, we note that Cartan matrix and the characteristic are identical for $\Bbbk'=\Bbbk(q^{\pm 1})$, so 
\begin{equation*}
\prescript{q}{}{b}_x=\charctr(\prescript{\Bbbk'}{}{B}_x)=\charctr(\prescript{\KK}{}{B}_x)=b_x
\end{equation*}
by \cite[Proposition~4.3]{rlz-rmks}.
\end{proof}

\begin{cor}
Suppose $\Bbbk$ is a field of characteristic $0$. 
Generically, the canonical basis elements arising from a $\Bbbk$-specialization of a $q$-deformed realization coincide with the Kazhdan--Lusztig basis elements. 
More precisely, for any $x \in W$ there is a non-empty Zariski open subset $U \subseteq \Bbbk^\times$ for which $\prescript{q}{}{b}_x=b_x$ whenever $q \in U$.
\end{cor}

\begin{rem}
We conjecture that a stronger statement holds, namely, that if $q$ is not a root of unity, then for all $x \in W$ we have $\charctr(\prescript{q}{}{B}_x)=b_x$. 
(When $x$ is spherical this follows from the quantum Satake equivalence for $q$ not a root of unity, which was recently proven in joint work by the first author and Thomas \cite{eliasthomas}.)
The general statement is analogous to how simple characters of quantum groups $U_q(\mathfrak{g})$ coincide with Weyl characters whenever $q$ is not a root of unity. 
As in our setting this is relatively straightforward to prove if $q$ is additionally assumed to be transcendental over $\QQ$ \cite[Theorem~5.15]{jantzen-lecturesonquantumgrps}, but the general proof is much more involved \cite[Corollary~7.7]{andersen-polo-wen}. 
\end{rem}

\begin{lem}
Suppose $\Bbbk$ is a field of characteristic $0$, and let $q \in \Bbbk^\times$ be any invertible scalar.
Then
\begin{equation*}
\prescript{q}{}{b}_x \in b_x + \sum_{y<x} \ZZ_{\geq 0}[v^{\pm 1}] b_y \text{.}
\end{equation*}
\end{lem}

\begin{proof}
For convenience in this proof, let us relabel the scalar above to be $q_0 \in \Bbbk^\times$.
The ideal of $\mathcal{A}_q=\Bbbk[q^{\pm 1}]$ generated by $(q-q_0)$ is maximal.
As before let $\mathbb{O}$ be the completion of the localization $\Bbbk[q^{\pm 1}]_{(q-q_0)}$ with respect to this maximal ideal.
Write $\mathbb{K}$ for the fraction field of $\mathbb{O}$ and write $\mathbb{F}=\Bbbk$ for the residue field. 
This time it follows from Proposition \ref{prop:genericexoticbasis} that Soergel's conjecture holds for $\mathcal{H}_{\mathbb{K}}$.
Applying Lemma \ref{lem:charctrsmodularsystems} and \cite[Proposition~4.3]{rlz-rmks} immediately gives the result.
\end{proof}

\begin{lem}
Suppose $\Bbbk$ is a field of characteristic $0$, and $\zeta \in \Bbbk$ is a $p$th root of unity.
We have
\begin{equation*}
\prescript{p}{}{b}_x \in \prescript{\zeta}{}{b}_x + \sum_{y<x} \ZZ_{\geq 0}[v^{\pm 1}] \prescript{\zeta}{}{b}_y
\end{equation*}
\end{lem}

\begin{proof}
Let $\mathbb{O}=\ZZ_p[\zeta]$, a complete local ring with maximal ideal $(\zeta-1)$ and residue field $\mathbb{F}=\mathbb{F}_p$. 
Write $\mathbb{K}=\QQ_p(\zeta)$ for its fraction field. 
By construction the canonical basis for $\mathcal{H}_{\mathbb{K}}$ is given by $\{\prescript{\zeta}{}{b}_x\}$, while the canonical basis for $\mathcal{H}_{\mathbb{F}}$ is the $p$-Kazhdan--Lusztig basis $\{\prescript{p}{}{b}_x\}$. 
Thus the result follows from Lemma \ref{lem:charctrsmodularsystems} and \cite[Proposition~4.3]{rlz-rmks} as above.
\end{proof}

\subsection{A deformed dihedral subrealization}

Write $t_{\rm long} \in W$ for the (non-simple) reflection in the highest root of the root system of type $A_{n-1}$. One reduced expression for $t_{\rm long}$ is
\begin{equation}
\expr{t_{\rm long}}=\expr{s_1 s_2 \dotsm s_{n-2} s_{n-1} s_{n-2} \dotsm s_2 s_1} \text{.}
\end{equation}
(Expressions are often denoted with underlines, to distinguish them from the elements they represent.)
We also write
\begin{align}
\alpha_{\rm long} & =s_1 s_2 \dotsm s_{n-2}(\alpha_{n-1}) \text{,} & \alpha_{\rm long}^\vee & =s_1 s_2 \dotsm s_{n-2}(\alpha_{n-1})
\end{align}
for the images in any realization of $W$ of a particular root and coroot corresponding to $t_{\rm long}$.
In particular, in $V_q$ we have 
\begin{equation}
\begin{aligned}
\alpha_{\rm long} & =\alpha_1+\dotsb+\alpha_{n-1} \\
& =v_1 - v_n \text{,}
\end{aligned} \qquad \qquad \qquad
\begin{aligned} 
\alpha_{\rm long}^\vee & =\alpha_1^\vee +\dotsb+ \alpha_{n-1}^\vee \\
& =v_1^\ast - v_n^\ast \text{.}
\end{aligned}
\end{equation}

In the description of $W$ as an affine reflection group, $s_0$ and $t_{\rm long}$ are reflections along parallel hyperplanes, so one should think of the subgroup $\langle t_{\rm long}, s_0\rangle$ as a copy of the affine reflection group of type $\tilde{A}_1$.

\begin{lem} In any deformed affine realization $V$, the sets of vectors $\{\alpha_{\rm long},\alpha_0\} \subset V$ and $\{\alpha_{\rm long}^\vee, \alpha_0^\vee\} \subset V^\ast$ equip $V$ with the structure of a deformed affine realization for the subgroup $\langle t_{\rm long}, s_0\rangle$ of type $\tilde{A}_1$. \end{lem}

\begin{proof} We need to confirm that $s_0(\alpha_{\rm long})=\alpha_{\rm long}+[2] \alpha_0$ and $t_{\rm long}(\alpha_0) = \alpha_0 + [2] \alpha_{\rm long}$, thus recovering the deformed affine Cartan matrix given in \eqref{eq:typeA1exoticqform}. It is easy to check from the definitions that $s_0(\alpha_{\rm long})=\alpha_{\rm long}+[2] \alpha_0$.

We have
\begin{equation}
\begin{aligned}
t_{\rm long}(\alpha_0)& =s_1 s_2 \dotsm s_{n-2} s_{n-1} s_{n-2} \dotsb s_3 s_2 s_1(\alpha_0) \\
& =s_1 s_2 \dotsm s_{n-2} s_{n-1} s_{n-2} \dotsb s_3 s_2(q^{-1}\alpha_1+\alpha_0) \\
& =s_1 s_2 \dotsm s_{n-2} s_{n-1} s_{n-2} \dotsb s_3 (q^{-1}\alpha_1+q^{-1}\alpha_2+\alpha_0) \\
& \mathrel{\makebox[\widthof{=}]{\vdots}} \\ 
& =s_1 s_2 \dotsm s_{n-2}s_{n-1}(q^{-1}\alpha_1+q^{-1}\alpha_2+\dotsb+q^{-1}\alpha_{n-2}+\alpha_0) \\
& =s_1 s_2 \dotsm s_{n-2}(q^{-1}\alpha_{\rm long}+q\alpha_{n-1}+\alpha_0)
\end{aligned}
\end{equation}
Note that both $\alpha_{\rm long}$ and $\alpha_0$ are fixed by $\{s_2, s_3, \ldots, s_{n-2}\}$, and the sum $q^{-1} \alpha_{\rm long} + \alpha_0$ is also fixed by $s_1$. Thus we continue the computation and get
\begin{align}
t_{\rm long}(\alpha_0)& =s_1 s_2 \dotsm s_{n-1}(q^{-1}\alpha_{\rm long}+q\alpha_{n-1}+\alpha_0) \nonumber \\
& = q^{-1} \alpha_{\rm long} + q \alpha_{\rm long} + \alpha_0 \\
& = \alpha_0 + [2]\alpha_{\rm long} \text{.} \nonumber \qedhere
\end{align} 
\end{proof}

For motivation, let us temporarily examine the ordinary reflection representation of the infinite dihedral group $\tilde{A}_1$, with $S = \{s,t\}$. We have
\begin{equation}
s(\alpha_t) = \alpha_t + 2 \alpha_s,
\end{equation}
and by symmetry, we have the same formula with $s$ and $t$ interchanged. Thus one computes that
\begin{equation}
\begin{aligned}
\alpha_s &= 1 \alpha_s + 0 \alpha_t \text{,} \\
s(\alpha_t) &= 2 \alpha_s + 1 \alpha_t \text{,} \\
st(\alpha_s) &= 3 \alpha_s + 2 \alpha_t \text{,}  \\
sts(\alpha_t) &= 4 \alpha_s + 3 \alpha_t \text{,}
\end{aligned}
\end{equation}
and so forth, which the reader could prove with a simple induction. The key formula for the inductive step is that $2m - (m-1) = (m+1)$ for all $m \in \ZZ$.

\begin{rem} A common interpretation of this result is that all the non-imaginary positive roots in affine type are obtained by taking a positive root ($\alpha_s$ or $\alpha_t$) and adding a non-negative multiple of the imaginary root $\alpha_s + \alpha_t$. This particular idea will not adapt well to the quantum setting, where the Cartan matrix is non-degenerate and there is no imaginary root. \end{rem}

Using the same inductive proof for the deformed affine realization of $\tilde{A}_1$, one gets the same result but with ordinary numbers replaced by quantum numbers. Applying this to $\langle s_0, t_{\rm long}\rangle$ we obtain the formulas 
\begin{equation}
\begin{aligned}
\alpha_0 &= [1] \alpha_0 + [0] \alpha_{\rm long} \text{,}\\
s_0(\alpha_{\rm long}) &= [2] \alpha_0 + [1] \alpha_{\rm long} \text{,} \\
s_0t_{\rm long}(\alpha_0) &= [3] \alpha_0 + [2] \alpha_{\rm long} \text{,}  \\
s_0t_{\rm long}s_0(\alpha_{\rm long}) &= [4] \alpha_0 + [3] \alpha_{\rm long} \text{,} 
\end{aligned}
\end{equation}
and so forth.

\begin{lem} In any deformed affine realization, if $l=2k+1$ is odd then
\begin{subequations} \label{eq:quantumdihedralroots}
\begin{equation}\label{eq:quantumdihedralrootsodd}
(s_0t_{\rm long})^k(\alpha_0) = [l] \alpha_0 + [l-1] \alpha_{\rm long},
\end{equation}
and if $l = 2k>0$ is even then
\begin{equation}\label{eq:quantumdihedralrootseven}
(s_0t_{\rm long})^{k-1} s_0(\alpha_{\rm long}) = [l] \alpha_0 + [l-1] \alpha_{\rm long}.
\end{equation}
\end{subequations}
\end{lem}

\begin{proof} We leave the inductive proof to the reader. The key formula for the inductive step is that $[2][m] - [m-1] = [m+1]$ for all $m \in \ZZ$. \end{proof}

Though we don't use the following lemma, we feel it is helpful for understanding the deformed action in \eqref{eq:quantumdihedralroots}.
In the loop presentation of the affine Weyl group $s_0 t_{\rm long}$ corresponds to translation by the highest root. 
Let us consider the action of this element in a deformed realization. 


\begin{lem} The elements
\begin{equation}
v_{-} = \alpha_{\rm long} + q^{-1} \alpha_0\text{,} \qquad v_{+} = \alpha_{\rm long} + q \alpha_0
\end{equation}
are eigenvectors for the operator $s_0 t_{\rm long}$:
\begin{equation} s_0 t_{\rm long}(v_{-}) = q^{-2}v_{-} \text{,} \qquad s_0 t_{\rm long}(v_{+}) = q^{2} v_{+} \text{.}\end{equation}
The operator $s_0 t_{\rm long}$ fixes $\alpha_i$ for $2 \le i \le n-2$, and acts as follows:
\begin{equation} s_0 t_{\rm long}(\alpha_1) = \alpha_1 - v_{-} \text{,} \qquad s_0 t_{\rm long}(\alpha_{n-1}) = \alpha_{n-1} - v_{+} \text{.} \end{equation}
\end{lem}

\begin{proof} These are straightforward exercises. \end{proof}

By working with linear combinations of the eigenvectors one can easily compute the action of powers of $s_0 t_{\rm long}$ on the span of $\{\alpha_0, \alpha_{\rm long}\}$. This gives
another strategy to prove \eqref{eq:quantumdihedralroots}.


%
\section{The Frobenius map}
%

\subsection{The \texorpdfstring{$l$}{l}-affine Weyl group}

Now fix an integer $l \geq 2$. Write
\begin{equation*}
s_{i,l}=\begin{cases}
s_i & \text{if $1 \leq i \leq n-1$,} \\
(s_0 t_{\rm long})^{l-1} s_0 & \text{if $i=0$.}
\end{cases}
\end{equation*}
We let $S_l = \{s_{i,l} : 0 \leq i \leq n-1\}$.

\begin{defn}[{\cite[Definition~1.8]{matrixrecursion}}]
The \defnemph{Frobenius map} $F$ on $W$ is defined to be the group homomorphism mapping
\begin{equation*}
\begin{split}
F:W & \longrightarrow W \\
s_i & \longmapsto s_{i,l}
\end{split}
\end{equation*}
for integers $0 \leq i \leq n-1$. The image of $F$ is called the \defnemph{$l$-affine Weyl group (of type $\tilde{A}_n$)} and is denoted $\Wl$. Since $F$ is injective, it induces an isomorphism $W \iso \Wl$, so that $(\Wl,S_l)$ is a Coxeter system. We also write $\Wlcosets$ for the minimal length representatives of the right cosets $\Wl \backslash W$.
\end{defn}

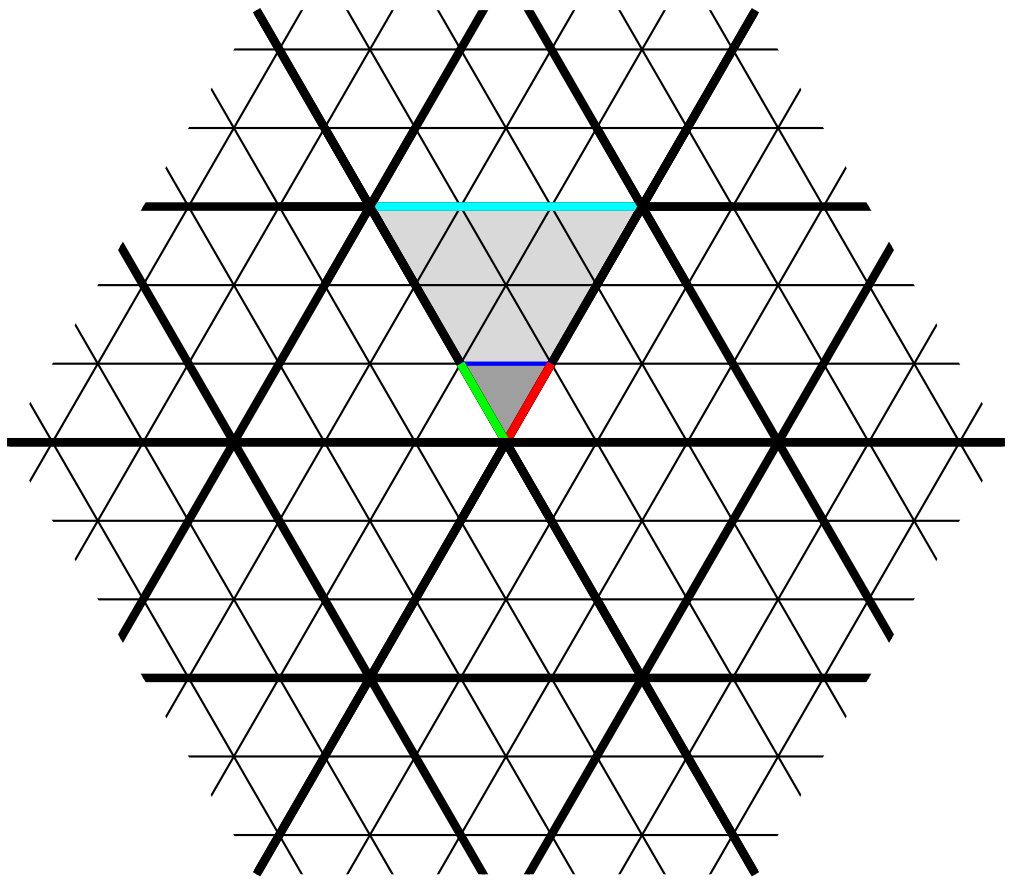
\begin{figure}
\begin{center}
   \begin{tikzpicture}[scale=1]
 
  \tikzstyle{axes}=[very thick,>=stealth]
  \tikzstyle{grid lines}=[thin]
  \tikzstyle{alcoves}=[thick,color=blue!80]
  \definecolor{realblue}{rgb}{0,1,1}
  
   \path  (0,0)  coordinate (origin); 
  
   


   \path[fill,gray!30](origin) --++(60:3*0.6) --++(180:3*0.6) --++(300:3*0.6) --cycle;
   \path[fill,gray!75](origin) --++(60:0.6) --++(180:0.6) --++(300:0.6) --cycle;

       \begin{scope}

      \clip(0,0)-- (120:0.6*5.5)--++(0:0.6*5.5)--(0,0); 
        \foreach \i in {0,...,35}
  {
    \path (origin)++(60:0.6*\i cm)  coordinate (a\i);
    \path (origin)++(120:0.6*\i cm)  coordinate (b\i);
    \path (a\i)++(120:18cm) coordinate (ca\i);
    \path (b\i)++(60:18cm) coordinate (cb\i);
}
   \path (b20)++(60:0.6*5.5)  coordinate (step1);
      \path (step1)++(0:0.6*5.5)  coordinate (step2);
      \path (step2)++(-60:0.6*5.5)  coordinate (step3); 
      \path (step3)++(0:0.6*5.5)  coordinate (step4);       
      \path (step4)++(-60:0.6*5.5)  coordinate (step5);

  \foreach \i in {0,...,35}    
  { \draw[grid lines]  (a\i) -- (ca\i)  (b\i) -- (cb\i);
     \draw[grid lines]   (a\i) -- (b\i)  ; } 

 \foreach \i in {0,3,6,...,24}    
  { 
  \draw[ultra thick]  (a\i) -- (ca\i);  
  \draw[ultra thick] (b\i) -- (cb\i);
     \draw[ultra thick]  (a\i) -- (b\i)  ; 
     } 
 
   \end{scope}

       \begin{scope}

       \clip(0,0)-- (120:0.6*5.5)--++(-120:0.6*5.5)--(0,0); 
        \foreach \i in {0,...,35}
  {
    \path (origin)++(180:0.6*\i cm)  coordinate (a\i);
    \path (origin)++(120:0.6*\i cm)  coordinate (b\i);
    \path (a\i)++(120:18cm) coordinate (ca\i);
    \path (b\i)++(180:18cm) coordinate (cb\i);
}
   \path (b20)++(180:0.6*5)  coordinate (step1);
      \path (step1)++(0:0.6*5)  coordinate (step2);
      \path (step2)++(-60:0.6*5)  coordinate (step3); 
      \path (step3)++(0:0.6*5)  coordinate (step4);       
      \path (step4)++(-60:0.6*5)  coordinate (step5);

  \foreach \i in {0,...,35}    
  { \draw[grid lines]  (a\i) -- (ca\i)  (b\i) -- (cb\i);
     \draw[grid lines]   (a\i) -- (b\i)  ; } 

 \foreach \i in {0,3,6,...,24}    
  { 
  \draw[ultra thick]  (a\i) -- (ca\i)  (b\i) -- (cb\i);
     \draw[ultra thick]  (a\i) -- (b\i)  ; 
     } 
 
   \end{scope}

       \begin{scope}

       \clip(0,0)-- (-120:0.6*5.5)--++(120:0.6*5.5)--(0,0); 
        \foreach \i in {0,...,35}
  {
    \path (origin)++(180:0.6*\i cm)  coordinate (a\i);
    \path (origin)++(-120:0.6*\i cm)  coordinate (b\i);
    \path (a\i)++(-120:18cm) coordinate (ca\i);
    \path (b\i)++(180:18cm) coordinate (cb\i);
}
   \path (b20)++(180:0.6*5)  coordinate (step1);
      \path (step1)++(0:0.6*5)  coordinate (step2);
      \path (step2)++(-60:0.6*5)  coordinate (step3); 
      \path (step3)++(0:0.6*5)  coordinate (step4);       
      \path (step4)++(-60:0.6*5)  coordinate (step5);

  \foreach \i in {0,...,35}    
  { \draw[grid lines]  (a\i) -- (ca\i)  (b\i) -- (cb\i);
     \draw[grid lines]   (a\i) -- (b\i)  ; } 

 \foreach \i in {0,3,6,...,24}    
  { 
  \draw[ultra thick]  (a\i) -- (ca\i)  (b\i) -- (cb\i);
     \draw[ultra thick]  (a\i) -- (b\i)  ; 
     } 
 
   \end{scope}

       \begin{scope}

       \clip(0,0)-- (-120:0.6*5.5)--++(0:0.6*5.5)--(0,0); 
        \foreach \i in {0,...,35}
  {
    \path (origin)++(-60:0.6*\i cm)  coordinate (a\i);
    \path (origin)++(-120:0.6*\i cm)  coordinate (b\i);
    \path (a\i)++(-120:18cm) coordinate (ca\i);
    \path (b\i)++(-60:18cm) coordinate (cb\i);
}
   \path (b20)++(-60:0.6*5)  coordinate (step1);
      \path (step1)++(0:0.6*5)  coordinate (step2);
      \path (step2)++(-60:0.6*5)  coordinate (step3); 
      \path (step3)++(0:0.6*5)  coordinate (step4);       
      \path (step4)++(-60:0.6*5)  coordinate (step5);

  \foreach \i in {0,...,35}    
  { \draw[grid lines]  (a\i) -- (ca\i)  (b\i) -- (cb\i);
     \draw[grid lines]   (a\i) -- (b\i)  ; } 

 \foreach \i in {0,3,6,...,24}    
  { 
  \draw[ultra thick]  (a\i) -- (ca\i)  (b\i) -- (cb\i);
     \draw[ultra thick]  (a\i) -- (b\i)  ; 
     } 
 
   \end{scope}

   \begin{scope}

       \clip(0,0)-- (-60:0.6*5.5)--++(60:0.6*5.5)--(0,0); 
        \foreach \i in {0,...,35}
  {
    \path (origin)++(-60:0.6*\i cm)  coordinate (a\i);
    \path (origin)++(0:0.6*\i cm)  coordinate (b\i);
    \path (a\i)++(0:18cm) coordinate (ca\i);
    \path (b\i)++(-60:18cm) coordinate (cb\i);
}
   \path (b20)++(-60:0.6*5)  coordinate (step1);
      \path (step1)++(0:0.6*5)  coordinate (step2);
      \path (step2)++(-60:0.6*5)  coordinate (step3); 
      \path (step3)++(0:0.6*5)  coordinate (step4);       
      \path (step4)++(-60:0.6*5)  coordinate (step5);

  \foreach \i in {0,...,35}    
  { \draw[grid lines]  (a\i) -- (ca\i)  (b\i) -- (cb\i);
     \draw[grid lines]   (a\i) -- (b\i)  ; } 

 \foreach \i in {0,3,6,...,24}    
  { 
  \draw[ultra thick]  (a\i) -- (ca\i)  (b\i) -- (cb\i);
     \draw[ultra thick]  (a\i) -- (b\i)  ; 
     } 
 
   \end{scope}

   \begin{scope}

       \clip(0,0)-- (0:0.6*5.5)--++(120:0.6*5.5)--(0,0); 
        \foreach \i in {0,...,35}
  {
    \path (origin)++(60:0.6*\i cm)  coordinate (a\i);
    \path (origin)++(0:0.6*\i cm)  coordinate (b\i);
    \path (a\i)++(0:18cm) coordinate (ca\i);
    \path (b\i)++(60:18cm) coordinate (cb\i);
}
   \path (b20)++(60:0.6*5)  coordinate (step1);
      \path (step1)++(0:0.6*5)  coordinate (step2);
      \path (step2)++(-60:0.6*5)  coordinate (step3); 
      \path (step3)++(0:0.6*5)  coordinate (step4);       
      \path (step4)++(-60:0.6*5)  coordinate (step5);

  \foreach \i in {0,...,35}    
  { \draw[grid lines]  (a\i) -- (ca\i)  (b\i) -- (cb\i);
     \draw[grid lines]   (a\i) -- (b\i)  ; } 

 \foreach \i in {0,3,6,...,24}    
  { 
  \draw[ultra thick]  (a\i) -- (ca\i)  (b\i) -- (cb\i);
     \draw[ultra thick]  (a\i) -- (b\i)  ; 
     } 
 
   \end{scope}


 \draw[ultra thick](origin) --++(0:0.6*5.5); 
 \draw[ultra thick](origin) --++(120:0.6*5.5); \draw[ultra thick](origin) --++(-120:0.6*5.5);
 \draw[ultra thick](origin) --++(60:0.6*5.5); \draw[ultra thick](origin) --++(-60:0.6*5.5);
 \draw[ultra thick](origin) --++(180:0.6*5.5);

 \draw (origin) ++(60:0.6) [thick, blue] --++(180:0.6);
 \draw[ultra thick, red] (origin) --++(60:0.6);
 \draw[ultra thick, green] (origin) --++(120:0.6);
 \draw[ultra thick] (origin) --++(0:0.6);
 \draw[ultra thick] (origin) --++(180:0.6);
 \draw[ultra thick] (origin) --++(240:0.6);
 \draw[ultra thick] (origin) --++(300:0.6);

 \draw (origin) ++(60:3*0.6) [ultra thick, realcyan] --++(180:3*0.6);
 \draw (origin) ++(60:3*0.6) [ultra thick] --++(0:0.6);
 \draw (origin) ++(60:3*0.6) [ultra thick] --++(60:0.6);
 \draw (origin) ++(60:3*0.6) [ultra thick] --++(120:0.6);
 \draw (origin) ++(60:3*0.6) [ultra thick] --++(240:0.6);
 \draw (origin) ++(60:3*0.6) [ultra thick] --++(300:0.6);
 \draw (origin) ++(120:3*0.6) [ultra thick] --++(60:0.6);
 \draw (origin) ++(120:3*0.6) [ultra thick] --++(120:0.6);
 \draw (origin) ++(120:3*0.6) [ultra thick] --++(180:0.6);
 \draw (origin) ++(120:3*0.6) [ultra thick] --++(240:0.6);
 \draw (origin) ++(120:3*0.6) [ultra thick] --++(300:0.6);

\end{tikzpicture}
\end{center}
\caption{The $l$-alcoves for $l=3$ and $W$ of type $\widetilde{A}_2$. The reflection hyperplanes for $s_0,s_1,s_2$ have been colored blue, red, and green respectively, while the reflection hyperplane for $s_{0,3}$ has been colored cyan.}
\label{fig:lalcgeom}
\end{figure}

The visual picture for the $l$-affine Weyl group is as a dilated version of the ordinary affine Weyl group. Recall the standard affine action of $W$ on
$(n-1)$-dimensional Euclidean space, where the generators $s_1,s_2,\dotsc,s_{n-1},s_0$ act as affine reflections. This action divides Euclidean space into simplicial regions called alcoves,
which are in bijection with the elements of $W$. Two alcoves are adjacent if they correspond to $w$ and $ws_i$ for some $w \in W$ and $s_i \in S$. Meanwhile, the action of $\Wl$ splits
the Euclidean space into $l$-alcoves, which are unions of the original alcoves forming a giant simplex, whose side lengths are $l$ times the original side lengths. The alcoves
corresponding to elements in $\Wlcosets$ are those which lie in the fundamental $l$-alcove. 
See Figure \ref{fig:lalcgeom} for an example in type $\tilde{A}_2$.

\begin{rem}
A warning to the reader regarding terminology.
The Coxeter group $W \iso \Wl$ has a well-understood presentation as a Euclidean reflection group, which gives rise to the geometry of reflection hyperplanes, alcoves, etc. 
As a result we will often use familiar geometric terminology when working with $W$. 
For example, any conjugate of a simple reflection is also called a reflection; under the Euclidean action it corresponds to reflection about some affine hyperplane $H_{\alpha^\vee,k}$ determined by a coroot $\alpha^\vee$ and an integer $k$. 
Thus we will often label reflections in $W$ via these affine reflection hyperplanes. 
It is vital to understand that this affine geometric setting is not directly related to the deformed realization (even though, as a realization, it is also a reflection representation!).
\end{rem}

\subsection{The twisted realization}

For integers $0 \leq i \leq n-1$ we write
\begin{align*}
\alpha_{i,l}& =\begin{cases}
\alpha_i & \text{if $1 \leq i \leq n-1$,} \\
[l-1]\alpha_{\rm long}+[l]\alpha_0 & \text{if $i=0$,}
\end{cases} \\
\alpha_{i,l}^\vee & =\begin{cases}
\alpha_i^\vee & \text{if $1 \leq i \leq n-1$,} \\
[l-1]\alpha_{\rm long}^\vee+[l]\alpha_0^\vee & \text{if $i=0$.}
\end{cases}
\end{align*}



\begin{defn}
Let $V$ be a deformed affine realization. 
The \defnemph{$F$-twist of $V$} (denoted $V^F$) is the realization for $(W,S)$ with the same underlying space $V$, and with root/coroot subsets $\{\alpha_{i,l}\}$ and $\{\alpha_{i,l}^\vee\}$ respectively. The action of $W$ on $V^F$ is denoted $\cdot_F$, so that we may disambiguate $w \cdot v$ and $w \cdot_F v$ for a vector $v$ in the underlying space $V$.
\end{defn}

It is not entirely obvious that $V^F$ is indeed a realization. 
We will show below that this is the case, and that the induced action of $W$ arises from the Frobenius map.
 
Note that $s_{0,l}$ is a conjugate of either $s_0$ or $t_{\rm long}$ (depending on the parity of $l$). If $t = w s w^{-1}$ for some $s \in S$, then $t$ should act (in $V$) by reflection across the root $w(\alpha_s)$. We effectively computed in \eqref{eq:quantumdihedralroots} that the root corresponding to $s_{0,l}$ is $\alpha_{0,l}$, as we justify in the proof below. 

\begin{prop} \label{prop:Ftwistisrealization}
Let $V$ be a deformed affine realization.
Then $V^F$ is also a deformed affine realization. Its Cartan matrix is
\begin{equation} \label{eq:typeAndilated}
(a^{q^l}_{ij})=\begin{pmatrix}
 2 & -1 &    &  &  & -q^{-l} \\
-1 &  2 & -1 &  &  &  \\
   & -1 & \ddots & \ddots &   &  \\
   &    & \ddots & \ddots & -1 &  \\
   &    &        & -1 & 2 & -q^l \\
-q^l &  &  &  & -q^{-l} & 2
\end{pmatrix}
\end{equation}
when $n \ge 3$, and
\begin{equation} \label{eq:typeA1dilated}
(a^{q^l}_{ij})=\begin{pmatrix}
2 & -(q^l+q^{-l}) \\
-(q^l+q^{-l}) & 2
\end{pmatrix}
\end{equation}
when $n=2$. 
Moreover we have $w \cdot_F v = F(w)v$ (i.e.~it is the $F$-twist of the usual action on $V$).
\end{prop}

\begin{proof}
Since the finite reflections, roots, and coroots are unchanged, we need only check three things: \begin{itemize} \item that $\langle \alpha_{0,l}^\vee, \alpha_{0,l} \rangle = 2$,
\item that the Cartan matrix is as stated in the last row and column,
 \item that the action of $s_{0,l}$ on $V$ agrees with the formula
\begin{equation} \label{eq:reflections0l} s_{0,l}(v) = v - \langle \alpha_{0,l}^\vee, v \rangle \alpha_{0,l} \text{.} \end{equation}
\end{itemize}

Because $\langle \alpha_0^\vee,\alpha_{\rm long} \rangle = -[2]$ and vice versa, 
\begin{equation} \langle \alpha_{0,l}^\vee, \alpha_{0,l} \rangle = 2 [l-1]^2- 2 [2][l][l-1] + 2[l]^2 = 2([l-1]^2 - [l][l-2]) = 2 \text{.} \end{equation}
In the penultimate equality we used $[2][l-1] = [l] + [l-2]$, and in the last we used
\begin{equation} [m][m] = [m+1][m-1] + 1 \end{equation}
for $m = l-1$. Note also that
\begin{equation} \langle \alpha_{0,l}^\vee, \alpha_{\rm long} \rangle = 2[l-1] - [2][l] = [l-1]-[l+1] = -(q^l + q^{-l}) \text{,} \end{equation}
which handles the Cartan matrix when $n=2$.

Suppose that $n \ge 3$. We have
\begin{equation} \langle \alpha_i^\vee, \alpha_{0,l} \rangle = \langle \alpha_{0,l}^\vee, \alpha_i \rangle = 0 \end{equation}
for all integers $2 \le i \le n-2$, since $\alpha_i^\vee$ is perpendicular to both $\alpha_0$ and $\alpha_{\rm long}$.
Note that
\begin{equation} \langle \alpha_1^\vee, \alpha_{\rm long} \rangle = 1 = \langle \alpha_{\rm long}^\vee,\alpha_1 \rangle \end{equation}
and
\begin{equation} \langle \alpha_{n-1}^\vee, \alpha_{\rm long} \rangle = 1 = \langle \alpha_{\rm long}^\vee,\alpha_{n-1} \rangle \end{equation}
by standard computations in the finite reflection representation. Thus
\begin{equation} \langle \alpha_1^\vee, \alpha_{0,l} \rangle = [l-1] - q^{-1} [l] = - q^{-l}, \end{equation}
giving the correct value in the upper right corner of the Cartan matrix. We leave the reader to verify the other entries of the Cartan matrix by similar methods.

%

Now we verify that the action of $s_{0,l}$ obeys \eqref{eq:reflections0l}. Let us assume first that $l = 2k+1$ is odd, so that $s_{0,l}$ is conjugate to $s_0$. Let $w = (s_0 t_{\rm long})^k$, so that $s_{0,l} = w s_0 w^{-1}$. Then (following the standard argument in linear algebra) we have
\begin{equation} s_{0,l}(v) = w \left(w^{-1} v - \langle \alpha_0^\vee, w^{-1} v \rangle \alpha_0 \right) = v - \langle w(\alpha_0^\vee), v \rangle w(\alpha_0). \end{equation}
Here we used that $\langle x,y \rangle = \langle wx, wy \rangle$. To match this formula with \eqref{eq:reflections0l} we need only verify that $w(\alpha_0) = \alpha_{0,l}$ and $w(\alpha_0^\vee) = \alpha_{0,l}^\vee$. The statement about roots is precisely \eqref{eq:quantumdihedralrootsodd}, and the statement about coroots is completely analogous.

When $l = 2k$ is even then $s_{0,l}$ is conjugate to $t_{\rm long}$. Let $w = (s_0 t_{\rm long})^{k-1} s_0$, so that $s_{0,l} = w t_{\rm long} w^{-1}$. By similar arguments, the result follows from \eqref{eq:quantumdihedralrootseven}.
\end{proof}

\begin{prop}[c.f.~{\cite[Lemma~1.10]{matrixrecursion}}] \label{prop:frobisboring}
For any deformed affine realization $V$, the $F$-twist $V^F$ is ordinary if and only if $q^l = 1$, and minusordinary if and only if $q^l=-1$. 
Moreover, for a commutative $\mathcal{A}_q$-algebra $\Bbbk'$ the specialization $\Bbbk' \otimes V_q^F$ is isomorphic to the boring realization $V_{\rm bore}$ of $W$ if and only if in $\Bbbk'$ 
\begin{enumerate}[label={\rm (\arabic*)}]
\item $q^{l-1}+q^{l-2}+\dotsb+q+1=0$ when $l$ is odd;

\item $q^{l-2}+q^{l-4}+\dotsb+q^2+1=0$ when $l$ is even and $2$ is invertible in $\Bbbk$;

\item $q^l=1$ when $l$ is even and $\Bbbk$ is a field of characteristic $2$.
\end{enumerate}
Similarly $V_q^F$ specializes to the minusboring realization $V_{-{\rm bore}}$ if and only if in $\Bbbk'$
\begin{enumerate}
\item $q^{l-1}-q^{l-2}+q^{l-3}-\dotsb-q+1=0$ when $l$ is odd;

\item $q^l=-1$ when $l$ is even.
\end{enumerate}
\end{prop}

\begin{cor}
Let $\Bbbk'$ be a commutative $\mathcal{A}_q$-algebra.
\begin{itemize}
\item If $q \in \Bbbk'$ is a primitive $l$th root of unity then the specialization $\Bbbk' \otimes V_q^F$ is $V_{\rm bore}$.

\item If $q^2 \in \Bbbk'$ is a primitive $l$th root of unity then the specialization $\Bbbk' \otimes V_q^F$ is $V_{{\rm bore}}$ or $V_{-{\rm bore}}$.
\end{itemize}
\end{cor}

\begin{proof}[Proof of Proposition \ref{prop:frobisboring}]
The Cartan matrix \eqref{eq:typeAndilated} of $V^F$ specializes to the (minus)ordinary affine Cartan matrix if and only if $q^l=\pm 1$. 
It remains to determine when $\alpha_{0,l} = \mp \alpha_{\rm long}$, or equivalently, when $[l]=0$ and $[l-1]=\mp 1$. 
We first note that
\begin{equation}
q^{l-1} [l] = 1 + q^2 + \ldots + q^{2l-2} = \frac{q^{2l}-1}{q^2 - 1}
\end{equation}
and 
\begin{equation}
[l-1] = q[l] - q^l \text{.}
\end{equation}
Thus the ideal of $\mathcal{A}_q=\Bbbk[q^{\pm 1}]$ generated by $[l]$ and $[l-1]\pm 1$ is
\begin{equation}
([l],[l-1] \pm 1) = ([l],q[l]-q^l \pm 1) = ([l],q^l \mp 1) = \left(\frac{q^{2l}-1}{q^2-1},q^l \mp 1\right) \text{.}
\end{equation}
We will show that in each of the three cases the ideal above is principal with the given generator.

First suppose $l$ is odd. 
As $l-1$ is even, $q^2-1$ divides $q^{l-1}-1$. 
We calculate
\begin{align*}
\frac{q^{2l}-1}{q^2-1} - (q^l \mp 1)q\frac{q^{l-1}-1}{q^2-1}& =\frac{(q^{2l}-1) - (q^l \mp 1)(q^l-q)}{q^2-1} \\
& =\frac{q^{l+1} \pm q^l \mp q-1}{q^2-1} \\
& =\frac{(q^l \mp 1)(q \pm 1)}{(q-1)(q+1)} \\
& =\frac{q^l \mp 1}{q \mp 1} \\
& =q^{l-1}\pm q^{l-2}+q^{l-3} \pm \dotsb \pm q+1
\end{align*}
This shows that the ideal above is principal with the given generator as required.


Next suppose $l$ is even and $2$ is invertible.  
Now $q^2-1$ divides $q^l-1$, and we calculate
\begin{align*}
\frac{1}{2}\frac{q^{2l}-1}{q^2-1} - \frac{1}{2}(q^l - 1)\frac{q^l \mp 1}{q^2-1} & =\frac{1}{2}\frac{(q^{2l}-1)-(q^l-1)^2}{q^2-1} \\
& =\frac{q^l-1}{q^2-1} \\
& = (q^{l-2}+q^{l-4}+\dotsb+q^2+1) \text{.}
\end{align*}
This again shows that the ideal $([l],q^l-1)$ is principal, with generator $q^{l-2}+q^{l-4}+\dotsb+q^2+1$. 
For the other sign, we observe that
\begin{equation*}
\frac{q^{2l}-1}{(q^2-1)(q^l+1)}=\frac{q^l-1}{q^2-1}=q^{l-2}+q^{l-4}+\dotsb+q^2+1 \text{,}
\end{equation*}
so the ideal $([l],q^l+1)$ is principal, generated by $q^l+1$.


Finally suppose $l$ is even and $\Bbbk$ is a field of characteristic $2$. 
Then 
\begin{equation*}
\frac{q^{2l}-1}{q^2-1}=\frac{(q^l-1)^2}{(q-1)^2}=\left(\frac{q^{l/2}-1}{q-1}\right)^2 (q^l-1) \text{,}
\end{equation*}
and again the ideal $([l],q^l-1)$ is principal, this time generated by $q^l-1$.
%
%
\end{proof}

\section{\texorpdfstring{$\Wl$}{Wl} is a good reflection subgroup}

The following section is the technical heart of the paper, where we show that the broader framework for matrix recursion (introduced in \cite{williamson-reflectionsubgps}) holds in the exotic setting.
Unlike in the ordinary case, we cannot streamline our arguments by interpreting $W$ as a Euclidean reflection group; instead we must perform these calculations ``by hand'' directly in $V_q$ or $V_z$.
	
\subsection{The coefficient of \texorpdfstring{$\alpha_0$}{alpha0}}

Matrix recursion in positive characteristic heavily relies on two results (\cite[Lemma~1.10]{matrixrecursion} and \cite[Lemma~1.13]{matrixrecursion}) about the specialization of $V_q$ at $q=1$. We have already proven the quantum analogue of \cite[Lemma~1.10]{matrixrecursion}. Here is the quantum analogue of the other result.

\begin{prop}[{\cite[Lemma~1.13]{matrixrecursion}}] \label{prop:rlzcoefs}
Let $w \in \Wlcosets$. The coefficient of $\alpha_{0}$ in $w\alpha_i \in V_q$ is a multiple of $[l]$ if and only if $\Wl ws_i=\Wl w$. When this happens we have $ws_iw^{-1}=s_{j,l}$ for some integer $0 \leq j \leq n-1$ and $w\alpha_i=\alpha_{j,l}$.
\end{prop}

The rest of this section constitutes the proof of Proposition \ref{prop:rlzcoefs}. We will restate this proposition in plainer language shortly.

Let us visualize the elements of $W$ as alcoves. Suppose $w$ and $ws_i$ are adjacent alcoves such that $ws_i>w$. Label the wall between these alcoves with the coefficient of $\alpha_{0}$ in $w(\alpha_i)$. This label also gives (minus) the coefficient of $\alpha_{0}$ in $ws_i(\alpha_i)$, since $ws_i(\alpha_i)=-w(\alpha_i)$. For example, when $n=3$ the first few alcove walls in $\Wlcosets$ have the following labels:

\begin{equation} \label{eq:n=3alcoveslabeled}
{
\labellist
\scriptsize\hair 2pt
 \pinlabel {{\color{gray} $1$}} [ ] at 245 65
 \pinlabel {{\color{gray} $s_0$}} [ ] at 246 133
 \pinlabel {{\color{gray} $s_0 s_1$}} [ ] at 300 160
 \pinlabel {{\color{gray} $s_0 s_1 s_2$}} [ ] at 300 224
 \pinlabel {{\color{gray} $s_0 s_2$}} [ ] at 187 160
 \pinlabel {{\color{gray} $s_0 s_2 s_1$}} [ ] at 188 221
 \pinlabel {{\color{gray} $s_0 t_{\rm long}$}} [ ] at 246 255
 \pinlabel {{\color{gray} $s_0 t_{\rm long} s_0$}} [ ] at 246 316
 \pinlabel {{\color{gray} $s_0 t_{\rm long} s_0 s_1$}} [ ] at 301 356
 \pinlabel {{\color{gray} $s_0 s_1 s_2 s_0 s_1$}} [ ] at 354 315
 \pinlabel {{\color{gray} $s_0 s_1 s_2 s_0$}} [ ] at 354 260
 \pinlabel {{\color{gray} $s_0 s_1 s_2 s_0 s_1 s_2$}} [ ] at 410 351
 \pinlabel {{\color{gray} $s_0 t_{\rm long} s_0 s_2$}} [ ] at 190 353
 \pinlabel {{\color{gray} $s_0 s_2 s_1 s_0 s_2$}} [ ] at 136 319
 \pinlabel {{\color{gray} $s_0 s_2 s_1 s_0$}} [ ] at 131 261
 \pinlabel {{\color{gray} $s_0 s_2 s_1 s_0 s_2 s_1$}} [ ] at 80 355
 \pinlabel {$1$} [ ] at 245 106
 \pinlabel {$q$} [ ] at 278 146
 \pinlabel {$q^{-1}$} [ ] at 212 146
 \pinlabel {$[2]$} [ ] at 190 199
 \pinlabel {$[2]$} [ ] at 301 199
 \pinlabel {$q^{-1}$} [ ] at 267 241
 \pinlabel {$q$} [ ] at 223 241
 \pinlabel {$q[2]$} [ ] at 338 241
 \pinlabel {$q[3]$} [ ] at 353 293
 \pinlabel {$q[3]$} [ ] at 392 336
 \pinlabel {$q^{-2}$} [ ] at 321 336
 \pinlabel {$[3]$} [ ] at 245 293
 \pinlabel {$q[2]$} [ ] at 283 336
 \pinlabel {$q^{-1}[2]$} [ ] at 203 336
 \pinlabel {$q^{-1}[2]$} [ ] at 146 241
 \pinlabel {$q^{-1}[3]$} [ ] at 134 293
 \pinlabel {$q^2$} [ ] at 173 336
 \pinlabel {$q^{-1}[3]$} [ ] at 95 336
\endlabellist
\centering
\ig{0.65}{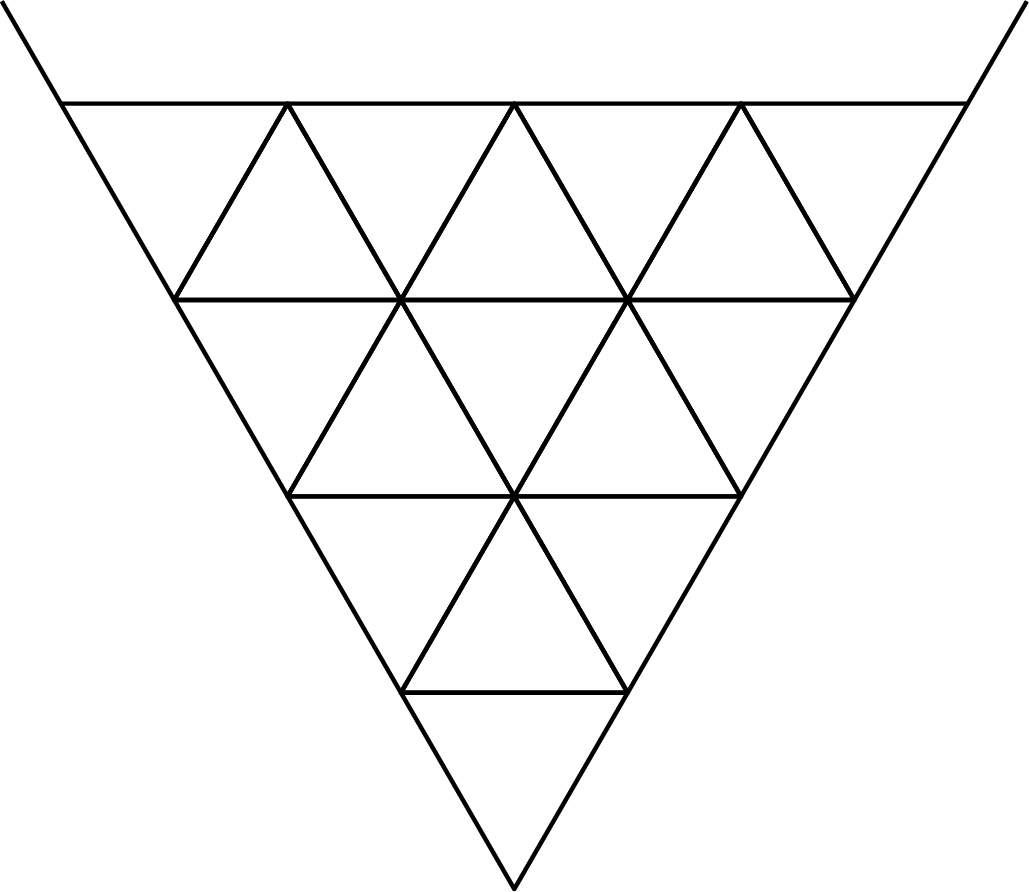}
}
\end{equation}
The walls on the right and left boundary of this picture all have the label $0$.

One can rephrase Proposition \ref{prop:rlzcoefs} as follows: for any wall between two alcoves, $[l]$ divides the label on this wall if and only if the wall lies on a reflection
hyperplane for the dilated group $\Wl$. In other words, the walls where $[l]$ divides the label are the walls between $l$-alcoves. The reader should convince themselves of this in the
example above when $l=3$. We remind the reader that $[l]$ divides $[k]$ (as Laurent polynomials) whenever $l$ divides $k$ (as integers).

We have already proven Proposition \ref{prop:rlzcoefs} when $n=2$, being an immediate consequence of the computations in \eqref{eq:quantumdihedralroots}. We assume $n \ge 3$ below.

\begin{figure}
\begin{equation*}
{
\labellist
\small\hair 2pt
 \pinlabel {$w$} [ ] at 283 660
 \pinlabel {$ws_i$} [ ] at 256 673
 \pinlabel {$ws_j$} [ ] at 310 673
 \pinlabel {$ws_j s_i$} [ ] at 310 703
 \pinlabel {$ws_i s_j s_i$} [ ] at 283 720
 \pinlabel {$ws_i s_j$} [ ] at 256 703
\endlabellist
\centering
\ig{1}{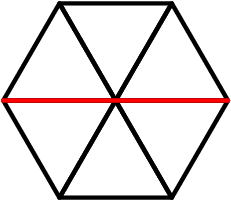}
}
\end{equation*}
\caption{For any $w$ and integers $j=i \pm 1$, the walls between the alcoves labeled $ws_i$ and $ws_i s_j$ and $ws_j$ and $ws_j s_i$ lie on the same reflection hyperplane.}
\label{fig:adjalcoves}
\end{figure}
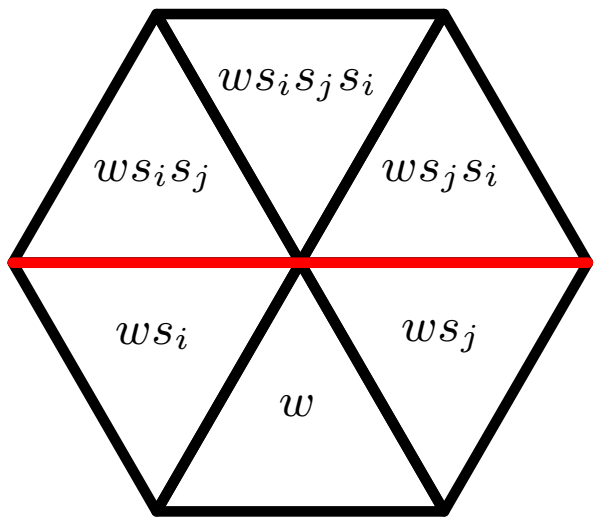

The exotic realization $V_q$ has the following property: for all integers $0 \leq i,j \leq n-1$, $s_i(\alpha_j)=q^k s_j(\alpha_i)$ for some integer $k$. (This corresponds to the fact that the affine root system $\tilde{A}_{n-1}$ is simply laced.) So for any $w \in W$, $ws_i(\alpha_j)$ and $ws_j(\alpha_i)$ are equal up to a power of $q$, and their coefficients of $\alpha_0$ are also equal up to a power of $q$. In our alcove-wall picture, this means that the wall between $ws_i$ and $ws_i s_j$ and the wall between $ws_j$ and $ws_j s_i$ have the same label up to a power of $q$. In the particular case that $i$ and $j$ are adjacent (i.e.~$j=i \pm 1$) these two walls lie on the same reflection hyperplane (see Figure \ref{fig:adjalcoves}), and conversely any two walls on the same reflection hyperplane can be connected by a sequence of walls of this form. 

Thus it suffices to calculate the label for a single wall in each reflection hyperplane intersecting the fundamental $l$-alcove.

In the $n=3$ example \eqref{eq:n=3alcoveslabeled}, one can observe that every reflection hyperplane intersecting the fundamental alcove has a wall along the path
\[ 1 \to s_0 \to s_0s_1 \to s_0s_1s_2 \to s_0s_1s_2s_0 \to s_0s_1s_2s_0s_1 \to \dotsb \]
or a wall along the path
\[ 1 \to s_0 \to s_0s_2 \to s_0s_2s_1 \to s_0s_2s_1s_0 \to s_0s_2s_1s_0s_2 \to \dotsb \text{.} \]
An \defnemph{alcove sequence} is a sequence of elements of $W$, each of which differs from the previous by crossing a single wall.
Note that the labels on the walls along either alcove sequence above are, up to a power of $q$, equal to
\[ (1, 1, [2], [2], [3], [3], \ldots). \]
From this one can deduce that the walls where $[l]$ divides the label are precisely the reflection walls of $\Wl$, in this case of $n=3$.

For any $n$, there are $n$ alcove sequences (not quite analogous to the two above when $n=3$) which intersect every reflection hyperplane (not just the ones meeting the
fundamental alcove), and where the labels on each path are computable in a straightforward fashion. This will be the strategy for our proof.

For $i$ an integer define the following alcove sequence
\begin{equation}
w^{(i)}_m=\begin{cases}
w^{(i)}_{m-1}s_{i+m-1} & \text{if $m>0$,} \\
1 & \text{if $m=0$.}
\end{cases}
\end{equation}
For example, when $n=3$, $w^{(2)}_7 = s_2 s_3 s_0 s_1 s_2 s_3 s_0$. For each $i$, the sequence $w^{(i)}_m$ should be thought of as walking through the alcoves in a straight line away from the origin. 
The lemma below states that these straight lines will intersect with every affine reflection hyperplane (think: these lines form a basis for $V$).

\begin{lem} \label{lem:exhausts-hyperplanes}
For every reflection hyperplane $H$, there exist non-negative integers $i,m$ such that
the wall between adjacent alcoves $w^{(i)}_m$ and $w^{(i)}_{m+1}$ is contained in $H$. Moreover, if $H$ intersects the fundamental $l$-alcove, then $m \leq (n-1)(l-1)$.
\end{lem}

This result is easy. We include the proof and supplementary background material in the next section.


Now fix $1 \le i \le n$ with $n \ge 3$. To label the walls on the alcove sequence $\{w^{(i)}_m\}_{m \ge 0}$, we must compute $w^{(i)}_m(\alpha_{i+m})$ for all $m$.

\begin{exam} \label{exam:Vqcoefsn=4}
 Let $n=4$ and $i=2$. We have
\begin{align*} 1(\alpha_2) &= \alpha_2 \\
	s_2(\alpha_3) &= \alpha_2 + \alpha_3 \\
	s_2 s_3(\alpha_0) &= q \alpha_2 + q \alpha_3 + \alpha_0  \\
	s_2 s_3 s_0(\alpha_1) &= q[2] \alpha_2 + q^2 \alpha_3 + q\alpha_0 + \alpha_1  \\
	s_2 s_3 s_0 s_1 (\alpha_2) &= q[2] \alpha_2 + q[2]\alpha_3 + q \alpha_0 + \alpha_1   \\
	s_2 s_3 s_0 s_1 s_2 (\alpha_3) &= q[2] \alpha_2 + q[2]\alpha_3 + [2] \alpha_0 + \alpha_1  \\
	s_2 s_3 s_0 s_1 s_2 s_3 (\alpha_0) &= q[3] \alpha_2 + q^2[2] \alpha_3 + q[2]\alpha_0  + [2] \alpha_1 \\
	s_2 s_3 s_0 s_1 s_2 s_3 s_0 (\alpha_1) &=  q^2[3]\alpha_2 +  q^2[3] \alpha_3 +  q^2[2]\alpha_0 +  q[2]\alpha_1
 \end{align*}
\end{exam}
 
Ignoring the powers of $q$, the pattern is that quantum numbers leapfrog in groups of $n-1$, illustrated with $n=4$: 
\begin{equation} 
\begin{gathered}
\begin{tikzpicture}[descr/.style={fill=white,inner sep=1.5pt}]
        \matrix (m) [
            matrix of math nodes,
            row sep=1.5em,
            column sep=1em,
            text height=1.5ex, text depth=0.25ex
        ]
        { ([k+1],[k],[k],[k]) & ([k+1],[k+1],[k],[k]) \\
            ([k+1],[k+1],[k+1],[k]) & ([k+2],[k+1],[k+1],[k+1]) \\
        };

        \path[overlay,->]
        (m-1-1) edge (m-1-2)
        (m-1-2) edge[out=355,in=175] (m-2-1)
        (m-2-1) edge (m-2-2);
\end{tikzpicture}
\end{gathered}
\end{equation}
and then the pattern repeats. The last step in this pattern is the \defnemph{leapfrog} step, where $[k]$ jumps over $[k+1]$ to become $[k+2]$. In each case, $\alpha_i$ is the first number to get coefficient $[k+1]$, then $\alpha_{i+1}$ is the second, and so forth. The start of this pattern is $([1],[0],[0],[0])$.

To prove a general version of this pattern, we will first find a closed-form expression for these roots in the more symmetric realization $V_z$. 
As we are unconcerned with powers of $q$, we can then apply Proposition \ref{prop:VqVzequiv} to transform this into the relevant statement for the realization $V_q$. 

\begin{lem} \label{lem:Vzwimexpression}
Suppose $n \geq 3$. 
Fix integers $1 \leq i \leq n$ and $m\geq 0$, and let $k,r$ be integers such that $m=k(n-1)+r$ and $0 \leq r<n-1$. 
(In other words, $k$ and $r$ are respectively the quotient and remainder of $m$ upon division by $n-1$.)
Then in the realization $V_z$ we have
\begin{equation}
w^{(i)}_m(\alpha_{i+m}) = \sum_{j=0}^{n-1} \frac{z^{-m}(1-z^{kn})}{1-z^n} z^j\alpha_{i+j} + \sum_{j=0}^r z^{j-m+kn} \alpha_{i+j} \label{eq:wimalphaiplusmVzform}
\end{equation}
\end{lem}

\begin{proof}
We will show that both sides of \eqref{eq:wimalphaiplusmVzform} are equal to $z^{-m}(x_i-z^{1+r+kn}x_{i+1+r})$.
Let us first consider the left-hand side. 
By definition we have $\alpha_{i+m}=x_{i+m}-zx_{i+m+1}$.
For some $0 \leq j<n-1$ let us apply the rightmost $j$ simple reflections in $w^{(i)}_m$ to $\alpha_{i+m}$:
\begin{align*}
w^{(i)}_m(\alpha_{i+m})& =s_i s_{i+1} \dotsm s_{i+m-j} \dotsm s_{i+m-2} s_{i+m-1}(x_{i+m} - zx_{i+m+1}) \\
& =s_i s_{i+1} \dotsm s_{i+m-2} (z^{-1} x_{i+m-1} - zx_{i+m+1}) \\
& =s_i s_{i+1} \dotsm s_{i+m-3} (z^{-2} x_{i+m-2} - zx^{i+m+1}) \\
& \mathrel{\makebox[\widthof{=}]{\vdots}} \\
& =s_i s_{i+1} \dotsm s_{i+m-(j+1)}(z^{-j} x_{i+m-j}-zx_{i+m+1}) \text{.}
\end{align*}
We may continue in this manner until we get to $s_{i+m-(n-1)}$ (the $(n-1)$th simple reflection in $w^{(i)}_m$ from the right):
\begin{multline*}
w^{(i)}_m(\alpha_{i+m})= \\
\begin{aligned}
& =s_i s_{i+1} \dotsm s_{i+m-(n+1)} s_{i+m-n} s_{i+m-(n-1)}(z^{-(n-2)} x_{i+m-(n-2)} - zx_{i+m+1}) \\
& =s_i s_{i+1} \dotsm s_{i+m-(n+1)} s_{i+m-n}(z^{-(n-1)} x_{i+m-(n-1)} - z^2 x_{i+m+2}) \\
& =s_i s_{i+1} \dotsm s_{i+m-(n+1)}(z^{-n} x_{i+m-n} - z^2 x_{i+m+2})
\end{aligned}
\end{multline*}
As in Example \ref{exam:Vqcoefsn=4} there is a ``leapfrog'' step for every $(n-1)$ simple reflections in $w^{(i)}_m$. 
In general there are $k$ of these leapfrog steps, so we have
\begin{align*}
w^{(i)}_m(\alpha_{i+m}) & = z^{-m} x_{i+m-m} - z^{1+k} x_{i+m+1+k} \\
& = z^{-m}(x_i-z^{1+k+(n-1)k+r} x_{i+(n-1)k+r+1+k}) \\
& = z^{-m}(x_i-z^{1+r+kn} x_{i+1+r})
\end{align*}
as required.

The right-hand side of \eqref{eq:wimalphaiplusmVzform} consists of two sums. 
We rewrite these sums in terms of the $\{x_i\}$ basis of $V_z$.
The first sum is 
\begin{align*}
\sum_{j=0}^{n-1} \frac{z^{-m}(1-z^{kn})}{1-z^n} z^j\alpha_{i+j}& =\sum_{j=0}^{n-1} \frac{z^{-m}(1-z^{kn})}{1-z^n} z^j(x_{i+j}-zx_{i+j+1}) \\
& =\frac{z^{-m}(1-z^{kn})}{1-z^n}\big((x_i-zx_{i+1}) \\
& \quad+z(x_{i+1}-zx^{i+2})+z^2(x_{i+2}-zx_{i+3}) \\
& \quad+\dotsb+z^{n-1} (x_{i+n-1}-zx_{i+n})\big) \\
& =\frac{z^{-m}(1-z^{kn})}{1-z^n}(1-z^n)x_i \\
& =z^{-m}(1-z^{kn})x_i \text{,}
\end{align*}
and the second sum is
\begin{align*}
\sum_{j=0}^r z^{j-m+kn} \alpha_{i+j}& =\sum_{j=0}^r z^{-m+kn}(z^j)(x_{i+j}-zx_{i+j+1}) \\
& =z^{-m+kn}\big((x_i-zx_{i+1}) \\
& \quad+z(x_{i+1}-zx^{i+2})+z^2(x_{i+2}-zx_{i+3}) \\
& \quad+\dotsb+z^r (x_{i+r}-zx_{i+r+1})\big) \\
& =z^{-m+kn}(x_i-z^{1+r}x_{i+1+r}) \text{.}
\end{align*}
Adding these together yields
\begin{equation*}
z^{-m}(1-z^{kn})x_i+z^{-m+kn}(x_i-z^{1+r}x_{i+1+r})=z^{-m}(x_i-z^{1+r+kn}x_{i+1+r})
\end{equation*}
as required.
\end{proof}

Now we can generalize the pattern displayed in Example \ref{exam:Vqcoefsn=4}.

\begin{lem} \label{lem:Vzleapfrogpatt}
Suppose $n \ge 3$. 
Fix integers $1 \le i \le n$ and $m \ge 0$, and let $k,r$ be integers such that $m=k(n-1)+r$ and $0 \leq r<n-1$ as above.
Then in the realization $V_q$, if $w^{(i)}_m(\alpha_{i+m})$ is written as a linear combination of simple roots, the coefficient of $\alpha_0$  is a power of $q$ times the quantum integer 
\begin{equation}
\left[k+\left\lfloor \frac{i+r}{n} \right\rfloor\right] \text{.}
\end{equation}
\end{lem}

\begin{proof}
Applying Proposition \ref{prop:VqVzequiv}, we identify $q=z^{-n/2}$, extend scalars to $\Bbbk[z^{\pm 1/2}]$ if necessary. 
By Lemma \ref{lem:Vzwimexpression}, if we write $w^{(m)}_i(\alpha_{i+m})$ in the realization $V_z$ as a linear combination of simple roots, then the coefficient of $\alpha_0=\alpha_n$ is either
\begin{equation}
\frac{z^{(n-i)-m}(1-z^{kn})}{1-z^n}=z^{(n-i)-m} \frac{1-q^{-2k}}{1-q^{-2}}=z^{(n-i)-m} q^{k-1}[k]
\end{equation}
or
\begin{align*}
\frac{z^{(n-i)-m}(1-z^{kn})}{1-z^n}+z^{(n-i)-m+kn}& =\frac{z^{(n-i)-m}(1-z^{kn})+z^{(n-i)-m+kn}(1-z^n)}{1-z^n} \\
& =z^{(n-i)-m}\frac{(1-z^{(k+1)n})}{1-z^n} \\
& =z^{(n-i)-m} \frac{1-q^{-2(k+1)}}{1-q^{-2}} \\
& =z^{(n-i)-m} q^k [k+1] \text{,}
\end{align*}
depending on whether $(n-i)>r$ or $(n-i)\leq r$ respectively. 
By Proposition \ref{prop:VqVzequiv} this coefficient agrees with the coefficient we are interested in, up to a power of $z^{1/2}$.
\end{proof}

\begin{proof}[Proof of Proposition \ref{prop:rlzcoefs}]
%
From the discussion above and Lemma \ref{lem:exhausts-hyperplanes} it is enough to consider the labels along the alcove sequences $w^{(i)}_m$ for each integer $1 \leq i \leq n$ with $m \leq (n-1)(l-1)$.
By Lemma \ref{lem:Vzleapfrogpatt} the label on the wall between $w^{(i)}_m$ and $w^{(i)}_{m+1}$ is (up to some power of $q$)
\begin{equation*}
\left[k+\left\lfloor \frac{i+r}{n} \right\rfloor\right] \text{,}
\end{equation*}
where $m=k(n-1)+r$ with $0 \leq r<n-1$. 
Clearly $0 \leq k \leq l-1$ so 
\begin{equation*}
0 \leq k+\left\lfloor \frac{i+r}{n} \right\rfloor \leq l-1+ \left\lfloor \frac{n+n-2}{n} \right\rfloor \leq l \text{.}
\end{equation*}
Thus the coefficient in question is a multiple of $[l]$ if and only if it is (up to a power of $q$) $0$ or $[l]$. 

In the first case, we have
\begin{equation*}
\left[k+\left\lfloor \frac{i+r}{n} \right\rfloor\right]=0
\end{equation*}
if and only if $k=0$ and $i+r<n$. 
This means that $m=r<n$, and in fact both $w^{(i)}_m$ and $w^{(i)}_{m+1}$ lie in $\Wfin$. 
This shows that the wall between $w^{(i)}_m$ and $w^{(i)}_{m+1}$ must lie on a reflection hyperplane for some reflection in $\Wfin$. 
The only such reflection hyperplanes which intersect the fundamental $l$-alcove arise from the finite simple reflections $s_1,s_2,\dotsc,s_{n-1}$.

In the second case, we have
\begin{equation*}
\left[k+\left\lfloor \frac{i+r}{n} \right\rfloor\right]=[l]
\end{equation*}
if and only if $k=l-1$ and $i+r \geq n$. 
However, $k=l-1$ implies $m=(n-1)(l-1)$ and thus that $r=0$, so we must actually have $i=n$. 
In this case, from the proof of Lemma \ref{lem:Vzwimexpression} we have
\begin{equation*}
w^{(n)}_{(n-1)(l-1)}(\alpha_{(n-1)(l-1)})=w^{(n)}(\alpha_{1-l})=z^{-(n-1)(l-1)}(x_n-z^{1+(l-1)n}x_{1})
\end{equation*}
in the realization $V_z$.
Applying Proposition \ref{prop:VqVzequiv} to the term in parentheses on the right-hand side, we find that in the realization $V_q$, $w^{(n)}_{(n-1)(l-1)}(\alpha_{(n-1)(l-1)})$ is a scalar multiple of 
\begin{equation*}
z^{-n}v_n-z^{(l-1)n}v_{1}=q^2 v_n - q^{-2(l-1)} v_1=q^{-(l-2)}(q^l v_n - q^{-l} v_1) = q^{-(l-2)}\alpha_{0,l} \text{.}
\end{equation*}
Since $V_q$ is a faithful representation, this implies that 
\begin{equation*}
w^{(n)}_{(n-1)(l-1)} s_{(n-1)(l-1)} (w^{(n)}_{(n-1)(l-1)})^{-1} = s_{0,l}.
\end{equation*}
Thus we verified the final statement of Proposition \ref{prop:rlzcoefs}, observing that the index $j$ from the proposition is nonzero when the coefficient of $\alpha_0$ is zero, and $j=0$ when this coefficient is $[l]$ up to a power of $q$.
%
%
%
%
%
%
\end{proof}

\subsection{Hyperplane exhaustion and root depth}

Now we are ready to prove Lemma \ref{lem:exhausts-hyperplanes}.
%
%
This lemma is about ordinary affine geometry, and in fact can be restated purely in terms of Coxeter groups. 
As such, we do not strictly need to use the machinery of the quantum realization to prove it (in whole or in part).
We have chosen to do so here solely for brevity.


The first part of Lemma \ref{lem:exhausts-hyperplanes} is that the walls along the alcove sequences $w^{(i)}_m$ for $1 \leq i \leq n$ collectively ``exhaust'' all the reflection hyperplanes in the affine setting:

\begin{clm}
For every reflection hyperplane $H$, there exist non-negative integers $i,m$ such that
the wall between adjacent alcoves $w^{(i)}_m$ and $w^{(i)}_{m+1}$ is contained in $H$.
\end{clm}

\begin{proof}
Recall that reflections in the Coxeter group $W$ are entirely determined by their corresponding roots in any faithful realization. 
In particular, the roots of the realization $V_z$ (for $z$ generic) are 
\begin{equation}
\alpha = z^a(z^{i+bn} x_i - z^j x_j)
\end{equation}
for $1 \leq i \neq j \leq n$ and $a,b \in \ZZ$ (by \cite[Proposition 2.25]{ejy-exoticnilcoxalg}). 
Recall that in the proof of Lemma \ref{lem:Vzwimexpression} we showed that
\begin{equation}
w^{(i)}_m(\alpha_{i+m}) = z^{-m}(x_i-z^{1+r+kn} x_{i+1+r})
\end{equation}
in the realization $V_z$. 
This shows that every root is a scalar multiple of $w^{(i)}_m(\alpha_{i+m})$ for \emph{some} $i$ and $m$, which is enough as $V_z$ is faithful for generic $z$. 
\end{proof}

Before we get to the second part of Lemma \ref{lem:exhausts-hyperplanes}, we need to calculate the lengths of some reflections. 

\begin{clm}
We have $\len(s_{0,l})=2(n-1)(l-1)+1$.
\end{clm}

\begin{proof}
Since $t_{\rm long} \in \Wfin$ it is clear that $s_0 t_{\rm long} > t_{\rm long}$ so 
\begin{equation}
\len(s_0 t_{\rm long}) = 1+(2n-3)=2n-2 \text{.} 
\end{equation}
Recall that in the affine setting, the Coxeter length of some $w \in W$ corresponds to the number of hyperplanes separating the fundamental alcove from the alcove labeled by $w$.
In this setting, $s_0$ and $t_{\rm long}$ correspond to reflections in \emph{parallel} hyperplanes, so their composition $s_0 t_{\rm long}$ is a translation. 
Thus it is straightforward to see that 
\begin{equation}
\len((s_0 t_{\rm long})^{l-1})=(l-1)\len(s_0 t_{\rm long})=2(l-1)(n-1)
\end{equation}
by considering translations of separating hyperplanes. 
Finally we note that 
\begin{equation*}
(s_0 t_{\rm long})^{l-1} s_0 > (s_0 t_{\rm long})^{l-1}
\end{equation*}
(e.g.~by considering the length of $(s_0 t_{\rm long})^{l}$) so 
\begin{equation}
\len(s_{0,l}) = \len((s_0 t_{\rm long})^{l-1} s_0) = 2(n-1)(l-1) + 1 \text{.} \label{eq:lens0l} \qedhere
\end{equation}
\end{proof}

For convenience write 
\begin{equation}
t^{(i)}_m = w^{(i)}_m s_{i+m} (w^{(i)}_m)^{-1}
\end{equation}
for the reflection in the hyperplane between the alcoves labeled by $w^{(i)}_m$ and $w^{(i)}_{m+1}$. 
Our next task is to determine $\len(t^{(i)}_m)$, for which we will need the notion of root \defnemph{depth}.
Depth was originally defined in \cite[Definition 1.5]{brink-howlett} for the dual geometric representation\footnote{This familiar realization has many names, including the ``dual geometric representation'' \cite[\S 3.1]{LW-antispher}, the ``(standard) geometric representation'' \cite[\S 4.2]{Bjorner-Brenti}, and the ``universal realization'' \cite[Definition 1.3]{matrixrecursion}.}, an ordinary $\RR$-realization of $W$ with linearly independent simple roots. 
In this realization every root is either positive or negative depending on the sign of the coefficients with respect to the simple roots.
We will not give formal definitions here, instead noting that we can inductively calculate depth using the following result (and the fact that simple roots have depth $1$).

\begin{lem}[{\cite[Lemma 4.6.2]{Bjorner-Brenti}}] \label{lem:depthcalc}
Let $s \in S$ and let $\beta \neq \alpha_s$ be a positive root in the dual geometric representation of $W$. 
The depth of $s(\beta)$ is 
\begin{equation*}
\dep(s(\beta))=
\begin{cases}
\dep(\beta)-1 & \text{if $\langle \alpha_s^\vee, \beta \rangle > 0$,} \\
\dep(\beta) & \text{if $\langle \alpha_s^\vee, \beta \rangle = 0$,} \\
\dep(\beta)+1 & \text{if $\langle \alpha_s^\vee, \beta \rangle < 0$.}
\end{cases}
\end{equation*}
\end{lem}

In particular, we note that the value of the linear form $\langle \alpha_s^\vee, \beta\rangle$ can be calculated directly from the ordinary affine Cartan matrix.

Depth is a useful invariant because of the following result.

\begin{lem}[{\cite[Corollary 2.19]{brink-thesis}}] \label{lem:depthlength}
Let $\beta$ be a positive root in the dual geometric representation of $W$. 
Then $\len(s_\beta)=2\dep(\beta)-1$, where $s_\beta \in W$ denotes the element of $W$ corresponding to reflection in $\beta$.
\end{lem}

\begin{clm}
Let $\beta=w^{(i)}_m(\alpha_{i+m})$ in the dual geometric representation of $W$. 
Then $\dep(\beta)=m+1$, and hence $\len(t^{(i)}_m)=\len(s_\beta)=2m+1$.
\end{clm}

\begin{proof}
We proceed by induction on $m$. 
Clearly when $m=0$, the root $\beta=\alpha_i$ is simple, so $\dep(\beta)=1$. 
Now let us assume that $\dep(w^{(i+1)}_{m-1}(\alpha_{i+m}))=m$ by induction. 
We compute the value of $\langle \alpha_{i}^\vee, w^{(i+1)}_{m-1}(\alpha_{i+m})$ using the ordinary analogue of Lemma \ref{lem:Vzwimexpression}, obtained by evaluating all Laurent polynomials in $z$ at $z=1$. 
Below we note that $k,r$ are integers such that $m-1 = k(n-1)+r$ and $0 \leq r < n-1$.
\begin{align*}
\langle \alpha_{i}^\vee, w^{(i+1)}_{m-1}(\alpha_{i+m}) \rangle & =\left\langle \alpha_{i}^\vee, \sum_{j=0}^{n-1} k \alpha_{i+1+j} + \sum_{j=0}^r \alpha_{i+1+j} \right\rangle \\
& =\sum_{j=0}^{n-1} \langle \alpha_{i}^\vee, k \alpha_{i+1+j} \rangle + \sum_{j=0}^r \langle \alpha_{i}^\vee, \alpha_{i+1+j} \rangle \\
& =(-k+2k-k)+
\begin{cases}
-1 & \text{if $0 \leq r<n-2$,} \\
-2 & \text{if $r=n-2$.}
\end{cases} \\
& \leq -1 \text{.}
\end{align*}
As the value of this form is negative, we conclude by Lemma \ref{lem:depthcalc} that $\dep(\beta)=\dep(s_i w^{(i+1)}_{m-1}(\alpha_{i+m}))=m+1$, and therefore $\len(s_\beta)=\len(t^{(i)}_m)=2m+1$ by Lemma \ref{lem:depthlength}. 
\end{proof}

Now we are ready to complete the proof of Lemma \ref{lem:exhausts-hyperplanes}:

\begin{clm}
For any non-negative integers $i,m$, if the hyperplane between $w^{(i)}_m$ and $w^{(i+1)}_m$ intersects the fundamental $l$-alcove, then $m \leq (n-1)(l-1)$.
\end{clm}

\begin{proof}
Suppose the hyperplane between $w^{(i)}_m$ and $w^{(i)}_{m+1}$ intersects the fundamental $l$-alcove. 
Intuitively we must have $\len(t^{(i)}_m) \leq \len(s_{0,l})$. 
From our previous calculations it follows that
\begin{equation}
2m+1=\len(t^{(i)}_m) \\
\leq \len(s_{0,l})=2(n-1)(l-1)
=\len((s_0 t_{\rm long})^{l-1} s_0) 
\label{eq:lenineq}
\end{equation}
or equivalently, $m \leq (n-1)(l-1)$.
\end{proof}



\subsection{Braids}
\label{sec:braids}

We recall a fact about the Frobenius embedding of $W_l$ inside $W$.

\begin{lem}[{cf.~\cite[Lemma 1.14]{matrixrecursion}}] \label{lem:conjbraids}
Suppose $n>2$.
For all distinct $i,j \in \Omega$, there exist distinct $i',j' \in \Omega$ and $w \in \Wlcosets$ such that $w s_{i'} w^{-1} = F(s_i)$, $w s_{j'} w^{-1} = F(s_j)$, and $m_{i',j'}=m_{i,j}$.
\end{lem}


In other words, the braid relations which define $W_l$ can be written as conjugates of some braid relation in $W$. If $1 \leq i,j \leq n-1$ then we can simply take $w=1$ in Lemma \ref{lem:conjbraids}, but the situation is interesting when $i=0$ or $j=0$, and up to symmetry the most interesting case is $i=0, j=1$.

It will be important later (when we define the Frobenius functor on braids) to know not only $w$ and $i',j'$, but also sequences of Coxeter relations which transform $w s_{i'} w^{-1}$ into $F(s_i)$ and $w s_{j'} w^{-1}$ into $F(s_j)$. More precisely, we are interested in counting certain kinds of braid relations used when rewriting expressions. 
The reason this is significant relates to the scalars $\lambda_{s,t}$ that appear in the unbalanced Hecke category when manipulating $6$-valent vertices, see e.g.~\eqref{eq:oddbraidscaling}. 

Suppose we are given a symmetric expression $\expr{x} = \expr{z} \expr{s} \expr{z}^{-1}$ for a reflection in $W$.
We call a braid relation which can be applied to $\expr{x}$ a \defnemph{central braid move} if it is a braid relation which involves the central simple reflection $s$ with $m_{st}>2$. 
Following \cite{elias-thickersoergelcalculus} we call a central braid move \defnemph{lexicographic} if the central generator $s=s_k$ changes to $t=s_{k-1}$; otherwise we call it \defnemph{antilexicographic}. 
For two symmetric expressions $\expr{x}$ and $\expr{y}$ we write $\expr{x} \xrightarrow{m} \expr{y}$ (resp.~$\expr{x} \xleftarrow{m} \expr{y}$) if there is a sequence of Coxeter relations transforming $\expr{x}$ into $\expr{y}$ involving exactly $m$ central braid moves, all of which are (anti)lexicographic.
Similarly, we write $\expr{x} \xleftrightarrow{{\rm fin}} \expr{y}$ if there is a sequence of Coxeter relations transforming $\expr{x}$ into $\expr{y}$, whose central braid moves are all finite braids (i.e.~braid relations of the form $s_k s_{k+1} s_k=s_{k+1} s_k s_{k+1}$ for $1 \leq k<n-1$).

Consider the most interesting case is when $i=0$ and $j=1$. 
For this case we fix a choice $w=w^{(0)}_{(n-1)(l-1)}$, $i'=(n-1)(l-1)$ and $j'=(n-1)(l-1)+1$.  
We have already seen that
\begin{equation}
ws_{i'} w^{-1} = w^{(0)}_{(n-1)(l-1)} s_{(n-1)(l-1)} (w^{(0)}_{(n-1)(l-1)})^{-1} = s_{0,l} \text{.}
\end{equation}
In this section we will make this equality more explicit, along with $w s_{j'} w^{-1}=s_{j'}$. 
Entirely analogously we can explicitly show that $\tau(w) s_{-i'} \tau(w)^{-1}=s_{0,l}$ and $\tau(w)s_{-j'}\tau(w)^{-1}=s_{n-1}$ (recall that $\tau : W \rightarrow W$ denotes the automorphism which maps $\tau(s_k)=s_{-k}$ for all $k \in \Omega$).


\begin{lem} \label{lem:centralbraidsfin}
We have
\begin{align*}
\expr{w} \expr{s_j'} \expr{w}^{-1} = \expr{w^{(0)}_{(n-1)(l-1)}} \expr{s_{(n-1)(l-1)+1}} (\expr{w^{(0)}_{(n-1)(l-1)}})^{-1} & \xleftarrow{(l-1)} \expr{s_1} \text{,} \\
\tau(\expr{w}) s_{-j'} \tau(\expr{w})^{-1} = \tau(\expr{w^{(0)}_{(n-1)(l-1)}}) \expr{s_{-(n-1)(l-1)-1}} \tau(\expr{w^{(0)}_{(n-1)(l-1)}})^{-1} & \xrightarrow{(l-1)} \expr{s_{n-1}} \text{.}
\end{align*}
\end{lem}

\begin{proof}
We prove the first statement, as the second is entirely analogous.
Starting with $ws_{j'} w^{-1}$, we obtain
\begin{multline*}
w^{(0)}_{(n-1)(l-1)} s_{(n-1)(l-1)+1} (w^{(0)}_{(n-1)(l-1)})^{-1} \\
= w^{(0)}_{n-1} w^{(-1)}_{n-1} \dotsm w^{(-(l-2))}_{n-1} s_{(n-1)(l-1)+1} (w^{(0)}_{n-1} w^{(-1)}_{n-1} \dotsm w^{(-(l-2))}_{n-1})^{-1} \text{.}
\end{multline*}
Now consider the innermost term:
\begin{multline*}
w^{(-(l-2))}_{n-1} s_{(n-1)(l-1)+1} (w^{(-(l-2))}_{n-1})^{-1} \\
\begin{aligned}
& =w^{(-(l-2))}_{n-1} s_{2-l} (w^{(-(l-2))}_{n-1})^{-1} \\
& =s_{2-l} s_{3-l} \dotsm s_{n-1-l} s_{n-l} s_{2-l} s_{n-l} s_{n-1-l} \dotsm s_{3-l} s_{2-l} \\
& = s_{2-l} s_{3-l} s_{2-l} s_{3-l} s_{2-l} \\
& = s_{3-l} \text{.}
\end{aligned}
\end{multline*}
This reduction involves a single antilexicographic central braid move, so iterating in this way across all the terms involves a total of $(l-2)$ antilexicographic central braid moves.
\end{proof}

Next we count the number of central braid moves between $s_{0,l}$ and $ws_{i'} w^{-1}$.

\begin{prop} \label{prop:centralbraidsaff}
We have
\begin{align}
\expr{s_{0,l}} & \xleftarrow{(n-2)\lfloor (l-1)/2\rfloor} \expr{w} \expr{s_{i'}} \expr{w}^{-1} = \expr{w^{(0)}_{(n-1)(l-1)}} \expr{s_{(n-1)(l-1)}} (\expr{w^{(0)}_{(n-1)(l-1)}})^{-1} \text{,} \label{eq:centralbraidsaff1} \\
\expr{s_{0,l}} & \xrightarrow{(n-2)\lfloor l/2\rfloor} \tau(\expr{w}) \expr{s_{-i'}} \tau(\expr{w})^{-1} = \tau(\expr{w^{(0)}_{(n-1)(l-1)}}) \expr{s_{-(n-1)(l-1)}} \tau(\expr{w^{(0)}_{(n-1)(l-1)}})^{-1} \text{.} \label{eq:centralbraidsaff2}
\end{align}
\end{prop}

Before we prove this, we will need to prove some auxiliary lemmas.

\begin{lem} \label{lem:1step}
For any $k \in \Omega$ and non-negative integer $m$ we have
\begin{equation*}
s_{k+1} w^{(k)}_{m(n-1)} s_{k+m(n-1)} (w^{(k)}_{m(n-1)})^{-1} s_{k+1} \xleftarrow{1} w^{(k)}_{m(n-1)+1} s_{k+1+m(n-1)} (w^{(k)}_{m(n-1)+1})^{-1} \text{.} \label{eq:conjwreflbys}
\end{equation*}
\end{lem}

\begin{proof}
We induct on $m$. 
When $m=0$, we have 
\begin{equation*}
s_{k+1} w^{(k)}_{0} s_{k+0} (w^{(k)}_{0})^{-1} s_{k+1} = s_{k+1} s_k s_{k+1} = s_k s_{k+1} s_k = w^{(k)}_{0} s_{k+0+1} (w^{(k)}_{0})^{-1} \text{.}
\end{equation*}
For $m>0$ we have
\begin{multline*}
s_{k+1} w^{(k)}_{m(n-1)} s_{k+m(n-1)} (w^{(k)}_{m(n-1)})^{-1} s_{k+1} \\
\begin{aligned}
& \begin{multlined}
 =s_{k+1} s_{k} s_{k+1} s_{k+2} \dotsm s_{k+n-2} w^{(k-1)}_{(m-1)(n-1)} s_{k+m(n-1)} \\ 
\cdot (w^{(k-1)}_{(m-1)(n-1)})^{-1} s_{k+n-2} \dotsm s_{k+2} s_{k+1} s_k s_{k+1}
\end{multlined} \\
& \begin{multlined}
=(s_{k} s_{k+1} s_{k}) s_{k+2} \dotsm s_{k+n-2} w^{(k-1)}_{(m-1)(n-1)} s_{k+m(n-1)} \\
\cdot (w^{(k-1)}_{(m-1)(n-1)})^{-1} s_{k+n-2} \dotsm s_{k+2} (s_{k} s_{k+1} s_{k})
\end{multlined} \\
& =w^{(k)}_{n-1} s_k w^{(k-1)}_{(m-1)(n-1)} s_{k+m(n-1)} (w^{(k-1)}_{(m-1)(n-1)})^{-1} s_k (w^{(k)}_{n-1})^{-1}
\end{aligned}
\end{multline*}
Applying the induction hypothesis, we get
\begin{multline*}
w^{(k)}_{n-1} s_k w^{(k-1)}_{(m-1)(n-1)} s_{k+m(n-1)} (w^{(k-1)}_{(m-1)(n-1)})^{-1} s_k (w^{(k)}_{n-1})^{-1} \\
\begin{aligned}
& =w^{(k)}_{n-1} w^{(k-1)}_{(m-1)(n-1)+1} s_{k+1+m(n-1)} (w^{(k-1)}_{(m-1)(n-1)+1})^{-1} (w^{(k)}_{n-1})^{-1} \\
& =w^{(k)}_{m(n-1)+1} s_{k+1+m(n-1)} (w^{(k)}_{m(n-1)+1})^{-1}
\end{aligned}
\end{multline*}
as required.
\end{proof}

Iterating this several times, we obtain the following.

\begin{lem} \label{lem:nminus2step}
For any $k \in \Omega$ and non-negative integer $m$ we have
\begin{multline*}
(\expr{s_{n-2} s_{n-3} \dotsm s_3 s_2 s_1}) \expr{w^{(0)}_{m(n-1)}} \expr{s_{m(n-1)}} (\expr{w^{(0)}_{m(n-1)}})^{-1} (\expr{s_1 s_2 s_3 \dotsm s_{n-3} s_{n-2}}) \\
\xleftarrow{(n-2)} \expr{w^{(0)}_{(n-2)+m(n-1)}} \expr{s_{(n-2)+m(n-1)}} (\expr{w^{(0)}_{(n-2)+m(n-1)}})^{-1} \text{.}
\end{multline*}
\end{lem}

\begin{proof}
We apply Lemma \ref{lem:1step} $(n-2)$ times:
\begin{multline*}
(s_{n-2} s_{n-3} \dotsm s_3 s_2 s_1) w^{(0)}_{m(n-1)} s_{m(n-1)} (w^{(0)}_{m(n-1)})^{-1} (s_1 s_2 s_3 \dotsm s_{n-3} s_{n-2}) \\
\begin{aligned}
& =(s_{n-2} s_{n-3} \dotsm s_3 s_2) w^{(0)}_{1+m(n-1)} s_{1+m(n-1)} (w^{(0)}_{1+m(n-1)})^{-1} (s_2 s_3 \dotsm s_{n-3} s_{n-2}) \\
& =(s_{n-2} s_{n-3} \dotsm s_3 s_2) s_0 w^{(1)}_{m(n-1)} s_{1+m(n-1)} (w^{(1)}_{m(n-1)})^{-1} s_0 (s_2 s_3 \dotsm s_{n-3} s_{n-2}) \\
& =(s_{n-2} s_{n-3} \dotsm s_3) s_0 w^{(1)}_{1+m(n-1)} s_{2+m(n-1)} (w^{(1)}_{1+m(n-1)})^{-1} s_0 (s_3 \dotsm s_{n-3} s_{n-2}) \\
& =(s_{n-2} s_{n-3} \dotsm s_3) s_0 s_1 w^{(2)}_{m(n-1)} s_{2+m(n-1)} (w^{(2)}_{m(n-1)})^{-1} s_1 s_0 (s_3 \dotsm s_{n-3} s_{n-2}) \\
& \mathrel{\makebox[\widthof{=}]{\vdots}} \\
& =s_0 s_1 s_2 \dotsm s_{n-3} w^{(n-2)}_{m(n-1)} s_{(n-2)+m(n-1)} (w^{(n-2)}_{m(n-1)})^{-1} s_{n-3} \dotsm s_2 s_1 s_0 \\
& =w^{(0)}_{(n-2)+m(n-1)} s_{(n-2)+m(n-1)} (w^{(0)}_{(n-2)+m(n-1)})^{-1} \qedhere
\end{aligned}
\end{multline*}
\end{proof}

\begin{proof}[Proof of Proposition \ref{prop:centralbraidsaff}]
We will transform $s_{0,l}$ into $w s_{i'} w^{-1}$ in a sequence of steps.
Lemma \ref{lem:nminus2step} implies that for any non-negative integer $k$ we have
\begin{multline} \label{eq:conjbys0tlong}
\expr{s_0 t_{\rm long}} \expr{w^{(0)}_{k(n-1)}} \expr{s_{k(n-1)}} (\expr{w^{(0)}_{k(n-1)}})^{-1} \expr{t_{\rm long} s_0} \\
\xleftarrow{(n-2)} \expr{w^{(0)}_{(k+2)(n-1)}} \expr{s_{(k+2)(n-1)}} (\expr{w^{(0)}_{(k+2)(n-1)}})^{-1}
\end{multline}
since
\begin{multline*} 
s_0 t_{\rm long} w^{(0)}_{k(n-1)} s_{k(n-1)} (w^{(0)}_{k(n-1)})^{-1} t_{\rm long} s_0 \\
\begin{aligned}
& =s_0 s_1 \dotsm s_{n-1} w^{(0)}_{(n-2)+k(n-1)} s_{(n-2)+k(n-1)} (w^{(0)}_{(n-2)+k(n-1)})^{-1} s_{n-1} s_{n-2} \dotsm s_0 \\
& =w^{(0)}_{(k+2)(n-1)} s_{(k+2)(n-1)} (w^{(0)}_{(k+2)(n-1)})^{-1} \text{.}
\end{aligned}
\end{multline*}

To prove \eqref{eq:centralbraidsaff1} we just apply \eqref{eq:conjbys0tlong} several times.
When $l$ is odd, we have
\begin{align*}
s_{0,l}& = (s_0 t_{\rm long})^{(l-1)/2} s_0 (t_{\rm long} s_0)^{(l-1)/2} \\
& =(s_0 t_{\rm long})^{(l-3)/2} w^{(0)}_{2(n-1)} s_{2(n-1)} (w^{(0)}_{2(n-1)})^{-1} (t_{\rm long} s_0)^{(l-3)/2} \\
& =(s_0 t_{\rm long})^{(l-5)/2} w^{(0)}_{4(n-1)} s_{4(n-1)} (w^{(0)}_{4(n-1)})^{-1} (t_{\rm long} s_0)^{(l-5)/2} \\
& \mathrel{\makebox[\widthof{=}]{\vdots}} \\
& =w^{(0)}_{(l-1)(n-1)} s_{(l-1)(n-1)} (w^{(0)}_{(l-1)(n-1)})^{-1} \text{.}
\end{align*}
There are $(l-1)/2$ applications of \eqref{eq:conjbys0tlong}, which each use $(n-2)$ antilexicographic central braid moves, for a total of $(n-2)(l-1)/2$ antilexicographic central braid moves. 

When $l$ is even, the calculation is very similar:
\begin{align*}
s_{0,l}& = (s_0 t_{\rm long})^{(l-2)/2} s_0 t_{\rm long} s_0 (t_{\rm long} s_0)^{(l-2)/2} \\
& =(s_0 t_{\rm long})^{(l-2)/2} w^{(0)}_{n-1} s_{n-1} w^{(0)}_{n-1} (t_{\rm long} s_0)^{(l-2)/2} \\
& =(s_0 t_{\rm long})^{(l-4)/2} w^{(0)}_{3(n-1)} s_{3(n-1)} (w^{(0)}_{3(n-1)})^{-1} (t_{\rm long} s_0)^{(l-4)/2} \\
& =(s_0 t_{\rm long})^{(l-6)/2} w^{(0)}_{5(n-1)} s_{5(n-1)} (w^{(0)}_{5(n-1)})^{-1} (t_{\rm long} s_0)^{(l-6)/2} \\
& \mathrel{\makebox[\widthof{=}]{\vdots}} \\
& =w^{(0)}_{(l-1)(n-1)} s_{(l-1)(n-1)} (w^{(0)}_{(l-1)(n-1)})^{-1} \text{.}
\end{align*}
This time we have applied \eqref{eq:conjbys0tlong} $(l-2)/2$ times, for a total of $(n-2)(l-2)/2=(n-2)\lfloor (l-1)/2 \rfloor$ antilexicographic central braid moves. 

Now we prove \eqref{eq:centralbraidsaff2}. 
If $l$ is odd we have
\begin{align*}
\expr{s_{0,l}}& =(\expr{s_0 t_{\rm long}})^{(l-1)/2} \expr{s_0} (\expr{t_{\rm long} s_0})^{(l-1)/2} \\
& \xrightarrow{0} \tau(\expr{s_0 t_{\rm long}})^{(l-1)/2} \expr{s_0} \tau(\expr{t_{\rm long} s_0})^{(l-1)/2} \\
& \xrightarrow{(n-2)\lfloor (l-1)/2 \rfloor} \tau(\expr{w^{(0)}_{(n-1)(l-1)}}) \expr{s_{-(n-1)(l-1)}} \tau(\expr{w^{(0)}_{(n-1)(l-1)}})^{-1} \text{.}
\end{align*}
On the other hand, if $l$ is even we have
\begin{align*}
\expr{s_{0,l}} & =(\expr{s_0 t_{\rm long}})^{(l-2)/2} \expr{s_0 t_{\rm long} s_0} (\expr{t_{\rm long} s_0})^{(l-2)/2} \\
& \xrightarrow{(n-2)} (\expr{s_0 t_{\rm long}})^{(l-2)/2} \tau(\expr{s_0}) \tau(\expr{t_{\rm long}}) \tau(\expr{s_0}) (\expr{t_{\rm long} s_0})^{(l-2)/2} \\
& \xrightarrow{0} \tau(\expr{s_0 t_{\rm long}})^{(l-2)/2} \tau(\expr{s_0}) \tau(\expr{t_{\rm long}}) \tau(\expr{s_0}) \tau(\expr{t_{\rm long} s_0})^{(l-2)/2} \\
& \xrightarrow{(n-2)\lfloor (l-1)/2 \rfloor} \tau(\expr{w^{(0)}_{(n-1)(l-1)}}) \expr{s_{-(n-1)(l-1)}} \tau(\expr{w^{(0)}_{(n-1)(l-1)}})^{-1} \text{,}
\end{align*}
since $t_{\rm long} \xrightarrow{(n-2)} \tau(t_{\rm long})$ (this is simply a ``rotated'' version of Lemma \ref{lem:nminus2step} for $k=0$).
\end{proof}

%

Now we focus on the case where $i=0$ and $2 \leq j \leq n-2$ in Lemma \ref{lem:conjbraids}. 
As expected this is much simpler to describe. 

\begin{lem} \label{lem:centralbraidstherest}
Let $2 \leq j \leq n-2$ be an integer. 
If $l$ is odd then
\begin{equation*}
(\expr{s_0 t_{\rm long}})^{(l-1)/2} \expr{s_j} (\expr{t_{\rm long} s_0})^{(l-1)/2} \xleftrightarrow{{\rm fin}} \expr{s_j} \text{.}
\end{equation*}
Otherwise, if $l$ is even then
\begin{equation*}
(\expr{s_0 t_{\rm long}})^{(l-2)/2} (\expr{s_0 s_1 \dotsm s_{n-3} s_{n-2}}) \expr{s_{j-1}} (\expr{s_{n-2} s_{n-3} \dotsm s_1 s_0}) (\expr{t_{\rm long} s_0})^{(l-2)/2} \xleftrightarrow{{\rm fin}} \expr{s_j} \text{.}
\end{equation*}
\end{lem}

\begin{proof}
Within $\Wfin$ we have
\begin{multline*}
(s_1 s_2 \dotsm s_{n-3} s_{n-2}) s_{j-1} (s_{n-2} s_{n-3} \dotsm s_2 s_1) \\
\begin{aligned}
& =(s_1 s_2 \dotsm s_{j-2} s_{j-1} s_j) s_{j-1} (s_j s_{j-1} s_{k-2} \dotsm s_2 s_1) \\
& =(s_1 s_2 \dotsm s_{j-2}) s_j (s_{j-2} \dotsm s_2 s_1) \\
& =s_j \text{.}
\end{aligned}
\end{multline*}
A similar calculation (or reasoning about roots) shows that $t_{\rm long} s_j t_{\rm long}=s_j$.
The only other Coxeter relation we need to establish equality between the left- and right-hand sides is $s_0 s_j s_0 = s_j$, which is not a central braid move, so we are done.
\end{proof}

\section{Categorifications}

In this section we prove the main results of \cite{matrixrecursion} in the exotic setting at a root of unity. 
We fix $\Bbbk$ to be a field of characteristic $0$ and set $\Bbbk'=\Bbbk(\zeta)$, where $\zeta^2$ is a primitive $l$th root of unity. 
(In particular, if $l$ is odd then $\zeta$ can be a primitive $l$th or $(2l)$th root of unity.)
Let $V=V_{\zeta}= \Bbbk' \otimes V_q$, where the $\mathcal{A}_q$-algebra structure on $\Bbbk'$ is given by $q=\zeta$. 
We write $\mathcal{H}_{\rm BS}$ and $\mathcal{H}$ for the Bott--Samelson and Hecke categories associated to $V$. 
Similarly we write $V^F=\Bbbk' \otimes V_q^F$ for the $F$-twist of $V$, and $\mathcal{H}_{\rm BS}^F$ and $\mathcal{H}^F$ for the corresponding categories associated to $V^F$. 
As in \cite{matrixrecursion} we will write a superscript $F$ to denote any Hecke category construction which is applied using the realization $V^F$, such as $B^F_{\underline{s}}$ for a Bott--Samelson bimodule in $\mathcal{H}_{\rm BS}^F$.


\subsection{The Frobenius functor}

We extend the construction of the Frobenius functor $F$ from \cite[\S 4]{matrixrecursion} to our exotic setting.
This involves working in an extension $\hat{R}$ of $R$ and defining $F$ on the monoidal generators of $\mathcal{H}_{\rm BS}^F$. 
We recall the definition of $\hat{R}$ below.

%

\begin{defn}[{cf.~\cite[Definition~4.1]{matrixrecursion}}] \label{defn:Rhat}
The ring $\hat{R}$ is the following iterated extension of $R$. 
First let $R'=R[\alpha_i/\alpha_j : 1 \leq i,j \leq n-1]$. 
This is a subring of the homogeneous fraction field $Q$ of $R$, generated by $R$ and the fractions 
\begin{equation*}
\{\alpha_i/\alpha_j : 1 \leq i,j \leq n-1\} \subset Q \text{.}
\end{equation*}
In $R'$, for any integer $1 \leq i \leq n-1$ the ideal $\mathfrak{p}'=R'\alpha_i$ is prime and does not depend on $i$, so we may consider the localization $R'_{\mathfrak{p}'}$ of $R'$ at $\mathfrak{p}'$. 
Finally let $\hat{R}$ be the completion of $R'_{\mathfrak{p}'}$ with respect to $\mathfrak{p}'_{\mathfrak{p}'}$: 
\begin{equation*}
R \subset R'=R[\alpha_i/\alpha_j : 1 \leq i,j \leq n-1] \subset R'_{\mathfrak{p}'} \subset \hat{R} \text{.}
\end{equation*}
\end{defn}

The target of our functor will be in $\Kar(\hat{R} \otimes \mathcal{H}_{\rm BS})$, the Karoubi envelope of the scalar extension of $\mathcal{H}_{\rm BS}$. 
As in \cite{matrixrecursion} we will use the ``dual-valued mixed diagram'' calculus to the describe the image of each of the generators. 
The conventions for dual-valued diagrams can be found in \cite[\S 3.4]{matrixrecursion}. 
Although we have not introduced mixed diagrams in this paper, the rules for working with mixed diagrams over unbalanced realizations can be inferred from the theory of localization for unbalanced Hecke categories in \cite[\S 7.3]{ew-loccalc}. 

Now we are ready to define the image of our functor $F$ on the monoidal generators of $\mathcal{H}^F_{\rm BS}$, as in \cite[\S\S 4.2--4.3]{matrixrecursion}.

\begin{defn}[{cf.~\cite[Definition~4.7]{matrixrecursion}}]
For each $i \in \Omega$ we write $B^{(F)}_{\expr{s_i}}$ to mean the following object in $\Kar(\hat{R} \otimes \mathcal{H}_{\rm BS})$.
\begin{itemize}
\item If $1 \leq i \leq n-1$ then we set $B^{(F)}_{\expr{s_i}} = B_{\expr{s_i}}$.

\item If $i=0$ and $l$ is odd then we set
\begin{equation*}
B^{(F)}_{\expr{s_0}} = (\hat{R}_{\expr{s_0 t_{\rm long}}})^{\otimes (l-1)/2} \otimes B_{\expr{s_0}} \otimes (\hat{R}_{\expr{t_{\rm long} s_0}})^{\otimes (l-1)/2} \text{.}
\end{equation*}

\item If $i=0$ and $l$ is even then we set
\begin{equation*}
B^{(F)}_{\expr{s_0}} = (\hat{R}_{\expr{s_0 t_{\rm long}}})^{\otimes (l-2)/2} \otimes \hat{R}_{\expr{s_0 s_1 s_2 \dotsm s_{n-2}}} \otimes B_{\expr{s_{n-1}}} \otimes \hat{R}_{\expr{s_{n-2} s_{n-3} \dotsm s_1 s_0}} \otimes (\hat{R}_{\expr{t_{\rm long} s_0}})^{\otimes (l-2)/2} \text{.}
\end{equation*}
\end{itemize}
For $\expr{x}=\expr{s_{i_1} s_{i_2} \dotsm s_{i_m}}$ we also write $B^{(F)}_{\expr{x}}=B^{(F)}_{s_1} \otimes B^{(F)}_{s_2} \otimes \dotsm B^{(F)}_{s_m}$.
\end{defn}

The case where $l$ is even did not appear in \cite{matrixrecursion}. 
Including this case will introduce additional minor technicalities. 
For example, it will be useful to have the following notation for the (dual-valued) scalars
\begin{align}
\triangledown& =\binom{1}{(-1)^{(l-1)(n-1)}}\text{,} & \triangleup& =\binom{(-1)^{(l-1)(n-1)}}{1} \text{,} & \lozenge& =(-1)^{(l-1)(n-1)} \text{,}
\end{align}
which are all equal to $1$ in the case where $l$ is odd.


\begin{defn}[{cf.~\cite[Definition~4.8]{matrixrecursion}}] 
For each $i \in \Omega$, we write 
\begin{align*}
{\rm dot}^{(F)}_{s_i} & : B^{(F)}_{\expr{s_i}}  \longrightarrow B^{(F)}_{\emptexpr} \text{,} \\
{\rm fork}^{(F)}_{s_i} & : B^{(F)}_{\expr{s_i s_i}}  \longrightarrow B^{(F)}_{\expr{s_i}}
\end{align*}
for the following dual-valued morphisms defined in $\Kar(\hat{R} \otimes \mathcal{H}_{\rm BS})$.
%
If $1 \leq i \leq n-1$ then ${\rm dot}^{(F)}_{s_i}={\rm dot}_{s_i}$ and ${\rm fork}^{(F)}_{s_i}={\rm fork}_{s_i}$.
Otherwise if $s=s_0$ we set
\begin{align*}
{\rm dot}^{(F)}_{s_0}& =\triangledown \epsilon \circ (\ident \otimes {\rm dot} \otimes \ident) \text{,} \\
{\rm fork}^{(F)}_{s_0}& =\triangleup (\ident \otimes {\rm fork} \otimes \ident) \circ (\ident \otimes \epsilon \otimes \ident) \text{,}
\end{align*}
where $\epsilon$ is defined in \cite[Definition~3.17]{matrixrecursion}, and the subscripts on all the morphisms on the right-hand side are uniquely determined by the domain and codomain of the left-hand side.
\end{defn}

Crucially, we are using Proposition \ref{prop:rlzcoefs} to ensure that the objects and maps defined above really do lie in $\Kar(\hat{R} \otimes \mathcal{H}_{\rm BS})$ (cf.~\cite[Remark~4.10]{matrixrecursion}).


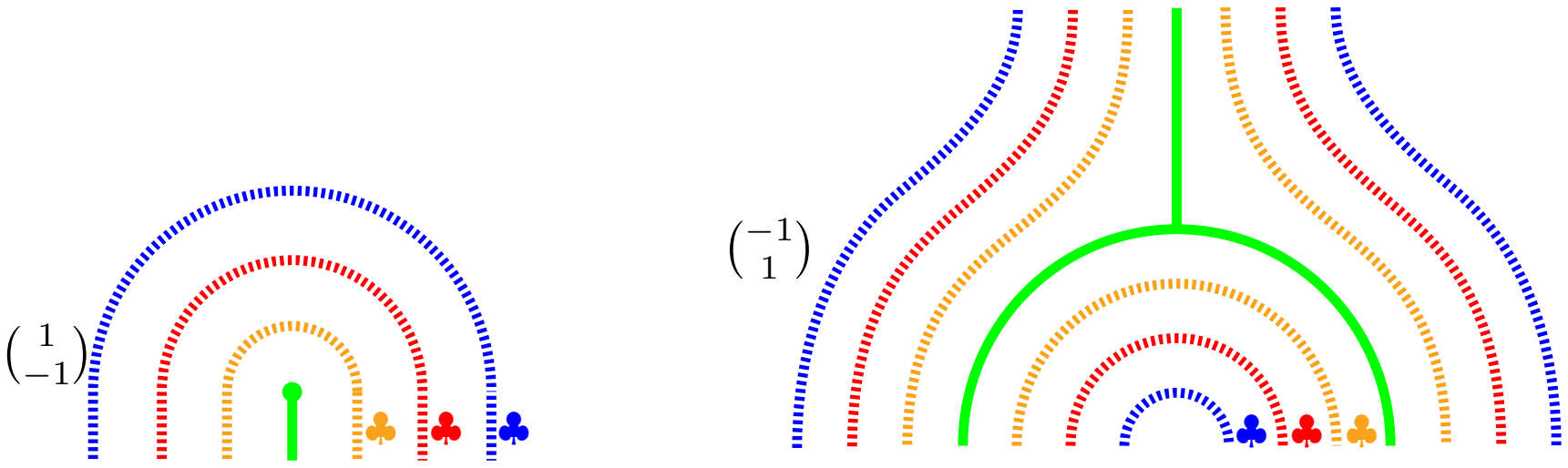
\begin{figure}
    \centering 
    \begin{subfigure}{0.35\textwidth}
        \centering
        \begin{tikzpicture}[scale=0.5]
        \node[anchor=south west,inner sep=0] at (0,0) {$\ig{0.85}{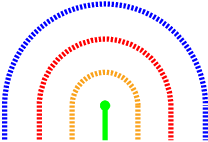}$};
         \node[font=\footnotesize] at (123pt,15pt){$\epsscal{YellowOrange}$};
         \node[font=\footnotesize] at (150pt,15pt){$\epsscal{red}$};
         \node[font=\footnotesize] at (178pt,15pt){$\epsscal{blue}$};
         \node at (-15pt,45pt) {$\binom{1}{-1}$};
        \end{tikzpicture}
        \caption{${\rm dot}^{(F)}_{s_0}$}
    \end{subfigure}
    ~
    \begin{subfigure}{0.63\textwidth}
        \centering
        \begin{tikzpicture}[scale=0.6]
        \node[anchor=south west,inner sep=0] at (0,0) {$\ig{0.85}{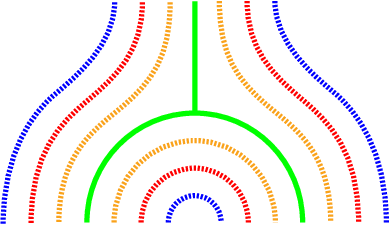}$};
         \node[font=\footnotesize] at (159pt,7pt){$\epsscal{blue}$};
         \node[font=\footnotesize] at (178pt,7pt){$\epsscal{red}$};
         \node[font=\footnotesize] at (197pt,7pt){$\epsscal{YellowOrange}$};
         \node at (-7pt,70pt) {$\binom{-1}{1}$};
        \end{tikzpicture}
        \caption{${\rm fork}^{(F)}_{s_0}$}
    \end{subfigure}
    \caption{Examples of ${\rm dot}^{(F)}_{s}$ and ${\rm fork}^{(F)}_{s}$ ($n=4$, $l=2$).}
    \label{fig:affpdotfork}
\end{figure}

\begin{rem}
We note that the morphism
\begin{equation}
{\rm cap}^{(F)}_{s_0}:= {\rm dot}^{(F)}_{s_0} \circ {\rm fork}^{(F)}_{s_0} = \lozenge \epsilon \circ (\ident \otimes {\rm cap} \otimes \ident) \circ (\ident \otimes \epsilon \otimes \ident)
\end{equation}
and its dual ${\rm cup}^{(F)}_{s_0}$ both have an extra sign $\lozenge$ compared to the case where $l$ is odd.
This will be important when verifying that the images of our generators are indeed cyclic.
\end{rem}

The definition of ${\rm braid}^{(F)}_{s,t}$ is much more complicated. 
For brevity we describe only how to modify the construction from \cite[\S 4.3]{matrixrecursion} to work in our setting.

\begin{defn}
Suppose $n>2$.
For each pair $(i,j) \in \Omega \times \Omega$ with $i \neq j$, we write 
\begin{equation*}
{\rm braid}^{(F)}_{s_i,s_j} : B^{(F)}_{\expr{s_i s_j}} \longrightarrow B^{(F)}_{\expr{s_j s_i}}
\end{equation*}
if $m_{i,j}=2$, and
\begin{align*}
{\rm braid}^{(F)}_{\braiddot{s_i},s_j} : B^{(F)}_{\expr{s_i s_j s_i}} & \longrightarrow B^{(F)}_{\expr{s_j s_i s_j}}\text{,} & 
{\rm braid}^{(F)}_{s_i,\braiddot{s_j}} : B^{(F)}_{\expr{s_i s_j s_i}} & \longrightarrow B^{(F)}_{\expr{s_j s_i s_j}}
\end{align*}
if $m_{i,j}=3$, for the dual-valued morphism(s) in $\Kar(\hat{R} \otimes \mathcal{H}_{\rm BS})$ defined as follows. 

First, if $1 \leq i,j \leq n-1$ then we define 
\begin{gather*}
{\rm braid}^{(F)}_{s_i,s_j}={\rm braid}_{s_i,s_j} \qquad \text{if $m_{i,j}=2$,} \\
{\rm braid}^{(F)}_{s_i,s_j}={\rm braid}^{(F)}_{\braiddot{s_i},s_j}={\rm braid}^{(F)}_{s_i,\braiddot{s_j}}={\rm braid}_{s_i,s_j} \qquad \text{if $m_{i,j}=3$.}
\end{gather*}

Otherwise, recall that the corresponding construction from \cite[\S 4.3]{matrixrecursion} relies on the data of 
\begin{itemize}
\item a reduced expression $\expr{w}$ and $i',j' \in \Omega$ for which $ws_{i'}w^{-1}=F(s_i)$, $ws_{j'} w^{-1}=F(s_j)$, and $m_{i',j'}=m_{i,j}$;

\item diagrams $\rho^{\expr{w},s_{i'}}_{s_i}$ and $\rho^{\expr{w},s_{j'}}_{s_j}$;

\item signs $\delta^{\expr{w},s_{i'}}_{s_i}$ and $\delta^{\expr{w},s_{j'}}_{s_j}$.
\end{itemize}
Without loss of generality suppose that $i=0$. 
(When $j=0$ we will set ${\rm braid}^{(F)}_{s_i,s_0} = \overline{{\rm braid}^{(F)}_{s_0,s_i}}$.)
We use the results from \S \ref{sec:braids} to obtain the data above in this case.
\begin{itemize}
\item If $i=0$ and $j=1$, then we set $\expr{w}=\expr{w^{(0)}_{(l-1)(n-1)}}$, $i'=(l-1)(n-1)$ and $j'=(l-1)(n-1)+1$.

\item If $i=0$ and $j=n-1$ then we set $\expr{w}=\tau(\expr{w^{(0)}_{(l-1)(n-1)}})$, $i'=-(l-1)(n-1)$ and $j'=-(l-1)(n-1)-1$. 

\item If $i=0$ and $1 < j < n-1$, then we set 
\begin{equation*}
\expr{w}=\begin{cases}
(\expr{s_0 t_{\rm long}})^{(l-1)/2} & \text{if $l$ is odd,} \\
(\expr{s_0 t_{\rm long}})^{(l-2)/2} \expr{s_0 s_1 s_2 \dotsm s_{n-2}} & \text{if $l$ is even,}
\end{cases}
\end{equation*}
as well as $i'=0$ and 
\begin{equation*}
j'=\begin{cases}
j & \text{if $l$ is odd,} \\
j-1 & \text{if $l$ is even.}
\end{cases}
\end{equation*}
\end{itemize}
In all of the cases above we define $\rho^{\expr{w},s_{i'}}_{s_0}$ and $\rho^{\expr{w},s_{j'}}_{s_j}$ (up to the coloring of unbalanced braids) using the sequences of Coxeter relations from Lemma \ref{lem:centralbraidsfin} and Proposition \ref{prop:centralbraidsaff}. 
We use these diagrams to define signs $\delta^{\expr{w},s_{i'}}_{s_0}$ and $\delta^{\expr{w},s_{j'}}_{s_j}$ via \cite[(4.1)]{matrixrecursion}. 

We then define ${\rm braid}^{(F)}_{s_0,s_j}$ using the diagram described in \cite[Definition~4.17]{matrixrecursion}, with sign 
\begin{equation}
\delta = \begin{cases}
\delta^{\expr{w},s_{i'}}_{s_0} \delta^{\expr{w},s_{j'}}_{s_j} &  \text{if $j=1$ or $j=n-1$,} \\
+1 & \text{if $1<j<n-1$}
\end{cases}
\end{equation}
If $1<j<n-1$ then there are no unbalanced braids in the whole diagram by Lemma \ref{lem:centralbraidstherest}. 
Otherwise, for ${\rm braid}^{(F)}_{\braiddot{s_0},s_j}$ (resp.~${\rm braid}^{(F)}_{s_0,\braiddot{s_j}}$) we color each unbalanced braid in the $\rho$-diagrams according to its bottom (resp.~top) central string, and the last braid (in the middle of the diagram) according to its bottom (resp.~top) left or right string if it is unbalanced.
\end{defn}

\begin{figure}
    \centering
\begin{tikzpicture}[xscale=0.9,yscale=0.76]
\node[anchor=south west,inner sep=0] at (0,0) {\scalebox{0.9}[0.9]{$\ig{1}{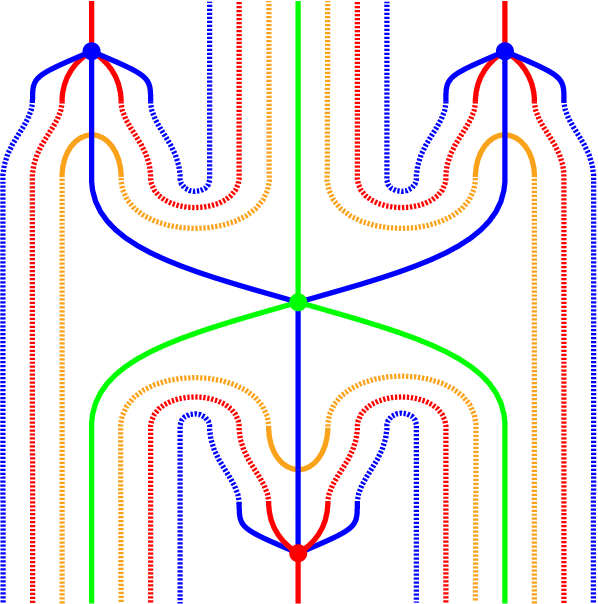}$}};
 \node at (-12pt,171pt) {$\binom{-1}{1}$};
 \node[font=\footnotesize] at (21pt,286pt){$\inclscal{blue}$};
 \node[font=\footnotesize] at (35pt,286pt){$\inclscal{red}$};
 \node[font=\footnotesize] at (64pt,286pt){$\inclscal{red}$};
 \node[font=\footnotesize] at (78pt,286pt){$\inclscal{blue}$};
 \node[font=\footnotesize] at (220pt,286pt){$\inclscal{blue}$};
 \node[font=\footnotesize] at (234pt,286pt){$\inclscal{red}$};
 \node[font=\footnotesize] at (263pt,286pt){$\inclscal{red}$};
 \node[font=\footnotesize] at (277pt,286pt){$\inclscal{blue}$};
 \node[font=\footnotesize] at (35pt,245pt){$\inclscal{YellowOrange}$};
 \node[font=\footnotesize] at (64pt,245pt){$\inclscal{YellowOrange}$};
 \node[font=\footnotesize] at (235pt,245pt){$\inclscal{YellowOrange}$};
 \node[font=\footnotesize] at (263pt,245pt){$\inclscal{YellowOrange}$};
 \node[font=\footnotesize] at (135pt,101pt){$\projscal{YellowOrange}$};
 \node[font=\footnotesize] at (163pt,101pt){$\projscal{YellowOrange}$};
 \node[font=\footnotesize] at (121pt,58pt){$\projscal{blue}$};
 \node[font=\footnotesize] at (135pt,58pt){$\projscal{red}$};
 \node[font=\footnotesize] at (163pt,58pt){$\projscal{red}$};
 \node[font=\footnotesize] at (177pt,58pt){$\projscal{blue}$};
 \node[font=\footnotesize] at (206pt,103pt){$\epsscal{blue}$};
 \node[font=\footnotesize] at (221pt,103pt){$\epsscal{red}$};
 \node[font=\footnotesize] at (235pt,103pt){$\epsscal{YellowOrange}$};
 \node[font=\footnotesize] at (107pt,103pt){$\epsscal{blue}$};
 \node[font=\footnotesize] at (121pt,108pt){$\epsscal{red}$};
 \node[font=\footnotesize] at (135pt,113pt){$\epsscal{YellowOrange}$};
 \node[font=\footnotesize] at (107pt,245pt){$\spescal{blue}$};
 \node[font=\footnotesize] at (121pt,245pt){$\spescal{red}$};
 \node[font=\footnotesize] at (135pt,245pt){$\spescal{YellowOrange}$};
 \node[font=\footnotesize] at (206pt,245pt){$\spescal{blue}$};
 \node[font=\footnotesize] at (221pt,240pt){$\spescal{red}$};
 \node[font=\footnotesize] at (235pt,235pt){$\spescal{YellowOrange}$};
\end{tikzpicture}
    \caption{The morphism ${\rm braid}^{(F)}_{\braiddot{s_0},s_1}$ for $n=4$ and $l=2$.}
    \label{fig:affpbraidtypeA}
\end{figure}

\begin{exam} \label{exam:frobdotfork}
Suppose $n=4$ and $l=2$, and let us color the simple reflections $s_0,s_1,s_2,s_3$ blue, red, orange, and green respectively. 
For a simple reflection ${\color{purple} s}$ we will use the notation
\begin{align*} 
\inclscal{purple}& = \binom{1}{\alpha^{-1}_{\color{purple} s}} \text{,} & \epsscal{purple} & =\binom{\alpha_{\color{purple} s}}{-\alpha^{-1}_{\color{purple} s}} \text{,} \\
\projscal{purple}& =\binom{\alpha^{-1}_{\color{purple} s}}{1} \text{,} & \spescal{purple}& =\binom{-\alpha^{-1}_{\color{purple} s}}{\alpha_{\color{purple} s}}
\end{align*}
from \cite[Notation~3.21]{matrixrecursion}.
\begin{enumerate}
\item Figure~\ref{fig:affpdotfork} depicts ${\rm dot}^{(F)}_{s_0}$ and ${\rm fork}^{(F)}_{s_0}$. 
Note the (dual-valued) signs $\triangledown=\binom{1}{-1}$ and $\triangleup=\binom{-1}{1}$, which are different from $+1$ since $l$ and $n$ are both even.

\item Figure~\ref{fig:affpbraidtypeA} depicts ${\rm braid}^{(F)}_{\braiddot{s_0},s_1}$. 
Here we have $\delta^{\expr{w},s_{i'}}_{s_0}=\triangleup$ and $\delta^{\underline{w},s_{j'}}_{s_1}=+1$, so $\delta=\triangleup=\binom{-1}{1}$ as $m_{0,1}=3$ is odd.
\end{enumerate}
\end{exam}

%
%

\begin{thm} \label{thm:frobbraidcylicity}
The dual-valued morphism ${\rm braid}^{(F)}_{s_i,s_j}$ is cyclic with respect to ${\rm cap}^{(F)}$ and ${\rm cup}^{(F)}$.
\end{thm}

\begin{proof}
There is nothing to prove when $1 \leq i,j \leq n-1$, so without loss of generality suppose $i=0$. 
If $1 < j < n-1$ then there are no unbalanced braids in ${\rm braid}^{(F)}_{s_0,s_j}$ by Lemma \ref{lem:centralbraidstherest}. 
It is easy to check that the additional signs in the case where $l$ is even all cancel, so the result essentially follows from the proof of \cite[Theorem~4.20]{matrixrecursion}.
For the rest of the proof we will assume that $j=1$ and consider ${\rm braid}^{(F)}_{\braiddot{s_0},s_1}$ (the other cases are very similar).

Each of the generators in the definition of ${\rm braid}^{(F)}_{\braiddot{s_0},s_1}$ (ignoring the sign $\delta$) are cyclic with respect to $\epsilon$-morphisms and ordinary caps/cups by \cite[Lemma~3.19]{matrixrecursion}.
So after applying isotopy relations, the diagrams
\begin{equation*}
(\ident \otimes {\rm cap}^{(F)}_{s_1}) \circ {\rm braid}^{(F)}_{\braiddot{s_0},s_1} \circ ({\rm cup}^{(F)}_{s_0}) \qquad \text{ and } \qquad {\rm braid}^{(F)}_{s_1,\braiddot{s_0}}
\end{equation*}
are identical, except for the colorings on some unbalanced braids and the sign. 

Let us consider the colorings on unbalanced braids first.
In particular, both diagrams contain $2$ copies each of $\overline{\rho^{\underline{w},s_{i'}}_{s_0}}$ and $\rho^{\underline{w},s_{j'}}_{s_1}$ and $1$ copy each of $\rho^{\underline{w},s_{i'}}_{s_0}$ and $\overline{\rho^{\underline{w},s_{j'}}_{s_1}}$. 
The colorings on the unbalanced braids in $1$ copy each of $\rho^{\underline{w},s_{i'}}_{s_0}$, $\rho^{\underline{w},s_{j'}}_{s_1}$, and their duals do not match; all other unbalanced braids have matching coloring in both diagrams. 
Changing the coloring of an unbalanced braid introduces an additional factor of $q$ or $q^{-1}$ by \eqref{eq:oddbraidscaling}.
But every change of coloring for an unbalanced braid in $\rho^{\underline{w},s_{i'}}_{s_0}$ is exactly canceled out by changing the coloring on an unbalanced braid in its dual, and similarly for $s_1$. 

Now we consider the sign. 
By definition $\delta^{\underline{w},s_{i'}}_{s_0}$ is the product of $\triangleup$ and some single-valued sign, while $\delta^{\underline{w},{s_{j'}}}_{s_1}$ is single-valued. 
We also note that ${\rm cup}^{(F)}_{s_0}$ contains an extra sign $\lozenge$. 
We check that
\begin{equation*}
\lozenge \delta=(\lozenge \delta^{\underline{w},s_{i'}}_{s_0}) \delta^{\underline{w},{s_{j'}}}_{s_1} = \overline{\delta^{\underline{w},s_{i'}}_{s_0}} \overline{\delta^{\underline{w},{s_{j'}}}_{s_1}} = \overline{\delta} \text{,}
\end{equation*}
so the signs in both diagrams match as required.
\end{proof}

\begin{thm} \label{thm:froboddbraidrescaling}
For $0 \neq j \in \Omega$ with $m_{0,j}=3$, we have ${\rm braid}^{(F)}_{s_0,\braiddot{s_j}}=q^l {\rm braid}^{(F)}_{\braiddot{s_0},s_j}$.
\end{thm}

\begin{proof}
Without loss of generality suppose $j=1$, and consider the diagrams ${\rm braid}^{(F)}_{\braiddot{s_0},s_1}$ and ${\rm braid}^{(F)}_{s_0,\braiddot{s_1}}$. 
By construction each unbalanced braid in ${\rm braid}^{(F)}_{\braiddot{s_0},s_1}$ is the opposite color of the corresponding unbalanced braid in ${\rm braid}^{(F)}_{s_0,\braiddot{s_1}}$. 
As in the proof of Theorem \ref{thm:frobbraidcylicity} above, within ${\rm braid}^{(F)}_{\braiddot{s_0},s_1}$ we can swap the coloring of all the unbalanced braids in the lower right copy of $\rho^{\underline{w},s_{i'},s_0}$ and its dual, and similarly for the upper left copy of $\overline{\rho^{\underline{w},s_{j'}}_{s_1}}$ and its dual.

This leaves us with $1$ copy each of $\overline{\rho^{\underline{w},s_{i'}}_{s_0}}$ and $\rho^{\underline{w},s_{j'}}_{s_1}$ in ${\rm braid}^{(F)}_{\braiddot{s_0},s_1}$ and ${\rm braid}^{(F)}_{s_0,\braiddot{s_1}}$ where the unbalanced braids are opposite colors (and also the middle braid ${\rm braid}_{s_{i'},s_{j'}}$ if it is unbalanced). 
To change the coloring of these unbalanced braids in ${\rm braid}^{(F)}_{\braiddot{s_0},s_1}$ we must use \eqref{eq:oddbraidscaling}, which introduces an additional scalar factor of $q$ or $q^{-1}$ each time. 
By construction all of these unbalanced braids lie on the ``straight-ahead walk'' (see \cite[Definition~4.13]{matrixrecursion}) from the top right of ${\rm braid}^{(F)}_{\braiddot{s_0},s_1}$ to the bottom left. 
In other words, these are the central braid moves which we carefully counted in \S \ref{sec:braids}!

From Lemma \ref{lem:centralbraidsfin} and Proposition \ref{prop:centralbraidsaff} there are 
\begin{equation*}
(l-1)+(n-2)\left\lfloor \frac{l-1}{2} \right\rfloor=\left\lfloor \frac{l-1}{2} \right\rfloor n+
\begin{cases}
1 & \text{if $l$ is odd,} \\
2 & \text{if $l$ is even}
\end{cases}
\end{equation*}
central braid moves in this sequence, all oriented lexicographically. 
So the sequence of indices for these braids is
\begin{equation*}
\underbrace{[(1,0),(0,n-1),\dots,(2,1)],\dotsc,[(1,0),(0,n-1),\dots,(2,1)]}_{(l-1)/2}, (1,0)
\end{equation*}
if $l$ is odd or
\begin{equation*}
\underbrace{[(1,0),(0,n-1),\dots,(2,1)],\dotsc,[(1,0),(0,n-1),\dots,(2,1)]}_{(l-2)/2}, (1,0), (0,n-1)
\end{equation*}
if $l$ is even. 
Each run of $n$ braids contains $2$ unbalanced braids, which both contribute a scalar factor of $q$. 
Thus the scalar factor introduced by swapping the coloring on all these unbalanced braids is
\begin{equation*}
q^l=\begin{cases}
(q^2)^{(l-1)/2}+1 & \text{if $l$ is odd,} \\
(q^2)^{(l-2)/2}+2 & \text{if $l$ is even}
\end{cases}
\end{equation*}
as required.
\end{proof}

\begin{thm} \label{thm:frobJW}
The dual-valued morphism ${\rm braid}^{(F)}_{s_i,s_j}$ satisfies the Jones--Wenzl relation for the $q^l$-deformed affine Cartan matrix \eqref{eq:typeAndilated}.
\end{thm}

\begin{proof}
As in the proof of Theorem \ref{thm:frobbraidcylicity} it is enough to show the result for ${\rm braid}^{(F)}_{\braiddot{s_0},s_1}$. 
(A similar argument works for ${\rm braid}^{(F)}_{s_0,\braiddot{s_1}}$ as well as the case where $i=0$ and $j=n-1$, while the other cases follow from the defining relations of $\mathcal{H}_{\rm BS}$ or from \cite[Theorem~4.20]{matrixrecursion}.)
Consider the diagram
\begin{equation*}
(\ident \otimes {\rm dot}^{(F)}_{s_1}) \circ {\rm braid}^{(F)}_{\braiddot{s_0},s_1} \text{.}
\end{equation*}
We can use a similar argument as in the proof of \cite[Theorem~4.20]{matrixrecursion} to simplify this diagram by ``propagating'' the dot diagonally. 
At the end of this process we are left with a sum of ``non-leading'' terms (written in terms of ${\rm fork}^{(F)}_{s_k}$ and ${\rm dot}^{(F)}_{s_k}$ and their duals for $k \in \{0,1\}$) and a single leading term, which looks like \cite[Figure~7]{matrixrecursion}.
By construction this propagation process introduces signs into the leading diagram which exactly cancel with the original sign $\delta$.
We then simplify the resulting diagram by applying \cite[Proposition~3.20]{matrixrecursion} and the analogue of \cite[Lemma~4.16]{matrixrecursion} (note there is a typo in the diagram on \cite[p.~488]{matrixrecursion}). 
The first introduces a sign $(-1)^{\len(\expr{w})}$, while the second introduces signs $(-1)^{\len(\expr{w})}$ and $(-1)^{\len(\expr{w})-(l-1)(n-1)}$. 
Since $\len(\expr{w})=(l-1)(n-1)$ all of the sign changes cancel out, so the leading diagram simplifies to ${\rm dot}^{(F)}_{s_0} \otimes \ident$ precisely.
This is enough to establish the Jones--Wenzl relation by \cite[Proposition~3.3]{matrixrecursion}. 
\end{proof}

This is essentially all we need to establish that these dilated diagrams define a monoidal functor on $\mathcal{H}^F_{\rm BS}$.

\begin{thm}[{cf.~\cite[Theorem~4.20]{matrixrecursion}}] \label{thm:frobfunctor}
There is a well-defined faithful $R$-linear monoidal functor 
\begin{equation*}
F : \mathcal{H}_{\rm BS}^F \longrightarrow \Kar(\hat{R} \otimes \mathcal{H})
\end{equation*}
defined on Bott--Samelson generating objects by
\begin{equation*}
B^F_{s_i} \longmapsto B^{(F)}_{s_i}
\end{equation*}
for all $i \in \Omega$, and defined on Bott--Samelson generating morphisms by
\begin{align*}
{\rm dot}^F_{s_i} & \longmapsto {\rm dot}^{(F)}_{s_i} \\
{\rm fork}^F_{s_i} & \longmapsto {\rm fork}^{(F)}_{s_i}
\end{align*}
for all $i \in \Omega$, and
\begin{equation*}
{\rm braid}^F_{s_i,s_j} \longmapsto {\rm braid}^{(F)}_{s_i,s_j}
\end{equation*}
for all distinct $i,j \in \Omega$ (and similarly on their duals).
\end{thm}

\begin{proof}
The proof strategy is essentially identical to that in \cite{matrixrecursion}. 
The only part which does not follow analogously is cyclicity, the rescaling relation \eqref{eq:oddbraidscaling} for unbalanced braids and the Jones--Wenzl relation for ${\rm braid}^{(F)}$, which we have already shown in Theorems \ref{thm:frobbraidcylicity}, \ref{thm:froboddbraidrescaling}, and \ref{thm:frobJW}.
\end{proof}

\subsection{Matrix recursion}

Now that we have shown that the Frobenius functor generalizes to the exotic setting, the remaining results in \cite[\S\S 5--6]{matrixrecursion} follow with little effort. 
We summarize the most important of these below. 

Let us define $\mathcal{H}_{l|\ast}=\Kar(\hat{R} \otimes \mathcal{H}_{\rm BS})$. 
(This is not the definition used in \cite{matrixrecursion} but is clearly equivalent.) 
The Frobenius functor induces a categorical left action of $\mathcal{H}^F$ on $\mathcal{H}_{l|\ast}$. 
The grading on $\mathcal{H}^F$ does not induce a grading on $\mathcal{H}_{l|\ast}$, but rather the weaker structure of a \defnemph{valuation} (see \cite[\S 4.1]{matrixrecursion}).

\begin{thm} \label{thm:Hlastusefulresults} \hfill
\begin{enumerate}[label={\rm (\arabic*)}]
\item The category $\mathcal{H}_{l|\ast}$ is Krull--Schmidt. 

\item Every indecomposable object in $\mathcal{H}_{l|\ast}$ is isomorphic to (a valuation shift) $B^{(F)}_{x} \otimes \hat{R}_w$ for some $x \in W$ and $w \in \Wlcosets$.

\item There is a decomposition
\begin{equation*}
\mathcal{H}_{l|\ast} \iso \bigoplus_{w \in \Wlcosets} \mathcal{H}^F \otimes \hat{R}_{w}
\end{equation*}
of categories with a categorical left $\mathcal{H}^F$-action.
\end{enumerate}
\end{thm}

We note that $\mathcal{H}_{l|\ast}$ is not a monoidal category, since $\hat{R}$ only has a $\Wl$-action and not a $W$-action.
However, $\mathcal{H}$ does act on $\mathcal{H}_{l|\ast}$ on the right, and this monoidal action commutes with the left $\mathcal{H}^F$-action. 
By understanding this right action in terms of the decomposition in Theorem \ref{thm:Hlastusefulresults} we obtain the exotic analogue of the ``matrix recursion'' functor. 
Note below that $\mathcal{H}^{\rm deg}$ and $\mathcal{H}^{F,{\rm deg}}$ denote the \defnemph{degraded} Hecke categories (in which we forget the grading entirely), while $\mathcal{M}_{|\Wlcosets|}(-)$ denotes the \defnemph{matrix category} construction in \cite[Definition~6.8]{matrixrecursion}.

\begin{thm}[{cf.~\cite[Theorem~6.10]{matrixrecursion}}] \label{thm:matrixrecursionfunctor}
There is a faithful monoidal functor
\begin{equation*}
\Psi : \mathcal{H}^{\rm deg} \longrightarrow \mathcal{M}_{|\Wlcosets|}(\hat{R} \otimes \mathcal{H}^{F,{\rm deg}})
\end{equation*}
analogous to the matrix recursion functor defined in \cite[\S 6]{matrixrecursion}, which decategorifies to the matrix recursion representation \eqref{eq:matrixrecursionrep} on Grothendieck rings.
\end{thm}

Finally, as in positive characteristic we obtain a lower bound for the exotic Kazhdan--Lusztig basis by reading the first row of the matrix recursion representation. 
(Recall that we add the subscript ``$v=1$'' to denote the ungraded form of the corresponding basis.)

\begin{cor}[{cf.~\cite[Corollary~6.18]{matrixrecursion}}] \label{cor:matrixrecursionlowerbound}
Let $x \in W$. 
Then
\begin{equation*}
\prescript{\zeta}{v=1}{b}_x \in \sum_{\substack{y \in W\\ w \in \Wlcosets\\ F(y)w \leq x}} \ZZ_{\geq 0}F(\prescript{}{v=1}{b}_y) \prescript{}{v=1}{h}_w \text{.}
\end{equation*}
\end{cor}

\begin{rem} \label{rem:matrixrecursionnotrecursive}
Unlike in positive characteristic, neither the matrix recursion functor nor the lower bound above can be applied recursively; they both terminate after a single step. 
This is roughly analogous to how the quantum analogue of the Frobenius endomorphism for algebraic groups is no longer an endomorphism, but only a homomorphism between a quantum group $U_\zeta(\mathfrak{g})$ at the root of unity $\zeta$ and the corresponding universal enveloping algebra $U(\mathfrak{g})$ over $\CC$ \cite[\S H.7]{jantzen}. 
\end{rem}

\subsection{Generational conjectures}

We conclude with some conjectures regarding the exotic anti-spherical Kazhdan--Lusztig basis. 
%
Recall that the subalgebra $\mathbf{H}_{{\rm f}}$ of the Hecke algebra $\mathbf{H}$ spanned by $\{h_x\}_{x \in \Wfin}$ is isomorphic to the Hecke algebra for $\Wfin$. 
Let $\mathrm{sign}$ denote the $1$-dimensional right $\mathbf{H}_{{\rm f}}$-module defined by the action $h_x \mapsto (-v)^{\len(x)}$ for all $x \in \Wfin$.
The induced module $\mathbf{N}=\mathrm{sign} \otimes_{\mathbf{H}_{{\rm f}}} \mathbf{H}$ is called the \defnemph{anti-spherical module}. 
Write $\Wfincosets$ for the set of minimal length representatives for the right cosets $\Wfin \backslash W$, and for each $x \in \Wfincosets$ write
\begin{align}
n_x &= 1 \otimes h_x \text{,} & d_x & = 1 \otimes b_x \text{.}
\end{align}
The sets $\{n_x\}_{x \in \Wfincosets}$ and $\{d_x\}_{x \in \Wfincosets}$ form bases for $\mathbf{N}$, called the anti-spherical standard basis and Kazhdan--Lusztig basis respectively.
We similarly define the \defnemph{anti-spherical $p$-Kazhdan--Lusztig basis} $\{\prescript{p}{}{d}_x\}_{x \in \Wfincosets}$ and the \defnemph{exotic anti-spherical Kazhdan--Lusztig basis} $\{\prescript{\zeta}{}{d}_x\}_{x \in \Wfincosets}$ via the formulas 
\begin{align}
\prescript{p}{}{d}_x& =1 \otimes \prescript{p}{}{b}_x & \prescript{\zeta}{}{d}_x& =1 \otimes \prescript{\zeta}{}{b}_x
\end{align} 
for all $x \in \Wfincosets$.
(These bases can also be defined as the canonical bases for $\mathbf{N}$ arising from the decategorification of the anti-spherical quotient of the corresponding Hecke category \cite{LW-antispher}.) 


In \cite{lw-billiards} Lusztig--Williamson introduced their ``philosophy of generations'' for the anti-spherical $p$-Kazhdan--Lusztig basis of an affine Weyl group. 
This philosophy posits that there should be a sequence of bases $(\{\prescript{p}{}{d}^k_x\}_{x \in \Wfincosets})_{k \geq 0}$ of $\mathbf{N}$ which approximate the anti-spherical $p$-Kazhdan--Lusztig basis and satisfy certain nice properties, such as
\begin{enumerate}[label={(G\arabic*)}]
\item\label{item:gen:1} $\prescript{p}{}{d}_x^0=n_x$ and $\prescript{p}{}{d}_x^1=d_x$ for all $x \in \Wfincosets$;

\item $\{\prescript{p}{}{d}_x^{k+1}\}_{x \in \Wfincosets}$ is non-negative unitriangular with respect to $\{\prescript{p}{}{d}_x^k\}$ for all integers $k \geq 0$, i.e.~for all $x \in \Wfincosets$
\begin{equation*}
\prescript{p}{}{d}_x^{k+1} \in \prescript{p}{}{d}_x^k + \sum_{y < x} \ZZ_{\geq 0}[v^{\pm 1}] \prescript{p}{}{d}^k_y \text{;}
\end{equation*}

\item \label{item:genstabilize}
for any $x \in \Wfincosets$ the sequence $(\prescript{p}{}{d}_x^k)_{k \geq 0}$ eventually stabilizes, i.e.~there exists some integer $r \geq 0$ for which $\prescript{p}{}{d}_x^r = \prescript{p}{}{d}_x^{r+1}=\dotsb=\prescript{p}{}{d}_x^\infty$;


\item \label{item:genlast}
there is a (potentially large) constant $K$ for which $\prescript{p}{}{d}_x=\prescript{p}{}{d}_x^\infty$ for all $x \in \Wfincosets$ whenever $p>K$.
\end{enumerate}
This was inspired by a similar generational philosophy for simple characters and indecomposable tilting characters of reductive algebraic groups in positive characteristic \cite{lusztig-irred,lw-tilting}. 

For simple characters the generational philosophy follows from Lusztig's conjecture (for very large $p$) and Steinberg's tensor product theorem. 
However, for tilting characters (and equivalently the anti-spherical $p$-Kazhdan--Lusztig basis by the Riche--Williamson tilting character formula \cite{amrw-koszulduality}) we do not even have a conjectural \emph{definition} for generations $k>1$ valid across all $\Wfincosets$ when $n>3$.

Morally, we believe that when $l=p$, the exotic anti-spherical Kazhdan--Lusztig basis $\{\prescript{\zeta}{}{d}_x\}_{x \in \Wfincosets}$ is the ``correct'' notion of the $2$nd generation anti-spherical $p$-Kazhdan--Lusztig basis $\{\prescript{p}{}{d}^2_x\}_{x \in \Wfincosets}$. 
To make a genuinely falsifiable conjecture we will explain what this should mean in certain known cases below.

Recall that $W$ acts via the $p$-dilated dot action on the set of integral weights $X$ for the finite root system $A_{n-1}$. 
Let $X^+$ denote the set of dominant integral weights, and write $\rho$ for the usual half-sum of the positive roots.
For $\lambda \in X^{+}+(p-1)\rho$ (i.e.~$\lambda$ is above the Steinberg weight, or ``away from the walls'' of the dominant chamber) Lusztig--Williamson define\footnote{Our $\theta^2_\lambda$ and $\theta^1_\mu$ correspond to $S^2_{\lambda+\rho}$ and $S^1_{\mu+\rho}$ respectively in \cite{lw-tilting}.} a $2$nd generation tilting character 
\begin{equation*}
\theta^2_\lambda=\theta^1_\lambda + \sum_{\substack{\mu \in X^+\\ \mu \equiv \lambda \pmod{pX}\\ \mu<\lambda}} \theta^{2,1}_{\mu,\lambda} \theta^1_\mu
\end{equation*}
in terms of quantum tilting characters (i.e.~$1$st generation tilting characters). 

\begin{conj} \label{conj:2ndgenawayfromwalls}
Suppose $l=p \geq n$, and let $x \in \Wfincosets$ such that $\lambda=x \cdot_p 0 \in X^{+}+(p-1)\rho$. 
Then
\begin{equation*}
\prescript{\zeta}{v=1}{d}_x = \prescript{}{v=1}{d}_x + \sum_{y \in \Wfincosets} \theta^{2,1}_{y\cdot_p 0,x\cdot_p 0} (\prescript{}{v=1}{d}_y) \text{.}
\end{equation*}
\end{conj}

\begin{exam}
Suppose $l=p \geq n=2$. 
Every element in $\Wfincosets$ is of the form $x_i=w^{(0)}_i=s_0 s_1 s_0 \dotsm$ for some integer $i \geq 0$. 
Moreover if $i \geq 1$ then $x_i$ is away from the walls of the dominant chamber, and from \cite{lw-tilting} we calculate
\begin{equation*}
\theta^2_{x_i \cdot_p 0} = \theta^1_{x_i \cdot_p 0} + \theta^1_{x_{i-1} \cdot_p 0} \text{.}
\end{equation*}
Similarly, it is straightforward to show that 
\begin{equation*}
\prescript{\zeta}{}{d}_{x_i} = d_{x_i} + d_{x_{i-1}}
\end{equation*}
for all $i \geq 1$, since the degree $0$ part of the endomorphism algebras of the Hecke category in this case are isomorphic to the Temperley--Lieb algebra at a root of unity. 
Thus Conjecture \ref{conj:2ndgenawayfromwalls} holds. 
\end{exam}

Much less is known about higher generation anti-spherical $p$-Kazhdan--Lusztig bases ``along the walls'' of the dominant chamber. 
For the $n=3$ case the state-of-the-art is the Jensen--Lusztig--Williamson ``billiards'' conjecture, which gives combinatorially defines candidates\footnote{Our $\prescript{p}{}{\xi}_x$ corresponds to $\zeta_x$ in \cite{lw-billiards}.} $\prescript{p}{}{\xi}_x \in \mathbf{N}$ for the $2$nd generation anti-spherical $p$-Kazhdan--Lusztig basis \cite{lw-billiards,jensen-correctionbilliards}.

%

\begin{conj} \label{conj:exoticbilliards}
Suppose $l=p \geq n=3$, and let $x \in \Wfincosets$ such that $x \cdot_p 0 \in X^+ \setminus (X^+ + (p-1)\rho)$ (i.e.~$x$ is ``along the walls'').
Then we have $\prescript{\zeta}{}{n}_x = \prescript{p}{}{\xi}_x$.
\end{conj}


\begin{rem}
It is tempting to conjecture a more direct link between the exotic anti-spherical Kazhdan--Lusztig basis and the antispherical $p$-Kazhdan--Lusztig basis. 
The usual way to do this is to specify some explicit upper bound on $x$ for which $\prescript{2}{}{n}_x=\prescript{\infty}{}{n}_x$. 
In fact, Lusztig--Williamson do give such a bound in their version of \ref{item:genstabilize} in \cite{lw-billiards}. 
In particular their bound implies Andersen's conjecture for tilting modules, or equivalently, that $\prescript{p}{}{n}_x=n_x$ for all $x \in \prescript{p}{}{W}$ (whenever $p$ is sufficiently large).

However in recently announced work Speyer--Williamson have exhibited explicit counterexamples to Andersen's conjecture \cite{sw-andersenconj}. 
For this reason we have not included any specific bound in \ref{item:genstabilize}. 
We emphasize that these counterexamples appear to be very different qualitatively from the ``torsion explosion'' counterexamples to Lusztig's conjecture, with no arithmetic component. 
In particular there appears to be no conflict with simply shifting the Lusztig--Williamson bound by $1$.
For example, we note that the exotic anti-spherical Kazhdan--Lusztig basis agrees with the anti-spherical $p$-Kazhdan--Lusztig basis for Speyer--Williamson's simplest counterexample (for $\mathrm{SL}_4$), i.e.~these counterexamples seem to require $2$ generations rather than $1$ to converge.
\end{rem}



\bibliographystyle{habbrv}
\bibliography{quantummatrixrecursion-refs.bib}
\end{document}